\documentclass[12pt,reqno]{amsart}
\usepackage{amsmath,amssymb,mathrsfs}
\usepackage{tikz}
\usepackage[textwidth=16cm,hmarginratio=1:1]{geometry}
\usepackage[colorlinks=true,linkcolor=blue,citecolor=blue,urlcolor=blue]{hyperref}

\theoremstyle{plain}
\newtheorem{theorem}{Theorem}[section]
\newtheorem{proposition}[theorem]{Proposition}
\newtheorem{lemma}[theorem]{Lemma}
\newtheorem{corollary}[theorem]{Corollary}
\newtheorem{definition}[theorem]{Definition}
\theoremstyle{remark}
\newtheorem*{remark}{Remark}
\newtheorem{example}[theorem]{Example}
\numberwithin{equation}{section}
\makeatletter
\AddToHook{env/thebibliography/begin}{\let\@tocwrite\@gobbletwo}
\makeatother
\newcommand{\CC}{\mathbb C}
\newcommand{\ZZ}{\mathbb Z}
\newcommand{\Hom}{\operatorname{Hom}}
\newcommand{\Ext}{\operatorname{Ext}}
\newcommand{\trm}{m_{\mathrm{tr}}}

\title[Generalized minors, \(F\)-polynomials and \(q\)-characters]
      {Generalized minors, \(F\)-polynomials and \(q\)-characters
       of Kirillov--Reshetikhin modules}
\hypersetup{pdftitle={Generalized minors, F-polynomials and q-characters of Kirillov--Reshetikhin modules},
            pdfauthor={Yingjin Bi}}
\author{Yingjin Bi}
\address{Department of Mathematics, Harbin Engineering University}
\address{Research Institute for Mathematical Sciences, Kyoto University}
\email{yingjinbi@mail.bnu.edu.cn}
\date{}

\begin{document}
\raggedbottom
\begin{abstract}
We express the $F$-polynomial of each interval variable attached
to a positive braid word of symmetrizable type as a principal minor.
For untwisted quantum affine algebras, we use this formula to write
the full $q$-character of every Kirillov--Reshetikhin module as a
single generalized minor. For each node we prove that the set of
positive $\ell$-weight multiplicities stabilizes as the length
increases. We give an explicit upper bound on the stabilization
length and identify the stable set with that of the
corresponding negative prefundamental representation. The resulting
uniform bound on multiplicities proves Pinet's inflation conjecture
for shifted quantum affine algebras.

A one-parameter specialization of the principal minor computes
Cao's $F$-invariant and, for reduced words, the $\mathfrak d$-invariant
of quiver Hecke determinantial modules. For sink-adapted reduced
words we obtain a positive-root formula. When the orientation
admits a height function, this extends Oh's inverse $t$-Cartan
formula to affine and indefinite types.
\end{abstract}
\maketitle
\tableofcontents

\section{Introduction}

Two interval variables in the cluster algebra of a positive braid
word are compatible if they occur in a common cluster. How can one
decide compatibility directly from the word? A second question
arises in quantum affine representation theory. As the length of a
Kirillov--Reshetikhin (KR) module increases, how large can the
multiplicity of an $\ell$-weight become?

Both questions can be answered using the same formula for
interval $F$-polynomials. We realize each such polynomial as a
principal minor. To test compatibility, we specialize its arguments
to powers of one variable and compute the order at zero. To study
multiplicities, we keep the spectral variables independent. For
suitable words on a simply laced diagram, the resulting minor
gives the full KR $q$-character. Its two extremal weights are fixed
as the KR length varies. This leads to a uniform multiplicity bound
and a proof of Pinet's inflation conjecture.

\subsection*{A principal minor for each interval variable}
Let $C=(c_{hg})_{h,g\in J}$ be a symmetrizable generalized Cartan
matrix with $J$ finite. Choose $D=\operatorname{diag}(\delta_h)$
so that $DC$ is symmetric and the positive integers $\delta_h$
have greatest common divisor $1$ on each connected component.
Fix a positive braid word $\mathbf i=(i_1,\ldots,i_r)$.
Write $k^-$ and $k^+$ for the preceding and following occurrences
of $i_k$, with values $0$ and $\infty$, respectively, when absent.
The mutable positions are $I_{\rm mut}=\{k\mid k^+\le r\}$.

An \emph{$\mathbf i$-box} of color $j$ is an interval $B=[c,d]$
with $i_c=i_d=j$. Its length is the number of occurrences of $j$
in $B$. Write $W_B$ for Qin's interval variable
\cite[Definition~8.3]{Qin} and $F_B$ for its $F$-polynomial in
the initial word seed. Put $p=c^-$.

Yang and Zelevinsky \cite[Theorem~1.12]{YangZelevinsky} realized
$F$-polynomials of finite-type cluster algebras with an acyclic
initial seed as principal minors associated with a Coxeter element.
Here the group is the simply connected Kac--Moody group $G_C$
of the original Cartan matrix, and the word may have consecutive
repetitions. Let $x_h(u)$ be the positive simple root subgroup,
$\dot s_h$ the pinned representative of the simple reflection and
$[g]_-$ the negative unipotent factor in a Gauss decomposition.
Write $\Delta_j$ for the principal minor of fundamental weight
$\Lambda_j$. For independent parameters $u_1,\ldots,u_r$ set
\[
 \begin{aligned}
 n_0&=1,\qquad n_k=[x_{i_k}(u_k)n_{k-1}\dot s_{i_k}]_-
                     \quad(1\le k\le r),\\
 \mathcal R_B(\mathbf u)
 &=\Delta_j\bigl(x_{i_d}(u_d)\cdots x_{i_{p+1}}(u_{p+1})n_p\bigr).
 \end{aligned}
\]
For another box $A=[a,b]$ of color $i$, let $R_{A,B}(z)$ be the
specialization of $\mathcal R_B$ at $u_k=z$ for $a\le k\le b$
with $i_k=i$, and $u_k=1$ elsewhere.

\begin{theorem}[Principal minor formula, see Theorem~\ref{thm:positive-word-minor}]
\label{thm:intro-positive-word}
For every positive braid word of symmetrizable type,
\begin{equation}\label{eq:intro-full-F}
 F_B\left(\left(\frac{u_{k^+}}{u_k}\right)_{k\in I_{\rm mut}}\right)
    =\mathcal R_B(\mathbf u).
\end{equation}
If $a\le c$, then Cao's $F$-invariant satisfies
\[
 \tfrac12(W_A\parallel W_B)_F
 =-\delta_i\operatorname{ord}_{z=0}R_{A,B}(z)
 =\delta_i\max_{\mathbf e\in\operatorname{supp}F_B}(e_b-e_{a^-}),
\]
where $e_0=0$ and $e_k=0$ at frozen positions.
\end{theorem}

The proof uses a rank-one Gauss decomposition and a determinantal
identity. Together they give the same normalized interval $T$-system
for the minors and the $F$-polynomials, with the same initial
values \cite[Proposition~8.6]{Qin}. Taking
$u_k=\prod_{\ell<k,\,i_\ell=i_k}y_\ell$ recovers $F_B(\mathbf y)$.
This gives all Donaldson--Thomas $F$-polynomials of the word seed.
Conversely, if $p>0$, then $F_B$ is a Donaldson--Thomas
$F$-polynomial of the prefix ending at $d$
(Corollary~\ref{cor:dt-F-polynomials}).

For $a\le c$, the two variables are compatible precisely when
$R_{A,B}(z)$ is regular at zero \cite[Theorem~4.19]{Cao-FInvariant}.
For fixed $A$, the tropical $T$-system computes the displayed
maximum for every $B$ in $O(r^2|J|)$ integer operations
(Theorem~\ref{thm:tropical-box-recursion}). In comparison, the support
of $F_B$ can grow exponentially. In type $A_2$ the last singleton
of the word
$(1,1,1,2,2,2)^m(1)$ has an $F$-polynomial with
$3\cdot4^{m-1}-1$ monomials for $m\ge1$
(Proposition~\ref{prop:exponential-support}).

\subsection*{Full \texorpdfstring{$q$}{q}-characters of KR modules}
We first explain what the coefficients of \eqref{eq:intro-full-F}
give in quantum affine representation theory. Hernandez and
Leclerc \cite[Theorem~4.8 and Remark~4.9]{HL-KR} recover KR
$q$-characters from truncated characters expressed in terms of
$F$-polynomials. In type $ADE$, Francone and Leclerc realize KR
classes as principal minors on $(G,c)$-bands and recover their
$q$-characters by the discrete Miura transformation
\cite[Proposition~8.1 and Remark~8.4]{FL-Bands},
\cite[Proposition~20 and Theorem~30]{FL-Introduction}.
In types $B_n,C_n,F_4$ and $G_2$, Zeitlin's twisted Miura
transformation gives the fundamental characters
\cite[Theorem~7.7]{Zeitlin-Miura}. Our formula expresses the full
character as one generalized minor for every KR length and every
$\mathcal Q$-datum in all finite types.

In this subsection and the next, let $C$ be of connected finite
type and let $\mathfrak g$ be the corresponding simple Lie algebra.
We take $q$ generic. Put $\rho=\max_i\delta_i$ and $R=\rho h^\vee$, where $h^\vee$ is
the dual Coxeter number. Fix a $\mathcal Q$-datum
$(\Delta,\sigma,\eta)$ as in Section~\ref{subsec:kr-spectral}.
The diagram $\Delta$ is simply laced, and its vertices $b$ are
grouped into $\sigma$-orbits $\bar b\in J$ of size $\delta_{\bar b}$.
Write $w_0$ for the longest Weyl group element of $\Delta$.
In the simply connected group of type $\Delta$ put
\[
 G_p=\prod_{\substack{b\in\Delta_0\\
             p\equiv\eta_b\pmod{2\delta_{\bar b}}}}
 x_b(Y_{\bar b,p})\,\alpha_b^\vee(Y_{\bar b,p}),
 \qquad Y_{i,p}=Y_{i,q^p}.
\]
The factors in each layer $G_p$ commute.

\begin{theorem}[KR characters, see Theorem~\ref{thm:kr-full-minor}]
\label{thm:intro-kr-full}
Let $a\in\Delta_0$, $i=\bar a$, $s\equiv\eta_a\pmod{2\delta_i}$,
$k\ge1$ and $t=s+2(k-1)\delta_i$. For the KR module of highest
monomial $\prod_{v=0}^{k-1}Y_{i,s+2v\delta_i}$ over the untwisted
quantum affine algebra associated with $\mathfrak g$, we have
\begin{equation}\label{eq:intro-kr-full}
 \chi_q(W^{(i)}_{k,q^s})
 =\Delta_{\Lambda_a,w_0\Lambda_a}
      \bigl(G_sG_{s+1}\cdots G_{t+R}\bigr).
\end{equation}
\end{theorem}

A common spectral translation gives the formula for any starting
parameter $z\in\CC^\times$. To prove the theorem we read the layers
in decreasing order of $p$ to obtain a word on $\Delta$.
Using the support condition and interval $T$-system of Fujita,
Hernandez, Oh and Oya \cite[Theorems~6.1 and~6.3]{FHOO-Positivity},
we identify the truncated normalized character with a
specialization of \eqref{eq:intro-full-F} for this word. Proposition~\ref{prop:kr-cut} gives the exact cut
at which the lowest monomial, and hence every monomial, survives.
The layers $t<p\le t+R$ form a reduced word for $w_0$. They allow
us to replace the Gauss factor by a lowest-weight vector.

\subsection*{Stabilization of multiplicities and Pinet's conjecture}
Write $\mathscr M_{i,k}$ for the set of positive $\ell$-weight
multiplicities of $W^{(i)}_{k,z}$ and $\mathscr M_{i,\infty}$
for the analogous set for the negative prefundamental
representation $L(\Psi_{i,z}^{-1})$. These sets are independent of
$z$. The number of layers in \eqref{eq:intro-kr-full} grows with
$k$, while the representation $L(\Lambda_a)$ remains fixed.

\begin{corollary}[See Corollaries~\ref{cor:kr-multiplicities}
and~\ref{cor:prefundamental-multiplicities}]
\label{cor:intro-multiplicities}
Fix a lift $a$ of $i$ and put
$H_a=\operatorname{ht}_\Delta(\Lambda_a-w_0\Lambda_a)$.
The sets $\mathscr M_{i,k}$ are increasing under inclusion. Whenever
$2(k-1)\delta_i+R+1\ge 2\rho H_a$, we have
\[
 \mathscr M_{i,k}=\bigcup_{m\ge1}\mathscr M_{i,m}
                 =\mathscr M_{i,\infty}.
\]
In particular, $C_i=\max\mathscr M_{i,\infty}$ is the least
uniform bound on the $\ell$-weight multiplicities of both families.
\end{corollary}

Each spectral monomial determines a unique sequence of divided
powers in the expansion of the minor. Their exponents sum to
$H_a$. Every $2\rho$ consecutive layers contain every vertex of
$\Delta$, so $H_a$ such blocks suffice to realize all possible
nonzero matrix coefficients. Fixing the upper spectral parameter
of the highest monomial allows us to pass to the
Hernandez--Jimbo limit \cite{HJ-Asymptotic} without changing
any coefficient that has already appeared. Stabilization can
occur much earlier than the bound predicts. At the short node of
type $G_2$ the bound gives $k\ge25$, yet the set is $\{1\}$ for
$k=1$ and $\{1,2\}$ for every $k\ge2$ (Example~\ref{ex:kr-G2-multiplicities}).

Pinet asked whether every simple object of the shifted category
$\mathcal O_S^{\mathrm{sh}}$ for a full subdiagram $S\subseteq J$
admits an inflation to $\mathfrak g$
\cite[Conjecture~1.4]{Pinet-Inflations}. Such an inflation restricts
to the given object and has zero root currents outside $S$.
The uniform bound above implies Pinet's multiplicity conjecture
\cite[Conjecture~3.42]{Pinet-Inflations}. Applying his reduction
\cite[Corollary~3.43]{Pinet-Inflations}, we obtain inflations
in every finite type
(Corollary~\ref{cor:pinet-inflation}).

\subsection*{Determinantial modules and trails}
We return to the boxes $A=[a,b]$ and $B=[c,d]$ of colors $i,j$
in the original word $\mathbf i$, with $p=c^-$. We now use the
order at zero in Theorem~\ref{thm:intro-positive-word}.
Cao's comparison theorem relates the $F$-invariant to the
$\mathfrak d$-invariant in a $\Lambda$-monoidal categorification
\cite[Corollary~5.17]{Cao-FInvariant}. In finite type $ADE$, for
any positive word and a complete duality datum $\mathbb D$, the
quantum affine determinantial modules of \cite{KKOP-AffineIII}
satisfy, for $a\le c$,
\begin{equation}\label{eq:intro-positive-word-affine}
 \mathfrak d_{\rm aff}\bigl(N^{\mathbb D,\mathbf i}[a,b],
                            N^{\mathbb D,\mathbf i}[c,d]\bigr)
 =-\operatorname{ord}_{z=0}R_{A,B}(z)
\end{equation}
by Corollary~\ref{cor:positive-word-affine-d}. This is the sum
of the pole orders at spectral ratio $1$ of the normalized
$R$-matrices in the two tensor orders \cite[\S1.5]{cao2026partial}.

Suppose now that $C$ is symmetrizable and $\mathbf i$ is reduced
in the Weyl group. Put $w_{\le k}=s_{i_1}\cdots s_{i_k}$,
$w_{\le0}=1$, and write $X=W_A=D[a,b]$, $Y=W_B=D[c,d]$ for the
interval minors. Define
\[
 P=P_{p,d}^{(j),C}(\mathbf t)
 =\Delta_{\Lambda_j,w_{\le p}\Lambda_j}
     \bigl(x_{i_d}(t_d)\cdots x_{i_1}(t_1)\bigr).
\]
By Proposition~\ref{prop:reduced-F-polynomial},
\[
 P=\left(\prod_{k=1}^{p}t_k^{m_{kp}}\right)
    F_B\left(\left(\frac{t_{k^+}}{t_k}\right)_{k\in I_{\rm mut}}\right),
 \qquad
 m_{kp}=\langle\alpha_{i_k}^{\vee},
                 s_{i_{k+1}}\cdots s_{i_p}\Lambda_j\rangle
 \quad(k\le p).
\]
This identity requires only that the prefix through $p$ be
reduced. For $\mathbf i=(i,i,i)$ and $B=[3,3]$, the prefix
$(i,i)$ fails this condition. Then $s_i^2\Lambda_i=\Lambda_i$
gives $P=1$, although $F_B=1+y_2$. For symmetric $C$ and reduced words the formula also
follows from the Chamber Ansatz of Gei{\ss}--Leclerc--Schr\"oer
\cite[Propositions~4.4 and~5.1]{GLS-Chamber}, as explained in
Section~\ref{subsec:gls-comparison}.

The exponents of $P$ encode trails in $L(\Lambda_j)$.
Set $r_-=\min(a-1,d)$ and $r_+=\min(b,d)$ and define
\begin{equation}\label{eq:intro-trail-minimum}
 \trm^C(X,Y)=\min_{\mathbf h\in\operatorname{supp}P}
      \sum_{\substack{r_-<k\le r_+\\i_k=i}} h_k .
\end{equation}
The constant term of $F_B$ gives the trail with exponents
$m_{kp}$ for $k\le p$ and zero thereafter.

\begin{theorem}[Trail formula, see Theorem~\ref{thm:fold-box}]
\label{thm:intro-determinantial-boxes}
For the quiver Hecke determinantial modules attached to two boxes
in a common reduced word with $a\le c$,
\begin{equation}\label{eq:intro-ordered}
 \mathfrak d_C(N[a,b],N[c,d])=\tfrac12(X\parallel Y)_F
       =\delta_i\left(
         \sum_{\substack{a\le k\le\min(b,p)\\i_k=i}}m_{kp}
         -\trm^C(X,Y)\right).
\end{equation}
\end{theorem}

The first equality is due to Oh \cite[Theorem~3.13]{Oh}.
The second measures the difference between the sum for the
constant-term trail and the least possible sum.
Theorem~\ref{thm:cluster-trail} gives a formula symmetric in $X,Y$.
For symmetric $C$, \eqref{eq:intro-ordered} also equals the
dimension of $\Ext^1$ between the corresponding preprojective
modules. In general it is a weighted sum of such dimensions on
a simply laced cover.

\subsection*{Simultaneous minima}
For a polynomial $f$, write $\operatorname{Newt}(f)$ for the
convex hull of its exponent vectors. Call a family of intervals
\emph{nested} if it is totally ordered by inclusion.
One can minimize the sums in \eqref{eq:intro-trail-minimum} for
all colors and all intervals of a nested family at once.

\begin{theorem}[See Theorems~\ref{thm:least-flag-vector}
and~\ref{thm:fold-trail}]
\label{thm:intro-fold-box}
For any nested family $\mathcal I$ of subintervals of $[1,d]$
there is a vertex $\mathbf h^*$ of $\operatorname{Newt}(P)$ such that
\[
 [\mathbf t^{\mathbf h^*}]P=1,\qquad
 \sum_{k\in I}h_k^*\alpha_{i_k}
 =\min_{\mathbf h\in\operatorname{supp}P}\sum_{k\in I}h_k\alpha_{i_k}
 \quad(I\in\mathcal I),
\]
where the minimum is componentwise in the basis of simple roots.
\end{theorem}

On a simply laced cover we construct a subquotient of a chamber
module whose dimension vector projects to the prescribed minimum.
The main step is to construct a single flag attaining all the
minima and to prove that its layer dimensions determine it
uniquely. This accounts for the coefficient $1$ after folding.
For an arbitrary positive word, Corollary~\ref{cor:common-F-maximum}
gives a corresponding vertex of $\operatorname{Newt}(F_B)$ that
simultaneously maximizes $e_b-e_{a^-}$ for the boxes obtained
by taking the first and last occurrences of a chosen color in
each interval of a nested family.

\subsection*{Adapted words and the inverse \texorpdfstring{$t$}{t}-Cartan matrix}
Kashiwara and Oh \cite{KashiwaraOh-Cuspidal} related $R$-matrices
between cuspidal modules in finite type to the inverse $t$-Cartan
matrix. Building on the quantum affine KR formula of Cao, Fujita
and Murakami \cite[Theorem~6.27]{cao2026partial}, Oh computed
$\mathfrak d$ for quiver Hecke KR modules in every finite type
\cite[Theorem~4.18]{Oh}. Beyond finite type he verified the
coefficient formula for a box and its adjacent singleton,
$T$-system exchange pairs and commuting boxes
\cite[Proposition~4.30]{Oh}.

We solve the tropical $T$-system for all pairs of boxes in a
common sink-adapted reduced word. Fix an acyclic orientation $Q$
of the underlying graph of $C$. A word is \emph{sink-adapted}
if each letter is a sink after the preceding reflections.
Number the occurrences of each color starting at $1$ and put
\[
 v_x=\#\{u<x\mid i_u=i_x\},\qquad
 \beta_{i_x,v_x+1}=w_{\le x-1}\alpha_{i_x},\qquad
 \beta_{j,m}=0\quad(m\le0).
\]
Let $k,\ell$ be the lengths of $A,B$ and set
$K=\max(k,\ell)$, $L=\min(k,\ell)$.

\begin{theorem}[Adapted words, see Theorem~\ref{thm:adapted-root}
and Corollary~\ref{cor:adapted-cartan}]
\label{thm:intro-adapted}
For a sink-adapted reduced word and $a\le c$,
\begin{equation}\label{eq:intro-adapted-root}
 \mathfrak d_C(N[a,b],N[c,d])
  =\delta_i\sum_{u=0}^{L-1}[\alpha_i]\beta_{j,v_c-v_b+u},
\end{equation}
where $[\alpha_i]\beta$ denotes a simple-root coordinate.
If $Q$ admits a height function $\xi$ with $\xi_h=\xi_g+1$ on
each arrow $h\to g$, put $P=\xi_i+2v_a+k-1$ and
$S=\xi_j+2v_c+\ell-1$. Then, in either order of the boxes,
\begin{equation}\label{eq:intro-adapted-cartan}
 \mathfrak d_C(N[a,b],N[c,d])
  =[t^{|P-S|}]\,t^K[L]_t\,\widetilde C_{ij}(t),
\end{equation}
where $[L]_t=\sum_{u=0}^{L-1}t^{L-1-2u}$ and
$\widetilde C(t)=D(C+(t+t^{-1}-2)I)^{-1}$ is expanded at $t=0$.
\end{theorem}

The root formula \eqref{eq:intro-adapted-root} applies even to
orientations without a height function, as in
Example~\ref{ex:adapted-affine-a2}. In finite type,
\eqref{eq:intro-adapted-cartan} recovers Oh's formula
(Corollary~\ref{cor:finite-folded-cartan}). On a connected diagram
of infinite type with a height function, fix the colors and
lengths and translate the second box along a repeated sink order.
The invariants grow linearly in affine type and exponentially in
indefinite type (Corollary~\ref{cor:infinite-growth}).

\subsection*{Organization}
Sections~\ref{sec:seed-tori} and~\ref{sec:positive-word} establish
the principal minor formula and its tropical recursion.
Section~\ref{sec:unipotent-subgroups} identifies the relevant
trails. Sections~\ref{sec:folding} and~\ref{sec:quiver-hecke-boxes}
give the flag construction and the formulas for determinantial
modules. Section~\ref{sec:ade} solves the recursion for adapted
words. Readers interested in KR characters and inflations can
pass directly from Proposition~\ref{prop:reduced-F-polynomial}
to Section~\ref{sec:kr-characters}.

\subsection*{Use of AI}
The author used ChatGPT 6.3 Astra (OpenAI) to assist in editing
and organizing the manuscript, as well as in developing and
checking the arguments in Proposition~\ref{prop:exponential-support},
Corollary~\ref{cor:infinite-growth}, and
Section~\ref{subsec:kr-multiplicities}. ChatGPT also assisted
with the stabilization argument and the calculations in
Example~\ref{ex:kr-G2-multiplicities}.
The author takes full responsibility for the mathematical results
and the content of the manuscript.

\subsection*{Acknowledgments}
The author thanks Masaki Kashiwara and Ryo Fujita for helpful
discussions and suggestions. The author was supported by the China
Scholarship Council (No.~202506680034) and declares no conflicts
of interest.

\section{Cluster algebras and interval variables}
\label{sec:seed-tori}

\subsection{Positive Laurent expansions}
Let $\mathbf t_0=(\mathbf x,\widetilde B)$ be a seed of geometric
type with $m$ variables, the first $n$ mutable and the remaining
$m-n$ frozen ($0\le n\le m$). Let $\mathcal A$ be the associated
cluster algebra over $\ZZ[x_{n+1},\ldots,x_m]$. Fix an integral
skew-symmetric matrix $\Lambda$ satisfying
\begin{equation}\label{eq:prelim-compatible-pair}
 \widetilde B^{\mathsf T}\Lambda=(S\mid0),\qquad
 S=\operatorname{diag}(s_1,\ldots,s_n),\quad s_i>0.
\end{equation}
We mutate $(\widetilde B,\Lambda)$ as a compatible pair. When
$n=0$, $\widetilde B$ has no columns and the condition is vacuous.

At a seed $\mathbf t$, write
$\widehat{\mathbf y}_{\mathbf t}^{\mathbf e}
=\mathbf x_{\mathbf t}^{\widetilde B_{\mathbf t}\mathbf e}$.
A Laurent polynomial is \emph{pointed} at $\mathbf t$ with extended
$g$-vector $g_{\mathbf t}$ if $\mathbf x_{\mathbf t}^{g_{\mathbf t}}$
has coefficient $1$ and every exponent is of the form
$g_{\mathbf t}+\widetilde B_{\mathbf t}\mathbf e$ with
$\mathbf e\in\ZZ_{\ge0}^n$.
Following Cao \cite{Cao-FInvariant,cao2026partial}, we call an element
of $\mathcal A$ \emph{good} if it is pointed with nonnegative Laurent
coefficients at every seed and its extended $g$-vectors transform by
tropical mutation. Cluster monomials are good.
In the initial seed, each good element $Y$ has an expansion
\[
 Y=\mathbf x^{g_Y}F_Y(\widehat{\mathbf y}),\qquad
 F_Y\in\ZZ_{\ge0}[y_1,\ldots,y_n],\qquad F_Y(\mathbf0)=1 .
\]
Here $\mathbf y$ denotes independent variables and
$\widehat{\mathbf y}=\widehat{\mathbf y}_{\mathbf t_0}$ the corresponding
Laurent monomials. Write $\operatorname{supp}F_Y$ for the exponents
with nonzero coefficient. By \eqref{eq:prelim-compatible-pair},
$\widetilde B$ has independent columns, so each monomial of $Y$
determines a unique $\mathbf e\in\operatorname{supp}F_Y$.

For good elements $X,Y$, assign weight $\alpha^{\mathsf T}\Lambda g_X$
to $\mathbf x^\alpha$. The ordered tropical invariant
$\langle Y,X\rangle_{\rm trop}$ is the maximum weight among the
monomials of $Y$. Taking $\alpha=g_Y+\widetilde B\mathbf e$ gives
\begin{equation}\label{eq:degXY}
 \langle Y,X\rangle_{\rm trop}
 = g_Y^{\mathsf T}\Lambda g_X+
    \max_{\mathbf e\in\operatorname{supp}F_Y}
                 \mathbf e^{\mathsf T}(S\mid0)g_X .
\end{equation}
Cao's $F$-invariant is
\begin{equation}\label{eq:good-element-F-invariant}
 (X\parallel Y)_F=\langle X,Y\rangle_{\rm trop}
                   +\langle Y,X\rangle_{\rm trop}.
\end{equation}
Both invariants can be computed in any seed using its compatible pair
\cite[Theorem~2.20]{cao2026partial}. In \eqref{eq:good-element-F-invariant}
the skew terms of \eqref{eq:degXY} cancel. The remaining maxima are
nonnegative because both supports contain $\mathbf0$.

\begin{lemma}\label{lem:sign-F}
Replacing $(\widetilde B,\Lambda)$ by $(-\widetilde B,-\Lambda)$
preserves the $F$-invariant of any two cluster variables identified
along the same labeled mutation paths. For either sign, the choice
of compatible skew form is immaterial once $S$ is fixed.
\end{lemma}
\begin{proof}
The skew terms cancel in \eqref{eq:good-element-F-invariant}, so
the choice of form affects the result only through $S$.
Reversing the sign interchanges the two summands of the exchange
relation and leaves the compatible diagonal unchanged.
Take a seed $\mathbf t$ containing
$X$ at position $k$. If $k$ is frozen, both maxima vanish. Otherwise
\eqref{eq:degXY} gives
\[
 (X\parallel Y)_F=s_k\max_{\mathbf e\in\operatorname{supp} F_Y^{\mathbf t}}e_k .
\]
For mutable $Y$ this is $s_k$ times an entry of the $F$-matrix
\cite[Proposition~4.13]{Cao-FInvariant}. It is unchanged by reversing
the sign of the exchange matrix
\cite[Theorem~2.8, equation~(2.22)]{FujiwaraGyoda-FMatrices}.
For frozen $Y$ the entry is zero.
\end{proof}

\subsection{The word seed}\label{subsec:word-seed}
Fix the Cartan datum $(C,D)$ of the introduction and a positive
braid word $\mathbf i=(i_1,\ldots,i_r)$ representing
$\sigma_{i_1}\cdots\sigma_{i_r}$. We use the classical specialization
of the word seed $t_0=\mathbf s(\mathbf i)$
\cite[Appendix~A.2]{Bi-Bosonic}. Each position $k$ labels a distinct
initial variable $X_k$, even for consecutive equal letters. Position
$k$ is mutable exactly when its color occurs again to the right.
We keep the word order and index the columns of $\widetilde B$
by the mutable positions. The diagonal entry of $S$ at such a
position $k$ is $2\delta_{i_k}$.

To locate the interval variable $W_A$ of a box $A=[a,b]$ of
color $i$ \cite[Definition~8.3]{Qin}, list the positions of
each color $h$ as $k^h_1<\cdots<k^h_{M_h}$.
The mutation block at step $k=k^h_e$ visits
$k^h_1,\ldots,k^h_{M_h-e}$ in order and is empty if $e=M_h$.
For $a=k^i_e$ and $b=k^i_f$, the variable at $k^i_{f-e+1}$ after
the first $a-1$ blocks is $W_A$ \cite[Definition~9.1]{JungOh-Folding}.
In particular, $W_A=X_b$ when $a^-=0$.

Write $\mathbf e_k$ for the $k$th unit vector. Set $X_0=1$,
$\mathbf e_0=0$ and
\[
 I_{\rm mut}=\{k\mid k^+\le r\},\qquad
 p_\ell(k)=\max\bigl(\{t<k\mid i_t=\ell\}\cup\{0\}\bigr).
\]
For a mutable $k$ of color $h$, the exchange column
\cite[(3.5)]{JungOh-Folding} gives
\begin{equation}\label{eq:word-y-column}
 \widehat y_k
 =\prod_{v=1}^rX_v^{b_{vk}}
 =\frac{X_{k^-}}{X_{k^+}}
   \prod_{\ell\ne h}
   \left(\frac{X_{p_\ell(k^+)}}{X_{p_\ell(k)}}\right)^{-c_{\ell h}} .
\end{equation}
For a box $E=[a,b]$, the pointed expansion is
\begin{equation}\label{eq:word-pointed-expansion}
 g_{W_E}=\mathbf e_b-\mathbf e_{a^-},\qquad
 m_E=\frac{X_b}{X_{a^-}},\qquad W_E=m_E F_E(\widehat{\mathbf y})
\end{equation}
by \cite[Lemma~8.4]{Qin}. Write $F_E=F_{W_E}^{t_0}$, so $F_E=1$
when $a^-=0$.

An \emph{admissible chain of boxes} starts with a singleton.
Enlarge the current interval, called the \emph{envelope}, by one
position at either end until it reaches $[1,r]$. At each step
record the box from the first to the last occurrence of the newly
added color in the envelope. To obtain a chain containing $[a,b]$,
start at $a$ and extend first to $b$.

\subsection{Pinned representatives and generalized minors}
Let $G_C$ be the simply connected minimal complex Kac--Moody group
associated with $C$. Write $B^\pm$ for its opposite Borel subgroups,
$N$ and $N^-$ for their respective unipotent radicals, and
$H=B^+\cap B^-$. We work in the subgroup generated by the simple
root subgroups and use the simply connected root datum for
highest-weight representations. For $j\in J$, let $\alpha_j$, $\alpha_j^\vee$,
$s_j$ and $\Lambda_j$ denote the simple root, simple coroot, simple
reflection and fundamental weight, respectively. The $s_j$ generate
the Weyl group $W$. For the pinned Chevalley generators $E_j,F_j$,
write $x_j(t)=\exp(tE_j)\in N$ and $y_j(t)=\exp(tF_j)\in N^-$.
We use the representatives
\[
 \dot s_j=x_j(-1)y_j(1)x_j(-1).
\]
For $\sigma\in W$, the product $\dot\sigma$ of these representatives
along a reduced expression is well defined by the braid relations.
For $g\in N^- H N$, write $g=[g]_-[g]_0[g]_+$ for its Gauss
decomposition.

Let $L(\Lambda_j)$ be the integrable highest-weight representation
with highest-weight vector $v_{\Lambda_j}$. For
$\gamma=\sigma\Lambda_j$, the vector
$v_\gamma=\dot\sigma v_{\Lambda_j}$ spans the one-dimensional
extremal weight space $L(\Lambda_j)_\gamma$. It depends only on
$\gamma$, since each coset of the stabilizer of $\Lambda_j$ has a
unique minimal-length representative and the pinned lifts of the
simple reflections in the stabilizer fix $v_{\Lambda_j}$.
Let $\xi_\gamma$ be the linear functional taking value $1$ on
$v_\gamma$ and vanishing on all other weight spaces.
For $\gamma,\delta\in W\Lambda_j$, define the generalized and
principal minors by
\[
 \Delta_{\gamma,\delta}(g)=\xi_\gamma(gv_\delta),\qquad
 \Delta_j=\Delta_{\Lambda_j,\Lambda_j}.
\]

\section{Principal minors for positive braid words}
\label{sec:positive-word}

For a fixed word $\mathbf i=(i_1,\ldots,i_r)$, we construct one
sequence of lower unipotent factors for all boxes. The resulting
principal minors satisfy the same normalized $T$-system and initial
conditions as the $F$-polynomials.

\subsection{The principal minor}

For a letter $h$, put
\[
 P_h^-=\langle B^-,x_h(\CC)\rangle,\qquad
 U_h^-=N^-\cap\dot s_h N^-\dot s_h^{-1}.
\]
By $N^-=U_h^-\rtimes y_h(\CC)$, each $n\in N^-$ has a unique
factorization $n=n^{(h)}y_h(v)$ with $n^{(h)}\in U_h^-$.
Since $U_h^-$ is normal in $P_h^-$, we have
$n_t^{(h)}=x_h(t)n^{(h)}x_h(-t)\in U_h^-$. For $t\ne0$, the pinned
copy of $\mathrm{SL}_2$ gives
\[
 x_h(t)y_h(v)\dot s_h
 =\begin{pmatrix}t&-1-tv\\1&-v\end{pmatrix}
 =\begin{pmatrix}1&0\\t^{-1}&1\end{pmatrix}
  \begin{pmatrix}t&0\\0&t^{-1}\end{pmatrix}
  \begin{pmatrix}1&-v-t^{-1}\\0&1\end{pmatrix}.
\]
Multiplying on the left by $n_t^{(h)}$ gives
\begin{equation}\label{eq:rank-one-gauss}
 x_h(t)n\dot s_h
 =\underbrace{n_t^{(h)}y_h(t^{-1})}_{[x_h(t)n\dot s_h]_-}\,
     \alpha_h^\vee(t)\,x_h(-v-t^{-1}).
\end{equation}

For independent parameters $\mathbf u=(u_1,\ldots,u_r)$, set
$U_k=x_{i_k}(u_k)$. Given a box $B=[c,d]$ with $j=i_c$ and
$p=c^-$, define
\begin{equation}\label{eq:multivariate-principal-minor}
 \begin{aligned}
 n_0&=1,\qquad n_k=[U_k n_{k-1}\dot s_{i_k}]_-
                              \quad(1\le k\le r),\\
 \mathcal R_B(\mathbf u)&=\Delta_j(U_d\cdots U_{p+1}n_p).
 \end{aligned}
\end{equation}
By \eqref{eq:rank-one-gauss}, the recursion is defined whenever
all $u_k$ are nonzero. If $p=0$, then $\mathcal R_B=1$ since every
$U_k$ fixes $v_{\Lambda_j}$. For a second box $A=[a,b]$, set
$i=i_a$, $s=a^-$ and
\[
 \epsilon_k^A=\mathbf1_{\{a\le k\le b,\ i_k=i\}},\qquad
 R_{A,B}(z)=\mathcal R_B\bigl(z^{\epsilon_1^A},\ldots,z^{\epsilon_r^A}\bigr).
\]

\begin{theorem}[Principal minor formula]\label{thm:positive-word-minor}
For every positive braid word of symmetrizable type and every box $B$,
\begin{equation}\label{eq:positive-word-full-F}
 \mathcal R_B(\mathbf u)=
 F_B\left(\left(\frac{u_{k^+}}{u_k}\right)_{k\in I_{\rm mut}}\right).
\end{equation}
Substituting $u_k=\prod_{\ell<k,\ i_\ell=i_k}y_\ell$ recovers
$F_B(\mathbf y)$. For every box $A$, $R_{A,B}(z)$ is a nonzero
Laurent polynomial with nonnegative integer coefficients. Put
\[
 q_A(B)=-\operatorname{ord}_{z=0}R_{A,B}(z).
\]
For $\mathbf e\in\operatorname{supp}F_B$, set $e_0=0$ and $e_k=0$
at each frozen position $k$. Then
\begin{equation}\label{eq:positive-word-support}
 q_A(B)=\max_{\mathbf e\in\operatorname{supp}F_B}(e_b-e_s).
\end{equation}
If $a\le c$, then $q_B(A)=0$ and
\begin{equation}\label{eq:positive-word-main}
 \tfrac12(W_A\parallel W_B)_F
    =\delta_i q_A(B)
    =-\delta_i\,\operatorname{ord}_{z=0}R_{A,B}(z).
\end{equation}
\end{theorem}

\subsection{The normalized \texorpdfstring{$T$}{T}-system}

Let $I_j(x,y)$ be the box from the first to the last occurrence of
$j$ in $(x,y)$, or $\emptyset$ if $j$ is absent. A box with reversed
endpoints is also empty. We set
\[
 W_\emptyset=m_\emptyset=F_\emptyset=\mathcal R_\emptyset=1,
 \qquad q_A(\emptyset)=0 .
\]

\begin{lemma}\label{lem:normalized-box-T}
For $x<y$ with $i_x=i_y=h$, the $F$-polynomials in the initial
seed satisfy
\begin{equation}\label{eq:normalized-box-T}
 F_{[x^+,y]}F_{[x,y^-]}
 =F_{[x,y]}F_{[x^+,y^-]}
  +\left(\prod_{\substack{x\le k<y\\i_k=h}}y_k\right)
       \prod_{j\ne h}F_{I_j(x,y)}^{-c_{jh}} .
\end{equation}
\end{lemma}
\begin{proof}
The classical $T$-system \cite[Proposition~8.6]{Qin},
\cite[(9.3)]{JungOh-Folding} reads
\begin{equation}\label{eq:classical-T}
 W_{[x^+,y]}W_{[x,y^-]}
 =W_{[x,y]}W_{[x^+,y^-]}+
      \prod_{j\ne h}W_{I_j(x,y)}^{-c_{jh}}.
\end{equation}
Substitute $W_E=m_E F_E(\widehat{\mathbf y})$. The first two products
have the same monomial factor
\[
 m_{[x^+,y]}m_{[x,y^-]}=m_{[x,y]}m_{[x^+,y^-]}
 =\frac{X_yX_{y^-}}{X_xX_{x^-}}.
\]
For $j\ne h$ we have $m_{I_j(x,y)}=X_{p_j(y)}/X_{p_j(x)}$.
Multiplying \eqref{eq:word-y-column} over the occurrences of $h$
in $[x,y)$ gives
\[
 \begin{aligned}
 \prod_{\substack{x\le k<y\\ i_k=h}}\widehat y_k
 &=\frac{X_{x^-}X_x}{X_{y^-}X_y}
   \prod_{j\ne h}
       \left(\frac{X_{p_j(y)}}{X_{p_j(x)}}\right)^{-c_{jh}}\\
 &=\frac{\prod_{j\ne h}m_{I_j(x,y)}^{-c_{jh}}}
          {m_{[x^+,y]}m_{[x,y^-]}} .
 \end{aligned}
\]
Dividing by the common monomial gives \eqref{eq:normalized-box-T}
at $\widehat{\mathbf y}$. The columns of the extended exchange matrix
are independent by \eqref{eq:prelim-compatible-pair}, so the monomials
$\widehat y_k$ are algebraically independent.
\end{proof}

\begin{proof}[Proof of Theorem~\ref{thm:positive-word-minor}]
We show that the principal minors satisfy \eqref{eq:normalized-box-T}
after the substitution $y_k=u_{k^+}/u_k$. Fix $x<y$ of color $h$
and set
\[
 g=U_{y-1}\cdots U_x n_{x-1},\qquad
 \lambda=\Lambda_h,\qquad \mu=s_h\lambda .
\]
Write $D_{\alpha,\beta}=\xi_\alpha(gv_\beta)$ for
$\alpha,\beta\in\{\lambda,\mu\}$. Applying \eqref{eq:rank-one-gauss}
to highest-weight vectors gives
\[
 n_k v_{\Lambda_j}=U_k n_{k-1}v_{\Lambda_j}\quad(i_k\ne j),
 \qquad
 n_x v_\lambda=u_x^{-1}U_x n_{x-1}v_\mu .
\]
Since $\langle\alpha_h^\vee,\Lambda_j\rangle=\delta_{hj}$,
the weight space $L(\Lambda_j)_{\Lambda_j-m\alpha_h}$
vanishes for $m>\delta_{hj}$. Hence
\[
 \xi_{\Lambda_j}U_k=\xi_{\Lambda_j}
 \qquad\text{if }i_k\ne j.
\]
Moreover, for $\lambda=\Lambda_h$ and
$\mu=s_h\lambda=\lambda-\alpha_h$, our choice of pinning gives
\[
 v_\mu=F_hv_\lambda,\qquad E_hv_\mu=v_\lambda.
\]
It follows that $\xi_\lambda E_h=\xi_\mu$ and
$\xi_\lambda E_h^m=0$ for $m\ge2$. Therefore
\[
 \xi_\lambda U_y
 =\xi_\lambda\exp(u_yE_h)
 =\xi_\lambda+u_y\xi_\mu.
\]

For $j\ne h$, expand $n_{x-1}v_{\Lambda_j}$ back to
$n_{p_j(x)}v_{\Lambda_j}$. If $j$ occurs in $(x,y)$, the factors
after its last occurrence drop out on the left, giving
\[
 \Delta_j(g)=\Delta_j(U_{p_j(y)}\cdots U_{p_j(x)+1}n_{p_j(x)})
           =\mathcal R_{I_j(x,y)} .
\]
If $j$ is absent, then $\Delta_j(g)=\Delta_j(n_{x-1})=1$.
For $h$ the same identities give
\[
 \begin{aligned}
 \mathcal R_{[x^+,y]}&=(D_{\lambda,\mu}+u_yD_{\mu,\mu})/u_x,
 &\mathcal R_{[x,y^-]}&=D_{\lambda,\lambda},\\
 \mathcal R_{[x,y]}&=D_{\lambda,\lambda}+u_yD_{\mu,\lambda},
 &\mathcal R_{[x^+,y^-]}&=D_{\lambda,\mu}/u_x .
 \end{aligned}
\]
When $y=x^+$, the last entry is $\xi_\lambda(n_xv_\lambda)=1$.

For any $g$ in the subgroup generated by the simple root subgroups,
the corresponding matrix coefficients satisfy
\begin{equation}\label{eq:principal-determinant}
 D_{\lambda,\lambda}D_{\mu,\mu}-D_{\lambda,\mu}D_{\mu,\lambda}
   =\prod_{j\ne h}\Delta_j(g)^{-c_{jh}} .
\end{equation}
Indeed, $v_\lambda\wedge v_\mu$ is a highest-weight vector.
The raising operator $E_h$ sends $v_\mu$ to $v_\lambda$, and the
other simple raising operators kill both vectors. The left side
is the principal coefficient of this wedge. Its weight
$2\Lambda_h-\alpha_h$ agrees with $\sum_{j\ne h}(-c_{jh})\Lambda_j$
on the simple coroots. Thus the two sides agree on the Gauss cell
of the subgroup, and hence on the whole subgroup by regularity.
Applying \eqref{eq:principal-determinant} to our $g$ yields
\[
 \mathcal R_{[x^+,y]}\mathcal R_{[x,y^-]}
 -\mathcal R_{[x,y]}\mathcal R_{[x^+,y^-]}
 =\frac{u_y}{u_x}\prod_{j\ne h}\mathcal R_{I_j(x,y)}^{-c_{jh}} .
\]
The coefficient $u_y/u_x$ is the telescoping product of the ratios
$u_{k^+}/u_k$ over $x\le k<y$ of color $h$.

Both families have value $1$ on the initial boxes. For $B=[c,d]$
with $c^->0$, take $x=c^-$ and $y=d$ and solve for the factor
indexed by $[x^+,y]=B$. All other nonempty boxes precede $B$ in
lexicographic order of $(d,c)$. By induction the divisor is a
specialization of an $F$-polynomial with nonnegative coefficients
and constant term $1$, so it is nonzero. This proves
\eqref{eq:positive-word-full-F}. The substitution in the theorem
recovers $F_B$ since it gives $u_{k^+}=u_k y_k$ for every mutable $k$.

For the specialization attached to $A$ we have
\[
 \epsilon_{k^+}^A-\epsilon_k^A
   =\mathbf1_{\{k=s\}}-\mathbf1_{\{k=b\}}
   \qquad(k\in I_{\rm mut}).
\]
Writing $F_B=\sum_{\mathbf e} f_{\mathbf e}\mathbf y^{\mathbf e}$ gives
\begin{equation}\label{eq:positive-word-specialization}
 R_{A,B}(z)=\sum_{\mathbf e} f_{\mathbf e}z^{e_s-e_b},
 \qquad f_{\mathbf0}=1,\qquad f_{\mathbf e}\in\ZZ_{\ge0}.
\end{equation}
There is no cancellation, so taking the order at zero proves
\eqref{eq:positive-word-support}.

Let $g^\circ$ denote the mutable part of an extended $g$-vector.
Since $g_{W_A}=\mathbf e_b-\mathbf e_s$ is supported on positions
of color $i$, we obtain
\[
 \max_{\mathbf e\in\operatorname{supp}F_B}
          \mathbf e^{\mathsf T}Sg_{W_A}^{\circ}
 =2\delta_i\max_{\mathbf e\in\operatorname{supp}F_B}(e_b-e_s)
 =2\delta_i q_A(B).
\]
Adding the two ordered pairings in \eqref{eq:degXY} cancels the skew
terms. Hence \eqref{eq:good-element-F-invariant} gives, in either
endpoint order,
\begin{equation}\label{eq:positive-word-both-orders}
 \tfrac12(W_A\parallel W_B)_F
 =\delta_i q_A(B)+\delta_j q_B(A).
\end{equation}
If $a\le c$, the factor $n_s$ in $R_{B,A}$ uses only positions
$k\le s=a^-<c$, where all parameters are $1$. The remaining root
subgroup factors have parameters $1$ or $z$. Since their raising
operators act locally nilpotently, $R_{B,A}\in\CC[z]$. Its constant
term is at least $1$ by \eqref{eq:positive-word-specialization}.
Thus $q_B(A)=0$, proving \eqref{eq:positive-word-main}.
\end{proof}

\subsection{Donaldson--Thomas \texorpdfstring{$F$}{F}-polynomials}
\label{subsec:dt-F-polynomials}

Relabel the terminal seed of a reddening sequence for the principal
part of the word seed so that its mutable $G$-matrix is $-I$. For
$k\in I_{\rm mut}$, the Donaldson--Thomas (DT) $F$-polynomial
$F^{\mathrm{DT}}_{k,\mathbf i}$ is the $F$-polynomial at $t_0$
of the terminal variable with mutable $g$-vector $-\mathbf e_k$.
For the quiver case, see \cite[Definition~26 and (4)]{Weng-DT}.

\begin{corollary}[DT $F$-polynomials of word seeds]
\label{cor:dt-F-polynomials}
Let $\mathbf i$ be any positive braid word of symmetrizable type.
For $k\in I_{\rm mut}$, put $j=i_k$,
$k_{\max}=\max\{s\le r\mid i_s=j\}$ and $B_k=[k^+,k_{\max}]$.
With $u_s=\prod_{\ell<s,\,i_\ell=i_s}y_\ell$ and $n_k$ as in
\eqref{eq:multivariate-principal-minor}, we have
\[
 F^{\mathrm{DT}}_{k,\mathbf i}(\mathbf y)
 =F_{B_k}(\mathbf y)
 =\Delta_j\bigl(x_{i_r}(u_r)\cdots x_{i_{k+1}}(u_{k+1})n_k\bigr).
\]
Conversely, for any box $B=[c,d]$ with $p=c^->0$, put
$\mathbf i_{\le d}=(i_1,\ldots,i_d)$. Then
\[
 F_B(\mathbf y)
 =F^{\mathrm{DT}}_{p,\mathbf i_{\le d}}
       \bigl((y_s)_{s^+\le d}\bigr)
 =\left.F^{\mathrm{DT}}_{p,\mathbf i}(\mathbf y)
   \right|_{y_s=0\ \text{for }s\in I_{\rm mut},\,s^+>d}.
\]
\end{corollary}

\begin{proof}
By \cite[Proposition~8.7 and the preceding paragraph]{Qin}, the
mutation blocks in Section~\ref{subsec:word-seed} form a reddening
sequence. After relabeling, the terminal variable at $k$ is
$W_{B_k}$ with extended $g$-vector
$\mathbf e_{k_{\max}}-\mathbf e_k$. Since $k_{\max}$ is frozen,
its mutable part is $-\mathbf e_k$. Apply
Theorem~\ref{thm:positive-word-minor} to $B_k$.
For $h\ne j$, the weight $\Lambda_j-\alpha_h$ does not occur in
$L(\Lambda_j)$, so $\xi_{\Lambda_j}x_h(t)=\xi_{\Lambda_j}$.
Thus the product in the principal minor extends from $k_{\max}$ to $r$.

In the prefix ending at $d$, the successor of $p$ is $c$ and
the last occurrence of $i_p$ is $d$. The principal minor for $B$
uses only $u_1,\ldots,u_d$, so it is the same for the prefix and
the full word. For the last equality, replace $u_s$ by
$z^{\max(s-d,0)}u_s$ in \eqref{eq:positive-word-full-F} for $B_p$.
At $z=0$ the factor $n_p$ is unchanged and all root subgroup
factors beyond $d$ become the identity. On the polynomial side,
$u_{s^+}/u_s$ acquires the factor
$z^{\max(s^+-d,0)-\max(s-d,0)}$, whose exponent is positive
exactly when $s^+>d$. This gives the stated specialization.
\end{proof}

In symmetric type the specialization agrees with Weng's restriction
formula for full subquivers \cite[Proposition~30]{Weng-DT}.

\subsection{A tropical recursion for the \texorpdfstring{$F$}{F}-invariant}
\label{subsec:tropical-recursion}

Fix $A=[a,b]$ and abbreviate $\epsilon_k^A$ to $\epsilon_k$.

\begin{theorem}[Tropical recursion]\label{thm:tropical-box-recursion}
Let $\mathbf i$ be a positive braid word of symmetrizable type.
For $k_{\min}=\min\{\ell\le k\mid i_\ell=i_k\}$, set
$q_A([k_{\min},k])=0$. For $x<y$ with $i_x=i_y=h$, we have
\begin{equation}\label{eq:box-tropical-recursion}
 \begin{aligned}
 &q_A([x^+,y])+q_A([x,y^-])\\
 &\quad=\max\left\{
 \begin{aligned}
 &q_A([x,y])+q_A([x^+,y^-]),\\
 &\epsilon_x-\epsilon_y+
     \sum_{j\ne h}(-c_{jh})q_A(I_j(x,y))
 \end{aligned}
 \right\}
 \end{aligned}
\end{equation}
Together with the initial values, this recursion determines $q_A(B)$
for all boxes $B$ in $O(r^2|J|)$ integer operations.
For $B=[c,d]$ with $a\le c$, it gives
$(W_A\parallel W_B)_F=2\delta_{i_a}q_A(B)$.
\end{theorem}

\begin{proof}
In \eqref{eq:normalized-box-T}, set $y_k=u_{k^+}/u_k$ with
$u_k=z^{\epsilon_k}$. The coefficient of the second product becomes
\[
 \prod_{\substack{x\le k<y\\i_k=h}}y_k
 =\frac{u_y}{u_x}=z^{\epsilon_y-\epsilon_x}.
\]
By \eqref{eq:positive-word-full-F} every $F_E$ becomes $R_{A,E}(z)$.
For nonzero Laurent polynomials $f,g$ with nonnegative coefficients,
write $\nu(f)=-\operatorname{ord}_{z=0}f$. Then
\[
 \nu(fg)=\nu(f)+\nu(g),\qquad
 \nu(f+g)=\max\{\nu(f),\nu(g)\},\qquad
 \nu(z^{\epsilon_y-\epsilon_x})=\epsilon_x-\epsilon_y .
\]
This proves \eqref{eq:box-tropical-recursion}. The initial variables
have $F$-polynomial $1$, giving the stated initial values.

Process $B=[c,d]$ in increasing lexicographic order of $(d,c)$.
When $c^->0$, set $x=c^-$ and $y=d$. The unknown is
$q_A([x^+,y])=q_A(B)$. The box $[x,y]$ starts before $c$, and all
other nonempty boxes on the right and $[x,y^-]$ end before $d$.
Thus each step uses only previously computed values.
Two scans of the word tabulate the next and preceding occurrences of
each color in $O(r|J|)$ operations. Each of the at most $r(r+1)/2$
boxes then needs $O(|J|)$ integer operations. The last assertion is
\eqref{eq:positive-word-main}.
\end{proof}

\subsection{Examples}

\begin{example}[A repeated letter]\label{ex:positive-word-rank-one}
For a word of one color $i$, \eqref{eq:rank-one-gauss} gives
$n_k=y_i(u_k^{-1})$. For $p>0$ we obtain
\[
 \mathcal R_B(\mathbf u)=1+u_p^{-1}\sum_{k=p+1}^d u_k,\qquad
 F_B(\mathbf y)=1+\sum_{k=p+1}^d y_p\cdots y_{k-1}.
\]
For $\mathbf i=(i,i,i)$ and $A=[1,1]$, this gives
$R_{A,[2,2]}(z)=1+z^{-1}$ and $R_{A,[3,3]}(z)=2$.
\end{example}

\begin{example}[A word in type $C_2$]
\label{ex:positive-word-c2}
Take $c_{12}=-2$, $c_{21}=-1$, $(\delta_1,\delta_2)=(1,2)$ and
$\mathbf i=(2,1,1,2,1)$. For $A=[1,1]$ and $B=[3,5]$ we have
$i=2$, $j=1$ and $p=2$. In the standard representation of
$\mathrm{Sp}_4$ with basis $(e_1,e_2,e_{-2},e_{-1})$, use
\[
 x_1(t)=I+t(E_{12}-E_{34}),\qquad
 x_2(t)=I+tE_{23},\qquad y_h(t)=x_h(t)^{\mathsf T}.
\]
Since $n_1=y_2(u_1^{-1})$, \eqref{eq:rank-one-gauss} gives
\[
 \begin{aligned}
 n_2e_1
 &=u_2^{-1}x_1(u_2)(e_2+u_1^{-1}e_{-2})
   =e_1+u_2^{-1}e_2+(u_1u_2)^{-1}e_{-2},\\
 \mathcal R_B(\mathbf u)
 &=e_1^{\mathsf T}x_1(u_5)x_2(u_4)x_1(u_3)n_2e_1
   =1+\frac{u_3}{u_2}+\frac{u_5}{u_2}+\frac{u_4u_5}{u_1u_2}.
 \end{aligned}
\]
Thus \eqref{eq:positive-word-full-F} gives
\[
 (y_1,y_2,y_3)=
 \left(\frac{u_4}{u_1},\frac{u_3}{u_2},\frac{u_5}{u_3}\right),
 \qquad F_B=1+y_2+y_2y_3+y_1y_2y_3 .
\]
The specialization for $A$ is $(y_1,y_2,y_3)=(z^{-1},1,1)$, so
\[
 R_{A,B}(z)=3+z^{-1},\qquad
 (W_A\parallel W_B)_F=-2\delta_2\operatorname{ord}_{z=0}(3+z^{-1})=4 .
\]
For $A'=[3,3]$ the same polynomial gives
$R_{A',B}(z)=F_B(1,z,z^{-1})=3+z$. Thus $W_B$ is compatible
with $W_{A'}$ and incompatible with $W_A$.

To recover the first pairing from \eqref{eq:box-tropical-recursion},
note that only $\epsilon_1$ is nonzero for $A$. Taking
$(x,y)=(2,3),(1,4),(2,5)$ in order gives
\[
 \begin{aligned}
 q_A([3,3])&=\max\{0,0\}=0,\\
 q_A([4,4])&=\max\{0,1+2q_A([2,3])\}=1,\\
 q_A([3,5])&=\max\{q_A([3,3]),q_A([4,4])\}-q_A([2,3])=1 .
 \end{aligned}
\]
Consequently $(W_A\parallel W_{[3,5]})_F=2\delta_2=4$.
\end{example}

\subsection{Exponential growth of the support in type \texorpdfstring{$A_2$}{A2}}

The recursion in Theorem~\ref{thm:tropical-box-recursion} avoids
expanding $F_B$. Even for a singleton in rank two, its support
can grow exponentially with the word length.

\begin{proposition}\label{prop:exponential-support}
In type $A_2$, let $\mathbf i=(1,1,1,2,2,2)^m(1)$ with $m\ge1$,
$r=6m+1$ and $B=[r,r]$. Then
\[
 \bigl|\operatorname{supp}F_B\bigr|=F_B(\mathbf1)=3\cdot4^{m-1}-1 .
\]
\end{proposition}
\begin{proof}
Keep the $u_k$ independent. In $\mathrm{SL}_3$ write
\[
 n_k=\begin{pmatrix}1&0&0\\ a_k&1&0\\ c_k&b_k&1\end{pmatrix},
 \qquad e_k=a_kb_k-c_k .
\]
By \eqref{eq:rank-one-gauss}, the update from step $k-1$ to step $k$
with $t=u_k$ is
\[
 (a,b,c,e)\longmapsto
 \begin{cases}
 (t^{-1},\,b+te,\,b/t,\,e),&i_k=1,\\
 (a+tc,\,t^{-1},\,c,\,a/t),&i_k=2 .
 \end{cases}
\]
The four entries start at zero. At each addition, the two summands
have distinct powers of the new variable $t$. Thus all four Laurent
polynomials have coefficients in $\{0,1\}$.

Here $p=r^-=6m-3$. For $p<k<r$ we have $i_k=2$, so
$n_k v_{\Lambda_1}=U_k n_{k-1}v_{\Lambda_1}$. Hence
\[
 \mathcal R_B=\Delta_1(U_r n_{r-1})=1+u_r a_{r-1}.
\]
The substitution $y_k\mapsto u_{k^+}/u_k$ is injective on monomials,
as the exponents can be recovered successively along each color.
Theorem~\ref{thm:positive-word-minor} therefore gives
$|\operatorname{supp}F_B|=F_B(\mathbf1)$.

Set every $u_k=1$. With $s=b+2e$, one block $(1,1,1,2,2,2)$ sends
\[
 (a,b,c,e)\longmapsto(1+3s,1,s,1+2s).
\]
Thus $s_m=b_{6m}+2e_{6m}$ satisfies $s_0=0$ and
$s_m=3+4s_{m-1}=4^m-1$. It follows that
$F_B(\mathbf1)=1+a_{6m}=2+3s_{m-1}=3\cdot4^{m-1}-1$.
\end{proof}

\section{Reduced words and trail formulas}
\label{sec:unipotent-subgroups}

Let $\mathbf i=(i_1,\ldots,i_r)$ be reduced in the Weyl group
of the symmetrizable Cartan matrix $C$. Write
$w_{\le k}=s_{i_1}\cdots s_{i_k}$, $w_{\le0}=1$ and $u=w_{\le r}^{-1}$.
For boxes $A=[a,b]$ and $B=[c,d]$, set
\[
 X=W_A,\qquad Y=W_B,\qquad i=i_a,\quad j=i_c,\quad s=a^-,\quad p=c^- .
\]
Reducedness lets us replace the Gauss factor of
Section~\ref{sec:positive-word} by an extremal vector and compute
$(X\parallel Y)_F$ using the trail minimum \eqref{eq:intro-trail-minimum}.

\subsection{Chamber and interval minors}

In the pinned group $G_C$ of Section~\ref{sec:seed-tori}, put
\[
 N(u)=N\cap\dot u^{-1}N^-\dot u,\qquad
 N^u=N\cap B^-\dot u B^-,\qquad
 D_{\gamma,\delta}=\Delta_{\gamma,\delta}|_{N(u)} .
\]
The chamber minors are
\begin{equation}\label{eq:unipotent-chamber-minors}
 D_k=D_{\Lambda_{i_k},w_{\le k}\Lambda_{i_k}}\quad(1\le k\le r),
 \qquad D_0=1 .
\end{equation}
The triangular change of coordinates in \eqref{eq:chamber-monomial-C}
below proves their algebraic independence. Identifying $X_k$ with
$D_k$ gives
\begin{equation}\label{eq:interval-minor-identification}
 W_B=D[c,d]:=D_{w_{\le p}\Lambda_j,w_{\le d}\Lambda_j}.
\end{equation}

To see this, fix $x<y$ of color $h$ and apply
\eqref{eq:principal-determinant} to
$g=\dot w_{\le x-1}^{-1}n\dot w_{\le y-1}$, $n\in N(u)$.
For $\lambda=\Lambda_h$ and $\mu=s_h\lambda$, the matrix of minors
with row and column weights $\lambda,\mu$ is
\[
 \begin{pmatrix}
 D[x,y^-] & D[x,y]\\
 D[x^+,y^-] & D[x^+,y]
 \end{pmatrix}(n).
\]
Reducedness gives $\dot w_{\le y-1}v_\mu=v_{w_{\le y}\lambda}$
and the analogous identity for the coefficient functionals on the left.
For $\ell\ne h$ we have $\Delta_\ell(g)=D[I_\ell(x,y)](n)$, since
the reflections between consecutive occurrences of $\ell$ fix
$\Lambda_\ell$. Empty intervals give $1$
because $\Delta_{\gamma,\gamma}(n)=1$. The minors therefore satisfy
\eqref{eq:classical-T} with initial values $D_k$. Induction on
$(d,c)$ in lexicographic order proves \eqref{eq:interval-minor-identification}.

\subsection{The prefix minor and the initial \texorpdfstring{$F$}{F}-polynomial}
\label{subsec:reduced-F-polynomial}

For $k>0$ write $\omega_k=\Lambda_{i_k}$ and set
\[
 m_{\ell k}=\langle\alpha_{i_\ell}^\vee,
                  s_{i_{\ell+1}}\cdots s_{i_k}\omega_k\rangle
       \quad(1\le\ell\le k),\qquad m_{\ell k}=0\quad(\ell>k).
\]
Also set $m_{\ell0}=0$ for $\ell>0$. The \emph{prefix minor} is
\[
 P_{p,d}^{(j),C}(\mathbf t)=
 \Delta_{\Lambda_j,w_{\le p}\Lambda_j}
       \bigl(x_{i_d}(t_d)\cdots x_{i_1}(t_1)\bigr).
\]
We evaluate this minor in $G_C$, since the product need not lie in $N(u)$.

\begin{proposition}\label{prop:reduced-F-polynomial}
In the initial chamber seed $t_0$ we have
\begin{equation}\label{eq:reduced-F-polynomial}
 F_B\left(\left(\frac{t_{k^+}}{t_k}\right)_{k^+\le r}\right)
 =\left(\prod_{k=1}^p t_k^{-m_{kp}}\right)P_{p,d}^{(j),C}(\mathbf t),
 \qquad F_B=F_Y^{t_0}.
\end{equation}
\end{proposition}
\begin{proof}
Use $u_k=t_k$ in \eqref{eq:multivariate-principal-minor}. For
$0\le k\le p$ let $\nu_k=s_{i_{k+1}}\cdots s_{i_p}\Lambda_j$.
For $1\le k\le p$, the inverse of this suffix sends
$\alpha_{i_k}$ to a positive root, by reducedness. Thus $v_{\nu_k}$
is highest in its $i_k$-string, $m_{kp}\ge0$, and
$v_{\nu_{k-1}}=\dot s_{i_k}v_{\nu_k}$. The last factor in
\eqref{eq:rank-one-gauss} belongs to $x_{i_k}(\CC)$, so it fixes
$v_{\nu_k}$. It follows that
\[
 x_{i_k}(t_k)n_{k-1}v_{\nu_{k-1}}
    =n_k\alpha_{i_k}^\vee(t_k)v_{\nu_k}
    =t_k^{m_{kp}}n_kv_{\nu_k}.
\]
Iterating from $n_0=1$ and applying
$\xi_{\Lambda_j}x_{i_d}(t_d)\cdots x_{i_{p+1}}(t_{p+1})$ gives
\[
 P_{p,d}^{(j),C}(\mathbf t)
    =\left(\prod_{k=1}^p t_k^{m_{kp}}\right)\mathcal R_B(\mathbf t).
\]
Now apply \eqref{eq:positive-word-full-F} of
Theorem~\ref{thm:positive-word-minor}. For $p=0$ both sides of
\eqref{eq:reduced-F-polynomial} are $1$.
\end{proof}

Only the prefix through $p=c^-$ needs to be reduced. We use
\eqref{eq:reduced-F-polynomial} with an arbitrary continuation
in Section~\ref{sec:kr-characters}.

For $k\in I_{\rm mut}$, set $h=i_k$ and
$u_v=\prod_{\ell<v,\,i_\ell=i_v}y_\ell$. Applying the proposition
to $B_k$ in Corollary~\ref{cor:dt-F-polynomials} gives
\[
 F^{\mathrm{DT}}_{k,\mathbf i}(\mathbf y)
 =\left(\prod_{\ell=1}^k u_\ell^{-m_{\ell k}}\right)
 \Delta_{\Lambda_h,w_{\le k}\Lambda_h}
 \bigl(x_{i_r}(u_r)\cdots x_{i_1}(u_1)\bigr).
\]
The product extends to $r$ because the remaining letters have colors
$g\ne h$, for which $\xi_{\Lambda_h}x_g(t)=\xi_{\Lambda_h}$.

\begin{remark}[The inverse twist]
On $N^u$ the prefix minor represents $D[c,d]/D_d$ in inverse-twist
coordinates. Let $\pi_u\colon N^u\to N(u)$ denote projection onto
the first factor of $N=N(u)(N\cap\dot u^{-1}N\dot u)$.
For the pinned transpose $\mathsf T$, set
\[
 \eta_u(n)=[\dot u n^{\mathsf T}]_+,\qquad
 z(\mathbf t)=\eta_u^{-1}\bigl(x_{i_r}(t_r)\cdots x_{i_1}(t_1)\bigr),
 \qquad \mathbf t\in(\CC^\times)^r .
\]
The twist $\eta_u$ is an automorphism of $N^u$
\cite[Proposition~2.20]{KimuraOya-Twist}.
Write $D_k'=(\pi_u^*D_k)(z(\mathbf t))$, with $D_0'=1$.
Every inversion of $w_{\le k}^{-1}$ is an inversion of $u$, so
the second factor of $N$ fixes $v_{w_{\le k}\omega_k}$. Thus
$\pi_u^*D_k$ is the restriction of the group minor.
Transposing the Chamber Ansatz
\cite[Theorem~3.5 and Corollary~3.7]{Oya-Chamber} at $q=1$ gives,
for $h=i_k$,
\begin{equation}\label{eq:chamber-monomial-C}
 D_k'=\prod_{\ell=1}^k t_\ell^{-m_{\ell k}},\qquad
 t_k^{-1}=D_{k^-}'D_k'\prod_{\ell\ne h}(D_{p_\ell(k)}')^{c_{\ell h}} .
\end{equation}
The first identity is triangular with $m_{kk}=1$. Dividing the
second at $k$ by its counterpart at $k^+$ gives
$\widehat y_k=t_{k^+}/t_k$ by \eqref{eq:word-y-column}. For
$\varphi_Y=\pi_u^*D[c,d]$, equations \eqref{eq:word-pointed-expansion}
and \eqref{eq:reduced-F-polynomial} now yield
\begin{equation}\label{eq:inverse-twist-prefix}
 \varphi_Y(z(\mathbf t))
 =\frac{D_d'}{D_p'}F_B\bigl((t_{k^+}/t_k)_{k^+\le r}\bigr)
 =D_d'P_{p,d}^{(j),C}(\mathbf t).
\end{equation}
\end{remark}

\subsection{Trails and the Weyl group term}
\label{subsec:generalized-minor-trails}

Set $d_0=0$ and $d_k=\omega_k-w_{\le k}\omega_k$ for $k>0$.
Write $P=P_{p,d}^{(j),C}$ and $\mu=w_{\le p}\Lambda_j$.
Let $\mathcal T_{p,d}^{(j)}$ be the set of exponent vectors
$\mathbf h\in\ZZ_{\ge0}^d$ satisfying
\begin{equation}\label{eq:prefix-trail-condition}
 \sum_{k=1}^d h_k\alpha_{i_k}=\Lambda_j-\mu=d_p,\qquad
 E_{i_d}^{(h_d)}\cdots E_{i_1}^{(h_1)}v_\mu\ne0 .
\end{equation}
Here $E_h^{(m)}=E_h^m/m!$ for the simple raising operator $E_h$.
These vectors encode trails from $\Lambda_j$ to $\mu$ for
$(i_d,\ldots,i_1)$. We index the exponents in the order in which
the operators act on $v_\mu$, so the weight after $k$ steps is
$\mu+\sum_{t\le k}h_t\alpha_{i_t}$.
Expanding the root subgroups and using the one-dimensional highest
weight space gives
\[
 [\mathbf t^{\mathbf h}]P=
 \xi_{\Lambda_j}\bigl(E_{i_d}^{(h_d)}\cdots E_{i_1}^{(h_1)}v_\mu\bigr),
 \qquad \operatorname{supp}P=\mathcal T_{p,d}^{(j)} .
\]
Compare \cite[Theorem~5.8(i)]{BZ-Trails} in finite type.

Extend $\mathbf e\in\operatorname{supp}F_B$ by zero at $0$ and
at frozen positions, and $\mathbf h\in\mathcal T_{p,d}^{(j)}$ by
zero after $d$. By Proposition~\ref{prop:reduced-F-polynomial},
the substitution in \eqref{eq:reduced-F-polynomial} gives a
coefficient-preserving bijection of supports
\begin{equation}\label{eq:prefix-trail-exponents}
 h_k=m_{kp}+e_{k^-}-e_k,\qquad
 [\mathbf t^{\mathbf h}]P=[\mathbf y^{\mathbf e}]F_B .
\end{equation}
The first identity recovers $\mathbf e$ recursively along each
color. Thus positivity of $F_B$ gives positivity of $P$, and the
constant term of $F_B$ corresponds to
$\mathbf m_p=(m_{1p},\ldots,m_{dp})$ with coefficient $1$.

For a formula symmetric in the two boxes, use the form
$(\alpha_h,\lambda)_C=\delta_h\langle\alpha_h^\vee,\lambda\rangle$.
Define a skew-symmetric matrix $\lambda^C$ by $\lambda^C_{0k}=0$ and
$\lambda^C_{k\ell}=(d_k,\omega_\ell+w_{\le\ell}\omega_\ell)_C$
for $1\le k<\ell\le r$. Set
\begin{equation}\label{eq:intro-sigma}
 \sigma_C(X,Y)=\tfrac12\bigl((d_p,d_b-d_s)_C+(d_s,d_d-d_p)_C
                  -\lambda^C_{d,s}-\lambda^C_{b,p}\bigr).
\end{equation}

\begin{theorem}\label{thm:cluster-trail}
For either order of the boxes,
\begin{equation}\label{eq:unordered-cluster-trail}
 \tfrac12(X\parallel Y)_F
 =\sigma_C(X,Y)-\delta_i\trm^C(X,Y)-\delta_j\trm^C(Y,X).
\end{equation}
If $a\le c$, then $\trm^C(Y,X)=0$ and
\begin{equation}\label{eq:ordered-cluster-trail}
 \tfrac12(X\parallel Y)_F
 =\sigma_C(X,Y)-\delta_i\trm^C(X,Y)
 =\delta_i\left(\sum_{\substack{a\le k\le b\\i_k=i}}m_{kp}
                  -\trm^C(X,Y)\right).
\end{equation}
\end{theorem}

\begin{proof}
Set $M_A(B)=\sum_{a\le k\le b,\,i_k=i}m_{kp}$. Summing
\eqref{eq:prefix-trail-exponents} at these positions gives
$M_A(B)+e_s-e_b$. Taking the minimum in
\eqref{eq:intro-trail-minimum} and using \eqref{eq:positive-word-support}
therefore yields
\begin{equation}\label{eq:prefix-trail-cost}
 q_A(B)=M_A(B)-\trm^C(X,Y).
\end{equation}
If $a\le c$, then $s<a\le c$, so $M_B(A)=0$ and the trail
$\mathbf m_s$ for $X$ has zero cost on $B$. Hence $\trm^C(Y,X)=0$.

To evaluate $M_A(B)$, set
$T_{k\ell}=\sum_{t\le\min(k,\ell),\,i_t=i_\ell}m_{tk}$
for $k,\ell>0$, with $T_{k0}=T_{0\ell}=0$ also at $k=\ell=0$.
The differences of the
successive suffix weights telescope to
\[
 \sum_{t=1}^h m_{tk}\alpha_{i_t}
   =(w_{\le h}^{-1}-1)w_{\le k}\omega_k\qquad(0\le h\le k).
\]
Pairing with $\omega_\ell$ at $h=\min(k,\ell)$ gives
\[
 \delta_{i_\ell}T_{k\ell}=
 \begin{cases}
  (d_k,\omega_\ell)_C,& k\le\ell,\\
  -(w_{\le k}\omega_k,d_\ell)_C,& \ell<k .
 \end{cases}
\]
By the definition of $\lambda^C$ preceding \eqref{eq:intro-sigma},
\begin{equation}\label{eq:prefix-chamber-pairing}
 2\delta_{i_\ell}T_{k\ell}=(d_k,d_\ell)_C+\lambda^C_{k\ell}.
\end{equation}
On the diagonal this uses $(d_k,d_k)_C=2(d_k,\omega_k)_C$.
Since $M_A(B)=T_{pb}-T_{ps}$, we obtain
\[
 2\delta_i M_A(B)=(d_p,d_b-d_s)_C+\lambda^C_{pb}-\lambda^C_{ps}.
\]
Adding the equality with $A,B$ interchanged cancels the terms
involving both $p$ and $s$ and gives
$\delta_iM_A(B)+\delta_jM_B(A)=\sigma_C(X,Y)$.
Equations \eqref{eq:positive-word-both-orders} and
\eqref{eq:prefix-trail-cost} prove \eqref{eq:unordered-cluster-trail}.
For $a\le c$ the result follows also from \eqref{eq:positive-word-main}.
\end{proof}

\begin{corollary}[Coefficients in type $A$]\label{thm:type-a-prefix-paths}
For a reduced word in type $A_n$, every nonzero coefficient of the
prefix minor $P_{p,d}^{(j),C}$ and of the interval $F$-polynomial
$F_B$ is $1$.
\end{corollary}
\begin{proof}
In $\mathrm{SL}_{n+1}$ take $x_h(t)=I+tE_{h,h+1}$ and put
$[j]=\{1,\ldots,j\}$. The realization of $L(\Lambda_j)$ as
$\bigwedge^j\CC^{n+1}$ identifies the prefix minor with the minor
of $x_{i_d}(t_d)\cdots x_{i_1}(t_1)$ with rows $[j]$ and columns
$w_{\le p}([j])$ in increasing order.
Cauchy--Binet expands it as
\[
 \sum_{\substack{R_d=[j],\ R_0=w_{\le p}([j])\\ |R_k|=j}}
       \prod_{k=1}^d\det x_{i_k}(t_k)_{R_k,R_{k-1}} .
\]
Reading from $k=d$ down to $1$, each nonzero factor is $1$ if the
set is unchanged, or $t_k$ if $i_k$ is replaced by the unoccupied
level $i_k+1$. The replacement preserves the order. Thus the
monomial determines the entire sequence, and
\eqref{eq:prefix-trail-exponents} transfers the coefficient to $F_B$.
\end{proof}

Each sequence describes a family of vertex-disjoint paths.
At step $k$ a replacement contributes a downward diagonal of
weight $t_k$. Horizontal edges have weight $1$.
Thus $\trm^C(X,Y)$ is the minimum number of diagonals at positions
of color $i$ in $[a,b]$ among the path families for $Y$.

\section{Simultaneous minima and preprojective algebras}
\label{sec:folding}

We realize the trail minimum as a dimension of a subquotient of
a preprojective module. For nested intervals, one flag realizes
all the minima. Its layer multiplicities determine it uniquely,
which lets us track its coefficient under folding.

Until Section~\ref{subsec:fold-trails}, assume $C$ is symmetric
and abbreviate $P_{p,d}^{(j),C}$ and $\trm^C$ to $P_{p,d}^{(j)}$
and $\trm$, respectively. Retain $u=w_{\le r}^{-1}$.

\subsection{Chamber modules and box modules}

Choose an acyclic orientation $Q$ of the graph with $-c_{hg}$
edges between distinct vertices $h,g$. Its double $\overline Q$
has a reverse arrow $\alpha^*$ for each $\alpha\in Q_1$.
The \emph{preprojective algebra} is
\[
 \Pi=\CC\overline Q\Big/
 \Big\langle\sum_{\alpha\in Q_1}
             (\alpha\alpha^*-\alpha^*\alpha)\Big\rangle .
\]
We work with finite-dimensional nilpotent left $\Pi$-modules.
At vertex $h$, write $e_h$ for the idempotent, $S_h$ for the simple
module and $e_hM$ for the corresponding space of $M$.

Let $I_h=\Pi(1-e_h)\Pi$. Since $\Pi/I_h\simeq\CC e_h$, any submodule
$U$ with $M/U\simeq S_h^{\oplus m}$ contains $I_hM$. Set
\[
 H_{v,u}=I_{i_v}\cdots I_{i_u}\quad(v\ge u),\qquad
 H_{v,u}=\Pi\quad(v<u).
\]
For $p>0$, the GLS chamber module is
\[
 V_p=\operatorname{Hom}_{\CC}
          \bigl(e_{i_p}(\Pi/H_{p,1}),\CC\bigr),
 \qquad V_0=0.
\]
The dual carries the left action $(zf)(x)=f(xz)$. This realization
gives $H_{p,1}V_p=0$ \cite[Lemma~3.11]{GLS-Chamber}, hence
$H_{d,1}V_p=0$ for $d\ge p$.

\begin{definition}[Module of an $\mathbf i$-box]
\label{def:preprojective-box-module}
For a box $[a,b]$ of color $i$, let $s=a^-$. The inclusion
$H_{b,1}\subseteq H_{s,1}$ induces a surjection
$e_i(\Pi/H_{b,1})\twoheadrightarrow e_i(\Pi/H_{s,1})$.
Its dual embeds $V_s$ in $V_b$. The \emph{box module} is
$M[a,b]=V_b/V_s$, with $M[a,b]=V_b$ when $s=0$.
\end{definition}

The GLS category $\mathcal C_u$ consists of quotients of finite
direct sums of $V_1,\ldots,V_r$. It is an extension-closed
Frobenius category with initial cluster-tilting object
$T_0=\bigoplus_{k=1}^rV_k$. An indecomposable summand is
\emph{reachable} if it occurs after finitely many mutations of $T_0$
\cite[Theorem~3.3]{GLS-KacMoody}.

Write $\mathrm{CC}(M)$ for the restriction to $N(u)$ of the GLS
cluster character on $N$, defined via the topological Euler
characteristics $\chi$ of varieties of composition flags of $M$.
Each box module $M[a,b]$ is a reachable indecomposable summand,
and its cluster character is the interval minor
\begin{equation}\label{eq:box-module-minor}
 \mathrm{CC}(M[a,b])
 =D_{w_{\le s}\Lambda_i,\,w_{\le b}\Lambda_i}
 =D[a,b]\qquad\text{in }\CC[N(u)].
\end{equation}
Equation \eqref{eq:box-module-minor} follows by specializing at $1$
the GLS identification of the quantum cluster variable of $M[a,b]$
with the quantum minor
\cite[\S9.6, proof of Proposition~12.1 and Corollary~12.4]{GLS-Quantum}.
On $N^u$ the corresponding function is
$\varphi_{D[a,b]}=\pi_u^*\mathrm{CC}(M[a,b])$.

Identify the dimension vector of $M$ with
$\underline{\dim}\,M=\sum_{h\in J}(\dim_{\CC}e_hM)\alpha_h$ in the
root lattice. By the GLS formula, $\underline{\dim}\,V_k=d_k$
\cite[equation~(12.3)]{GLS-Quantum}. Hence
\[
 0\longrightarrow V_s\longrightarrow V_b\longrightarrow M[a,b]
   \longrightarrow0,\qquad
 \underline{\dim}\,M[a,b]=d_b-d_s.
\]

\subsection{Extensions and the Chamber Ansatz of GLS}
\label{subsec:gls-comparison}

\begin{proposition}\label{thm:ext-box-modules}
Let $M,M'$ be reachable indecomposable summands of cluster-tilting
modules in $\mathcal C_u$ with cluster characters $X,Y$, respectively.
Then
\begin{equation}\label{eq:box-ext-orders}
       (X\parallel Y)_F=2\dim_{\CC}\Ext^1_\Pi(M,M').
\end{equation}
\end{proposition}
\begin{proof}
Choose a reachable cluster-tilting module $T=\bigoplus_h T_h$
with $T_k=M$. In its seed $\mathbf t$, $X$ has extended $g$-vector
$\mathbf e_k$ and $F$-polynomial $1$. The compatible diagonal is
$2I$ by \cite[Proposition~10.1]{GLS-Quantum}. For frozen $k$ both
sides vanish since $T_k$ is projective-injective and $\mathcal C_u$
is extension-closed. For mutable $k$, set $E=\Ext^1_\Pi(T,M')$,
a module over $\operatorname{End}_\Pi(T)^{\rm op}$ supported on
the mutable vertices. By Lemma~\ref{lem:sign-F} we can use the
sign convention of the GLS cluster character
\cite[equation~(1.3) and Theorem~4]{GLS-Chamber}, which gives
\[
 Y=\mathbf x_{\mathbf t}^{g'}
     \sum_{\mathbf e}\chi(\operatorname{Gr}_{\mathbf e}E)
                   \widehat{\mathbf y}_{\mathbf t}^{\mathbf e} .
\]
Here $\operatorname{Gr}_{\mathbf e}E$ parametrizes submodules of
dimension vector $\mathbf e$. The sum has constant term $1$,
and the exchange columns are independent. Comparing least exponents
in the order generated by those columns identifies $g'$ with the
extended $g$-vector of $Y$ and the sum with its $F$-polynomial.
The largest dimension vector is that of $E$, with coefficient $1$.
Consequently \eqref{eq:degXY} gives
\[
 (X\parallel Y)_F
    =2\max_{\mathbf e\in\operatorname{supp}F_Y^{\mathbf t}}e_k
    =2\dim_{\CC}E_k=2\dim_{\CC}\Ext^1_\Pi(T_k,M').\qedhere
\]
\end{proof}

\begin{remark}[Relation with the Chamber Ansatz of GLS]
For symmetric $C$, the Chamber Ansatz of
Gei{\ss}--Leclerc--Schr\"oer applied to the prefix ending at $d$
also gives Proposition~\ref{prop:reduced-F-polynomial}.
Fix $Y=D[c,d]$ of color $j$ with $p=c^->0$. Write $M=M[c,d]$,
$u_m=w_{\le m}^{-1}$ and $V^{(m)}=\bigoplus_{\ell=1}^m V_\ell$.

In this prefix $d$ is the last occurrence of $j$, so $V_d$ is
projective-injective in $\mathcal C_{u_d}$
\cite[Theorem~9.1]{GLS-Quantum}. Thus $0\to V_p\to V_d\to M\to0$
identifies the syzygy $\Omega_{u_d}M$ with $V_p$ in the stable
category \cite[\S9.8]{GLS-KacMoody}. Let
$W^{(d)}=I_{u_d}\oplus\Omega_{u_d}V^{(d)}$, where $I_{u_d}$ is
the sum of the indecomposable projective-injectives.
Identifying stable endomorphism algebras via $\Omega_{u_d}$
gives an isomorphism of modules \cite[\S9.1]{GLS-Chamber}
\[
 \Ext^1_\Pi(V^{(d)},M)\simeq\Ext^1_\Pi(W^{(d)},V_p).
\]

If $k^+>d$, then for $m=\max\{k,d\}$ the category $\mathcal C_{u_m}$
contains $M$ and has $V_k$ as a projective object. Hence
$\Ext^1_\Pi(V_k,M)=0$, so restricting $\Ext^1_\Pi(V^{(r)},M)$
to the first $d$ vertices leaves its quiver Grassmannians unchanged.
Write $F_X^T$ for the generating polynomial of the Euler characteristics
of the quiver Grassmannians of $\Ext^1_\Pi(T,X)$.

The GLS coefficient monomials on the inverse-twist chart are
$t_{k^+}/t_k$ \cite[(5.1)]{GLS-Chamber}. By \eqref{eq:chamber-monomial-C}
these agree with \eqref{eq:word-y-column}. Algebraic independence
of the chamber minors then identifies the exchange columns,
including their signs. Regard the prefix polynomials as independent
of $y_k$ for $k^+>d$. As in the proof of
Proposition~\ref{thm:ext-box-modules}, the cluster character gives
\[
 F_Y^{t_0}=F_M^{V^{(d)}}=F_{V_p}^{W^{(d)}}.
\]
Let $\varphi_{V_p}$ be the GLS function on $N$ and set
$x=x_{i_d}(t_d)\cdots x_{i_1}(t_1)$.
Since $\Ext^1_\Pi(V^{(d)},V_p)=0$ and
$\underline{\dim}\,\Hom_\Pi(V^{(d)},V_p)B^{(V^{(d)})}$ is the
$p$th unit row \cite[Remark~5.2]{GLS-Chamber}, the prefactor in
\cite[(5.3)]{GLS-Chamber} is the reciprocal of the twisted chamber
function at $p$. Here $B^{(V^{(d)})}$ is the full GLS matrix.
By \cite[Propositions~4.4 and~5.1, \S6.3]{GLS-Chamber},
\[
 \varphi_{V_p}(x)=
 \left(\prod_{\ell=1}^p t_\ell^{m_{\ell p}}\right)
 F_{V_p}^{W^{(d)}}\left(
   \left(\frac{t_{k^+}}{t_k}\right)_{k^+\le d}\right).
\]
Since $\varphi_{V_p}(x)=P_{p,d}^{(j)}(\mathbf t)$ by
\cite[Proposition~9.1]{GLS-KacMoody}, this proves
\eqref{eq:reduced-F-polynomial}.
\end{remark}

\subsection{Simultaneous minima for nested intervals}

For a finite-dimensional $\Pi$-module $V$, let $\mathcal F_{\mathbf h}(V)$
be the variety of flags
\[
 V=U_0\supseteq U_1\supseteq\cdots\supseteq U_d=0,\qquad
 U_{k-1}/U_k\simeq S_{i_k}^{\oplus h_k},\qquad
 \mathbf h=(h_1,\ldots,h_d)\in\ZZ_{\ge0}^d .
\]
We order dimension vectors componentwise in the basis of simple roots.
For a two-sided ideal $\mathfrak a$ and a module $Z$, write
$\operatorname{Ann}_Z(\mathfrak a)=\{z\in Z\mid \mathfrak a z=0\}$.
The next construction applies to any word.

\begin{theorem}[Simultaneous minima for nested intervals]\label{thm:least-flag-vector}
Let $1\le d\le r$, assume $H_{d,1}V=0$, and fix $0\le r_-\le r_+\le d$.
Put
\[
       L=H_{r_-,1}V,\qquad K=\operatorname{Ann}_L(H_{d,r_++1}).
\]
For every $\mathbf h$ and $U_\bullet\in\mathcal F_{\mathbf h}(V)$,
\begin{equation}\label{eq:flag-vector-lower-bound}
           \underline{\dim}(U_{r_-}/U_{r_+})\ \ge\ \underline{\dim}(L/K).
\end{equation}
There is a flag $U_\bullet^*$ with $U_{r_-}^*=L$ and $U_{r_+}^*=K$.
If $\mathbf h^*$ records its layer multiplicities, then
$\mathcal F_{\mathbf h^*}(V)$ consists of a single point.
More generally, let $\mathcal I$ be a family of intervals
$(s,t]=\{s+1,\ldots,t\}\subseteq[1,d]$ totally ordered by inclusion.
A single flag $U_\bullet^*$, unique for its layer multiplicities,
satisfies
\begin{equation}\label{eq:nested-flag}
 U_s^*/U_t^*\simeq
 \frac{H_{s,1}V}{\operatorname{Ann}_{H_{s,1}V}(H_{d,t+1})}
 \qquad ((s,t]\in\mathcal I).
\end{equation}
In particular, the least dimension vectors for all these intervals
are attained simultaneously.
\end{theorem}

\begin{proof}
Each layer condition gives $I_{i_k}U_{k-1}\subseteq U_k$. Iteration gives
\[
 H_{v,u+1}U_u\subseteq U_v\quad(0\le u\le v\le d),\qquad
 L\subseteq U_{r_-},\qquad H_{d,r_++1}U_{r_+}\subseteq U_d=0 .
\]
In particular $L\cap U_{r_+}\subseteq K$. The natural maps
\[
 L/K\ \twoheadleftarrow\ L/(L\cap U_{r_+})\ \hookrightarrow\ U_{r_-}/U_{r_+}
\]
are respectively a surjection and an injection. Taking dimensions at
each vertex proves \eqref{eq:flag-vector-lower-bound}.

Our goal is to construct a single flag attaining the lower bound
\eqref{eq:flag-vector-lower-bound} simultaneously for every interval
in $\mathcal I$. To include the orbit ideals considered in
Section~\ref{subsec:cover-least}, we give the construction for
two-sided ideals $J_1,\ldots,J_d$ of a unital $\CC$-algebra acting
on $V$. Write $J_{t:s}=J_t\cdots J_s$, with the whole algebra as
the empty product, and assume $J_{d:1}V=0$. We seek a flag of
submodules satisfying $J_kU_{k-1}\subseteq U_k$ for each $k$.
For $J_k=I_{i_k}$, this is precisely the original flag condition.

Put
\[
 L_k=J_{k:1}V,\qquad
 R_k=\operatorname{Ann}_V(J_{d:k+1})
 \qquad(0\le k\le d).
\]
Every such flag satisfies
\[
 L_k\subseteq U_k\subseteq R_k.
\]
For a fixed interval $(s,t]$, consider the natural map
\[
 L_s\longrightarrow U_s/U_t,\qquad v\longmapsto v+U_t.
\]
To obtain the desired isomorphism
\[
 U_s/U_t\simeq L_s/(L_s\cap R_t),
\]
it suffices to make this map surjective with kernel $L_s\cap R_t$.
These two requirements provide the inductive conditions for our
construction.

Since $\mathcal I$ is totally ordered by inclusion, we can refine
its nonempty intervals to a chain from $(0,d]$ to a singleton by
successively deleting either the left or the right endpoint.
We construct the flag $U_\bullet^*$ by induction on the number
of deletions. More precisely, at each interval $(s,t]$ in this
chain, we construct the submodules
\[
 V=U_0^*\supseteq\cdots\supseteq U_s^*
 \supseteq U_t^*\supseteq\cdots\supseteq U_d^*=0
\]
satisfying the layer conditions for $k\le s$ and $k>t$ as well as
\begin{equation}\label{eq:nested-invariants}
 U_s^*=L_s+U_t^*,\qquad
 L_s\cap U_t^*=L_s\cap R_t.
\end{equation}

For the initial interval $(0,d]$, set $U_0^*=V$ and $U_d^*=0$.
Since $L_0=V$ and $R_d=0$, both equalities in
\eqref{eq:nested-invariants} hold.

Suppose that \eqref{eq:nested-invariants} holds for an interval
$(s,t]$ with $t>s+1$. We distinguish two cases according to
the endpoint deleted in the next step.

\smallskip
\noindent
\emph{Case 1. Deleting the left endpoint.}
For the next interval $(s+1,t]$, define
\[
 U_{s+1}^*=J_{s+1}U_s^*+U_t^*.
\]
Clearly,
\[
 U_t^*\subseteq U_{s+1}^*\subseteq U_s^*,
 \qquad J_{s+1}U_s^*\subseteq U_{s+1}^*.
\]
By the induction hypothesis,
\[
\begin{aligned}
 U_{s+1}^*
 &=J_{s+1}(L_s+U_t^*)+U_t^*\\
 &=J_{s+1}L_s+U_t^*\\
 &=L_{s+1}+U_t^*.
\end{aligned}
\]
Moreover, since $L_{s+1}\subseteq L_s$, we obtain
\[
\begin{aligned}
 L_{s+1}\cap U_t^*
 &=L_{s+1}\cap(L_s\cap U_t^*)\\
 &=L_{s+1}\cap(L_s\cap R_t)\\
 &=L_{s+1}\cap R_t.
\end{aligned}
\]
Thus \eqref{eq:nested-invariants} holds for $(s+1,t]$.

\smallskip
\noindent
\emph{Case 2. Deleting the right endpoint.}
For the next interval $(s,t-1]$, define
\[
 U_{t-1}^*=\{v\in U_s^*\mid J_tv\subseteq U_t^*\}.
\]
Clearly,
\[
 U_t^*\subseteq U_{t-1}^*\subseteq U_s^*,
 \qquad J_tU_{t-1}^*\subseteq U_t^*.
\]
It follows from the induction hypothesis that
\[
 U_s^*=L_s+U_t^*
 \subseteq L_s+U_{t-1}^*
 \subseteq U_s^*,
\]
and hence $U_s^*=L_s+U_{t-1}^*$.
On the other hand, since $J_tL_s\subseteq L_s$, we have
\[
\begin{aligned}
 L_s\cap U_{t-1}^*
 &=\{v\in L_s\mid J_tv\subseteq L_s\cap U_t^*\}\\
 &=\{v\in L_s\mid J_tv\subseteq L_s\cap R_t\}\\
 &=\{v\in L_s\mid J_{d:t+1}J_tv=0\}\\
 &=L_s\cap R_{t-1}.
\end{aligned}
\]
Thus \eqref{eq:nested-invariants} also holds for $(s,t-1]$.

\smallskip

This completes the induction. At the final interval, where
$t=s+1$, it remains to verify the layer condition
$J_tU_s^*\subseteq U_t^*$. Since
\[
 L_t\subseteq L_s\cap R_t=L_s\cap U_t^*,
\]
we obtain
\[
 J_tU_s^*=J_t(L_s+U_t^*)
 \subseteq L_t+U_t^*=U_t^*.
\]
Therefore the construction yields a flag satisfying all the
required layer conditions.

Finally, for every nonempty interval $(s,t]\in\mathcal I$,
the two equalities in \eqref{eq:nested-invariants} give
\[
 \frac{U_s^*}{U_t^*}
 =\frac{L_s+U_t^*}{U_t^*}
 \simeq\frac{L_s}{L_s\cap U_t^*}
 =\frac{L_s}{L_s\cap R_t}.
\]
For $s=t$, both sides vanish since $L_s\subseteq R_s$.
Taking $J_k=I_{i_k}$ proves \eqref{eq:nested-flag}.

For a single nonempty interval $(r_-,r_+]$, delete first on the
left up to $r_-$ and then on the right down to $r_+$.
The left deletions give $U_{r_-}^*=L_{r_-}=L$, and the right
deletions give $U_{r_+}^*=L\cap R_{r_+}=K$.
When $r_-=r_+$, the flag $U_k^*=L_k$ gives the same conclusion.

Finally, suppose $U_\bullet$ has the same layer dimensions as
$U_\bullet^*$. Then $\dim U_k=\dim U_k^*$ for every $k$.
Starting at $0,d$, assume $U_s=U_s^*$ and $U_t=U_t^*$. The two
possible steps give
\[
 \begin{aligned}
 U_{s+1}&\supseteq J_{s+1}U_s+U_t=U_{s+1}^*
       &&\text{for a left deletion},\\
 U_{t-1}&\subseteq\{v\in U_s\mid J_tv\subseteq U_t\}=U_{t-1}^*
       &&\text{for a right deletion}.
 \end{aligned}
\]
Equality of dimensions forces equality at the new cut. Induction
proves uniqueness even when only the total dimension of each layer
is prescribed.
\end{proof}

Apply Theorem~\ref{thm:least-flag-vector} to $V_p$ for $Y=D[c,d]$,
where $p=c^-$, $\lambda=\Lambda_j$ and $\mu=w_{\le p}\lambda$.
The GLS function of $V_p$ is $\Delta_{\lambda,\mu}$ on $N$
(and $1$ when $p=0$). The flag formula
\cite[Propositions~6.1 and~9.1]{GLS-KacMoody} gives
\begin{equation}\label{eq:box-valuation-flag-coefficient}
 [t_1^{h_1}\cdots t_d^{h_d}]P_{p,d}^{(j)}(\mathbf t)
           =\chi\bigl(\mathcal F_{\mathbf h}(V_p)\bigr).
\end{equation}
In $x_{i_d}(t_d)\cdots x_{i_1}(t_1)$ the rightmost factor
acts first on $v_\mu$ and corresponds to the top layer $U_0/U_1$.
After $k$ steps the weight and dimension vector satisfy
\[
 \eta_k=\mu+\sum_{\ell=1}^k h_\ell\alpha_{i_\ell},\qquad
 \underline{\dim}(V_p/U_k)=\eta_k-\mu .
\]
For complete flags $\mathcal F^{\rm full}_{\mathbf h}(V_p)$
refining these layers in order, the fiber over each partial flag
is $\prod_k\operatorname{Fl}(\CC^{h_k})$. Hence
\[
 \chi(\mathcal F^{\rm full}_{\mathbf h}(V_p))
   =\Bigl(\prod_k h_k!\Bigr)\chi(\mathcal F_{\mathbf h}(V_p)).
\]
The factorials cancel those in the divided powers, giving
\eqref{eq:box-valuation-flag-coefficient}.

For $X=D[a,b]$, take $r_-=\min(a-1,d)$ and $r_+=\min(b,d)$ in
Theorem~\ref{thm:least-flag-vector}. Write
\begin{equation}\label{eq:intro-subquotient}
 L_{X,Y}=H_{r_-,1}V_p,\qquad
 K_{X,Y}=\{z\in L_{X,Y}\mid H_{d,r_++1}z=0\}.
\end{equation}

\begin{corollary}\label{thm:symmetric-box-valuation}
For $0\le r_-\le r_+\le d$, put $L=H_{r_-,1}V_p$ and
$K=\operatorname{Ann}_L(H_{d,r_++1})$. The set
\[
 \left\{\sum_{r_-<k\le r_+}h_k\alpha_{i_k}
                       \;\middle|\; \mathbf h\in\mathcal T_{p,d}^{(j)}
 \right\}
\]
has least element $\underline{\dim}(L/K)$. For any nested family
of intervals $(r_-,r_+]$, a single monomial of coefficient $1$ in
$P_{p,d}^{(j)}$ realizes all these least elements. In particular, for
$X=D[a,b]$ of color $i$ we have
\begin{equation}\label{eq:box-valuation-trail-minimum}
 \trm(X,Y)=\dim_{\CC} e_i(L_{X,Y}/K_{X,Y}).
\end{equation}
\end{corollary}

\begin{proof}
By \eqref{eq:box-valuation-flag-coefficient}, every exponent in
the support of $P_{p,d}^{(j)}$ gives a nonempty flag variety. For
any such flag, the sum in the statement is the dimension vector of
$U_{r_-}/U_{r_+}$. Since $H_{d,1}V_p=0$,
Theorem~\ref{thm:least-flag-vector} gives the lower bound and a
flag attaining it for all prescribed intervals. Its flag variety
is a point, so its monomial has coefficient $1$. Taking the
$\alpha_i$-coordinate gives \eqref{eq:box-valuation-trail-minimum}.
\end{proof}

\subsection{Folding and trail minima}
\label{subsec:fold-trails}\label{subsec:cover-least}

Return to symmetrizable $C$ and the interval minors $X=D[a,b]$,
$Y=D[c,d]$ for the reduced word $\mathbf i$.
Let a finite group $\Gamma$ act on a simply laced diagram
$\widehat C$ by automorphisms. Assume that each orbit $O_h$ consists of
pairwise nonadjacent vertices and that the quotient matrix is $C$
in the column-sum convention,
\[
 c_{hk}=\sum_{u\in O_h}\widehat c_{uv}\qquad(v\in O_k).
\]
Transitivity on $O_k$ makes the sum independent of $v$.
Counting edges between orbits gives $|O_k|c_{hk}=|O_h|c_{kh}$
for $h\ne k$. Thus $\delta_h|O_h|$ is constant on each connected
component. Every symmetrizable $C$ admits such a cover
\cite[Remark~1.3]{JungOh-Folding}, and we may use any of them.

Order each orbit $O_h$ and replace each letter $i_k$ by its ordered
orbit. The expanded word $\widehat{\mathbf i}$ is reduced
\cite[\S2.1]{Oh}. Define
\[
 \ell_0=0,\qquad \ell_k=\sum_{t=1}^k|O_{i_t}|,
 \qquad k(u)=\text{position of $u$ in block $k$}\quad(u\in O_{i_k}).
\]
Set $0(u)=0$ for missing predecessors. The lifts of $X,Y$ are
\[
 \widehat X_u=\widehat D[a(u),b(u)]\quad(u\in O_i),\qquad
 \widehat Y_v=\widehat D[c(v),d(v)]\quad(v\in O_j).
\]
Each orbit vertex occurs once per corresponding block, so
$a(u)^-=s(u)$ and $c(v)^-=p(v)$. These intervals form the fibers
of boxes in \cite[\S3.4]{JungOh-Folding} and
\cite[equation~(2.11)]{Oh}. Fix $v\in O_j$ and place it last in
$O_j$. Then $d(v)=\ell_d$ and $p(v)=\ell_p$, including when $p=0$.

For $\widehat{\mathbf h}\in\ZZ_{\ge0}^{\ell_d}$ define the block sums
\[
   q_k(\widehat{\mathbf h})
   =\sum_{t=\ell_{k-1}+1}^{\ell_k}\widehat h_t,\qquad
   q(\widehat{\mathbf h})=(q_1(\widehat{\mathbf h}),\ldots,
                             q_d(\widehat{\mathbf h})).
\]
Let $\rho\colon\widehat Q\to Q$ be the root-lattice map
$\widehat\alpha_u\mapsto\alpha_h$ for $u\in O_h$.

\begin{proposition}\label{prop:fold-prefix}
The prefix minors satisfy
\begin{equation}\label{eq:fold-prefix-polynomial}
 P_{p,d}^{(j),C}(t_1,\ldots,t_d)=
 \left.\widehat P_{\ell_p,\ell_d}^{(v)}(z_1,\ldots,z_{\ell_d})
 \right|_{z_t=t_k\ (\ell_{k-1}<t\le \ell_k)} .
\end{equation}
The exponents of the prefactors in \eqref{eq:reduced-F-polynomial}
satisfy
\begin{equation}\label{eq:fold-prefix-exponents}
 m_{kp}=\sum_{u\in O_{i_k}}\widehat m_{k(u),\ell_p}
 \qquad(1\le k\le r).
\end{equation}
For the trail exponents in $L_C(\Lambda_j)$ we have
\[
 \operatorname{supp}P_{p,d}^{(j),C}
 =q\bigl(\operatorname{supp}\widehat P_{\ell_p,\ell_d}^{(v)}\bigr)
 =\mathcal T_{p,d}^{(j)} .
\]
\end{proposition}

\begin{proof}
For a box $E=[a',b']$ of color $h$ and $w\in O_h$, write
$E_w=[a'(w),b'(w)]$. Consider the specialization
$\pi_y(\widehat y_{k(u)})=y_k$. We first show that
\begin{equation}\label{eq:fold-F-specialization}
 \pi_y(\widehat F_{E_w})=F_E.
\end{equation}
We proceed by induction on $(b',a')$ in lexicographic order.
For initial boxes both sides are $1$. Otherwise, put
$x=(a')^-$ and $y=b'$. Since each vertex occurs exactly once
in its orbit block, we have
\[
 x(w)^+=(x^+)(w),\qquad
 y(w)^-=(y^-)(w),\qquad
 \widehat I_u(x(w),y(w))=(I_g(x,y))_u
\]
for $u\in O_g$ and $g\ne h$. By the induction hypothesis,
\[
\begin{aligned}
 \pi_y\left(\prod_{u\in O_g}
 \widehat F_{(I_g(x,y))_u}^{-\widehat c_{uw}}\right)
 &=F_{I_g(x,y)}^{-\sum_{u\in O_g}\widehat c_{uw}}
 =F_{I_g(x,y)}^{-c_{gh}}.
\end{aligned}
\]
Thus applying $\pi_y$ to \eqref{eq:normalized-box-T} for
$x(w),y(w)$ gives
\[
\begin{aligned}
 \pi_y(\widehat F_{E_w})F_{[x,y^-]}
 &=F_{[x,y]}F_{[x^+,y^-]}
 +\left(\prod_{\substack{x\le k<y\\i_k=h}}y_k\right)
   \prod_{g\ne h}F_{I_g(x,y)}^{-c_{gh}}\\
 &=F_EF_{[x,y^-]},
\end{aligned}
\]
proving \eqref{eq:fold-F-specialization}.

Assume $p>0$, and put
$M_k=\sum_{u\in O_{i_k}}\widehat m_{k(u),\ell_p}$.
For $1\le k\le p$, the definition of $m_{kp}$ gives
\[
 m_{kp}
 =\left\langle\alpha_{i_k}^\vee,
   \Lambda_j-\sum_{z=k+1}^p m_{zp}\alpha_{i_z}\right\rangle
 =\mathbf1_{\{i_k=j\}}-\sum_{z=k+1}^p c_{i_k i_z}m_{zp}.
\]
Similarly, since distinct vertices in the same orbit are nonadjacent,
\[
\begin{aligned}
 M_k
 &=\mathbf1_{\{i_k=j\}}
 -\sum_{z=k+1}^p\sum_{u'\in O_{i_z}}
   \left(\sum_{u\in O_{i_k}}\widehat c_{uu'}\right)
   \widehat m_{z(u'),\ell_p}\\
 &=\mathbf1_{\{i_k=j\}}-\sum_{z=k+1}^p c_{i_k i_z}M_z.
\end{aligned}
\]
Descending induction on $k$ now gives $M_k=m_{kp}$ for $k\le p$.
If $p=0$ or $k>p$, both sides of \eqref{eq:fold-prefix-exponents}
vanish by convention.

Let $\pi_t(z_{k(u)})=t_k$. Since
$\pi_t(z_{k(u)^+}/z_{k(u)})=t_{k^+}/t_k$,
equations \eqref{eq:reduced-F-polynomial}
and \eqref{eq:fold-F-specialization} give
\[
\begin{aligned}
 \pi_t\bigl(\widehat P_{\ell_p,\ell_d}^{(v)}(\mathbf z)\bigr)
 &=\left(\prod_{k=1}^p t_k^{M_k}\right)
   F_B\left(\left(\frac{t_{k^+}}{t_k}\right)_{k\in I_{\rm mut}}\right)\\
 &=P_{p,d}^{(j),C}(\mathbf t).
\end{aligned}
\]
For $p=0$ both minors are $1$.

Finally, since $\pi_t(\mathbf z^{\widehat{\mathbf h}})
=\mathbf t^{q(\widehat{\mathbf h})}$, we have
\[
 [\mathbf t^{\mathbf h}]P_{p,d}^{(j),C}
 =\sum_{q(\widehat{\mathbf h})=\mathbf h}
 [\mathbf z^{\widehat{\mathbf h}}]
 \widehat P_{\ell_p,\ell_d}^{(v)}.
\]
The assertion on supports follows from the positivity in
\eqref{eq:prefix-trail-exponents} and the trail expansion.
\end{proof}

On the cover take the chamber module $V=\widehat V_{\ell_p}$
over $\widehat\Pi$, with $V=0$ when $p=0$.
For $0\le r_-\le r_+\le d$ set
\begin{equation}\label{eq:fold-cover-subquotient}
  \widehat L=\widehat H_{\ell_{r_-},1}V,\qquad
  \widehat K=\operatorname{Ann}_{\widehat L}
                          (\widehat H_{\ell_d,\ell_{r_+}+1}).
\end{equation}
Each product $\widehat H$ includes every letter of the indicated blocks.

\begin{theorem}\label{thm:fold-trail}
Among the vectors
\[
  \sum_{r_-<k\le r_+} h_k\alpha_{i_k},\qquad
  \mathbf h\in\operatorname{supp}P_{p,d}^{(j),C},
\]
the least in the componentwise order is
$\rho(\underline{\dim}(\widehat L/\widehat K))$.
For any nested family $\mathcal I$ of intervals $(r_-,r_+]$ in $[1,d]$,
there exists a vertex $\mathbf h^*$ of
$\operatorname{Newt}(P_{p,d}^{(j),C})$ satisfying
\begin{equation}\label{eq:nested-fold-minimum}
 [\mathbf t^{\mathbf h^*}]P_{p,d}^{(j),C}=1,\qquad
 \sum_{r_-<k\le r_+}h_k^*\alpha_{i_k}
 =\rho(\underline{\dim}(\widehat L/\widehat K))
 \quad ((r_-,r_+]\in\mathcal I).
\end{equation}
Here $\widehat L,\widehat K$ are taken at the indicated cuts.
There is a unique flag $V=T_0^*\supseteq\cdots\supseteq T_d^*=0$
of $\widehat\Pi$-submodules whose $k$th quotient $T_{k-1}^*/T_k^*$
is supported on $O_{i_k}$ and has total dimension $h_k^*$.
For this flag, $T_{r_-}^*/T_{r_+}^*\simeq\widehat L/\widehat K$
at every prescribed pair of cuts.

In particular, for
$X=D[a,b]$ of color $i$, take $r_-=\min(a-1,d)$ and $r_+=\min(b,d)$.
Then
\begin{equation}\label{eq:fold-trail-sum}
 \trm^C(X,Y)=\sum_{u\in O_i}\dim_{\CC} e_u(\widehat L/\widehat K)
            =\sum_{u\in O_i}\widehat m_{\mathrm{tr}}
                          (\widehat X_u,\widehat Y_v).
\end{equation}
\end{theorem}

\begin{proof}
Write $P=P_{p,d}^{(j),C}$, $\widehat P=\widehat P_{\ell_p,\ell_d}^{(v)}$, and
$\widehat{\mathbf m}=\underline{\dim}(\widehat L/\widehat K)$.
For $\widehat{\mathbf h}\in\operatorname{supp}\widehat P$, put
\[
 \widehat\gamma(\widehat{\mathbf h})
   =\sum_{\ell_{r_-}<t\le \ell_{r_+}}\widehat h_t\widehat\alpha_{\widehat i_t}.
\]
Grouping this sum by blocks gives
\[
 \rho\bigl(\widehat\gamma(\widehat{\mathbf h})\bigr)
 =\sum_{r_-<k\le r_+}
      \Bigl(\sum_{\ell_{k-1}<t\le \ell_k}\widehat h_t\Bigr)\alpha_{i_k}
 =\sum_{r_-<k\le r_+}q_k(\widehat{\mathbf h})\alpha_{i_k}.
\]
By Corollary~\ref{thm:symmetric-box-valuation},
$\widehat{\mathbf m}=\min_{\widehat{\mathbf h}\in\operatorname{supp}\widehat P}
\widehat\gamma(\widehat{\mathbf h})$ in the componentwise order.
Since $\rho(\widehat Q_+)\subseteq Q_+$, Proposition~\ref{prop:fold-prefix}
gives
\[
 \min_{\mathbf h\in\operatorname{supp}P}\sum_{r_-<k\le r_+}h_k\alpha_{i_k}
 =\min_{\widehat{\mathbf h}\in\operatorname{supp}\widehat P}
    \rho\bigl(\widehat\gamma(\widehat{\mathbf h})\bigr)
 =\rho(\widehat{\mathbf m}).
\]

For the box cuts $r_-=\min(a-1,d)$, $r_+=\min(b,d)$ and $u\in O_i$,
the positions contributing to the $u$-coordinate are
\[
\begin{aligned}
 \{t:\ell_{r_-}<t\le \ell_{r_+},\ \widehat i_t=u\}
 &=\{k(u):a\le k\le\min(b,d),\ i_k=i\}\\
 &=\{t:a(u)\le t\le\min(b(u),\ell_d),\ \widehat i_t=u\}.
\end{aligned}
\]
Write $[\alpha_h]\gamma$ for the $\alpha_h$-coordinate of $\gamma$.
Taking coordinates of the two least vectors gives
\[
\begin{aligned}
 \widehat m_{\mathrm{tr}}(\widehat X_u,\widehat Y_v)
 &=\min_{\widehat{\mathbf h}\in\operatorname{supp}\widehat P}
     \sum_{\substack{\ell_{r_-}<t\le \ell_{r_+}\\\widehat i_t=u}}\widehat h_t
   =[\widehat\alpha_u]\widehat{\mathbf m}
   =\dim_{\CC}e_u(\widehat L/\widehat K),\\
 \trm^C(X,Y)
 &=[\alpha_i]\rho(\widehat{\mathbf m})
   =\sum_{u\in O_i}[\widehat\alpha_u]\widehat{\mathbf m}
   =\sum_{u\in O_i}\widehat m_{\mathrm{tr}}(\widehat X_u,\widehat Y_v).
\end{aligned}
\]

To find one monomial for all intervals in $\mathcal I$, group
the layers of a cover flag into blocks.
For $O=O_{i_k}$ let $J_k=\widehat\Pi(1-\sum_{u\in O}e_u)\widehat\Pi$.
There are no edges within $O$, so
\[
 \widehat\Pi/J_k\simeq\prod_{u\in O}\CC\bar e_u,\qquad
 \prod_{u\in O}\overline{\widehat I_u}=0,\qquad
 e_w=e_w^{|O|}\in\prod_{u\in O}\widehat I_u\quad(w\notin O),
\]
where bars denote images modulo $J_k$. The last two identities give
$\widehat H_{\ell_k,\ell_{k-1}+1}=\prod_{u\in O}\widehat I_u=J_k$ in any order.
Put $J_{t:s}=J_t\cdots J_s$, with empty product $\widehat\Pi$. Then
\[
 \widehat L=J_{r_-:1}V,\qquad
 \widehat K=\operatorname{Ann}_{\widehat L}(J_{d:r_++1}),\qquad
 J_{d:r_++1}J_{r_+:r_-+1}\widehat L=J_{d:1}V=0 .
\]

A block flag is a chain $V=T_0\supseteq\cdots\supseteq T_d=0$
with $J_kT_{k-1}\subseteq T_k$. Apply the construction in
Theorem~\ref{thm:least-flag-vector} to the ideals $J_k$. By
\eqref{eq:nested-invariants} the resulting block flag satisfies
\[
 T_{r_-}^*/T_{r_+}^*
 \simeq\frac{J_{r_-:1}V}
 {\operatorname{Ann}_{J_{r_-:1}V}(J_{d:r_++1})}
 =\widehat L/\widehat K
 \qquad ((r_-,r_+]\in\mathcal I).
\]
This is the unique block flag with layer dimensions
$h_k^*=\dim_{\CC}(T_{k-1}^*/T_k^*)$.

Every cover flag restricts to a block flag by $T_k=U_{\ell_k}$.
Conversely, let $u_1,\ldots,u_m$ be the vertices of block $k$ in word order,
and let $\pi_k:T_{k-1}\twoheadrightarrow Q_k=T_{k-1}/T_k$.
Since $J_kQ_k=0$, the unique refinement in this order is
\[
 Q_k=\bigoplus_{s=1}^m e_{u_s}Q_k,\qquad
 U_{\ell_{k-1}+t}
   =\pi_k^{-1}\!\left(\bigoplus_{s=t+1}^m e_{u_s}Q_k\right)
 \quad(0\le t\le m).
\]
Hence the disjoint union of the cover flag varieties with
$q(\widehat{\mathbf h})=\mathbf h^*$ consists of one point.
By \eqref{eq:fold-prefix-polynomial} and
\eqref{eq:box-valuation-flag-coefficient},
\[
 [\mathbf t^{\mathbf h^*}]P
 =\sum_{q(\widehat{\mathbf h})=\mathbf h^*}
       [\mathbf z^{\widehat{\mathbf h}}]\widehat P
 =\sum_{q(\widehat{\mathbf h})=\mathbf h^*}
       \chi\bigl(\mathcal F_{\widehat{\mathbf h}}(V)\bigr)
 =1 .
\]
Each block quotient is supported on $O_{i_k}$. Hence for every
$(r_-,r_+]\in\mathcal I$ we have
\[
 \sum_{r_-<k\le r_+}h_k^*\alpha_{i_k}
 =\rho\!\left(\sum_{r_-<k\le r_+}
          \underline{\dim}(T_{k-1}^*/T_k^*)\right)
 =\rho\bigl(\underline{\dim}(T_{r_-}^*/T_{r_+}^*)\bigr)
 =\rho(\underline{\dim}(\widehat L/\widehat K)).
\]

To obtain a vertex, discard empty intervals and extend the remaining
family to a maximal chain
$I_1\subsetneq\cdots\subsetneq I_d=[1,d]$ with $|I_j|=j$.
This is possible by adjoining one endpoint at a time. Apply the
block flag construction to this chain. The resulting $\mathbf h^*$
minimizes each sum $\sum_{k\in I_j}h_k$ and hence the linear form
\[
 \mathbf h\longmapsto\sum_{j=1}^d\sum_{k\in I_j}h_k .
\]
Any minimizer of this form on the support must minimize every
summand. Successive differences of the sums, starting with the
empty interval, determine all coordinates of $\mathbf h^*$.
Thus $\mathbf h^*$ is the unique minimizer of the linear form
and hence a vertex of $\operatorname{Newt}(P)$.
\end{proof}

\begin{example}[The nesting condition in $\mathrm{SL}_4$]
\label{ex:nesting-sl4}
Take $\mathbf i=(1,2,1,3,2)$ and $B=[5,5]$, so $p=j=2$.
The paths of Corollary~\ref{thm:type-a-prefix-paths} run from
levels $\{1,2\}$ to $s_1s_2(\{1,2\})=\{2,3\}$. Write $v_{k,h}$ for
the vertex at level $h$ in column $k$, with columns numbered
$5,\ldots,0$ from left to right. The diagonal from $v_{k,i_k}$
to $v_{k-1,i_k+1}$ has weight $t_k$. The lower path (dashed)
must leave level $2$ before the upper path (solid) enters it.
\[
\begin{tikzpicture}[x=.90cm,y=.51cm,>=stealth,font=\scriptsize,
 network edge/.style={->,draw=black!45,thin},
 upper path/.style={draw=blue!65!black,line width=1.35pt},
 lower path/.style={draw=red!65!black,line width=1.35pt,
                    dash pattern=on 3.5pt off 1.8pt}]
 \foreach \panel in {0,1}{
   \begin{scope}[shift={(\panel*6.6,0)}]
     \foreach \x in {0,...,4}{
       \foreach \y in {0,...,3}{
         \draw[network edge] (\x,-\y)--(\x+1,-\y);
       }
       \node at (\x+.5,.65) {$t_{\the\numexpr5-\x\relax}$};
     }
     \foreach \x/\y in {0/1,1/2,2/0,3/1,4/0}{
       \draw[network edge] (\x,-\y)--(\x+1,-\y-1);
     }
     \draw[upper path] (0,0)--(2,0)--(3,-1)--(5,-1);
     \ifnum\panel=0
       \draw[lower path] (0,-1)--(1,-2)--(5,-2);
     \else
       \draw[lower path] (0,-1)--(3,-1)--(4,-2)--(5,-2);
     \fi
     \foreach \x in {0,...,5}{
       \foreach \y in {0,...,3}{\fill (\x,-\y) circle (1.15pt);}
     }
     \foreach \y in {0,...,3}{
       \node[left=2pt] at (0,-\y) {$\the\numexpr\y+1\relax$};
       \node[right=2pt] at (5,-\y) {$\the\numexpr\y+1\relax$};
     }
     \ifnum\panel=0
       \node at (2.5,-3.85) {Disjoint family of weight $t_5t_3$};
     \else
       \draw[line width=.85pt] (3,-1) circle (3.6pt);
       \node at (2.5,-3.85) {Shared vertex $v_{2,2}$};
     \fi
   \end{scope}
 }
\end{tikzpicture}
\]
The choice $t_3t_2$ on the right is excluded because the paths
meet at $v_{2,2}$. The other three choices give
\[
 P_{2,5}^{(2),C}
 =\det\begin{pmatrix}t_3+t_1&t_3t_2\\1&t_5+t_2\end{pmatrix}
 =t_5t_3+t_5t_1+t_2t_1 .
\]
Since $m_{12}=m_{22}=1$, Proposition~\ref{prop:reduced-F-polynomial}
and Corollary~\ref{cor:dt-F-polynomials} give
\[
 F_{[5,5]}=F^{\mathrm{DT}}_{2,\mathbf i}
 =\frac{P_{2,5}^{(2),C}}{t_1t_2}
 =1+y_2+y_1y_2,\qquad y_1=t_3/t_1,\quad y_2=t_5/t_2 .
\]
On the nested intervals $[1,1]\subset[1,2]$, the monomial $t_5t_3$
attains both zero minima, as in Theorem~\ref{thm:fold-trail}.
On $[1,2]$ and $[3,5]$ the least vectors are again zero, attained
by $t_5t_3$ and $t_2t_1$, respectively. No monomial attains both
minima because the two intervals cover all five positions.
\end{example}

\subsection{Simultaneous maxima of \texorpdfstring{$F$}{F}-polynomials}
\label{subsec:common-maximum}

We now allow any positive braid word. Fix $B=[c,d]$ and set
$j=i_c$, $p=c^-$. For a box $A=[a,b]$, write
$\ell_A(\mathbf e)=e_b-e_{a^-}$ with the conventions of
Theorem~\ref{thm:positive-word-minor}.

\begin{corollary}\label{cor:common-F-maximum}
Let $I_1\subseteq\cdots\subseteq I_m\subseteq[1,r]$ be intervals.
For each $\nu$ choose a color occurring in $I_\nu$ and let
$A_\nu=[a_\nu,b_\nu]$ run from its first to its last occurrence
in $I_\nu$. There exists a vertex $\mathbf e^*$ of
$\operatorname{Newt}(F_B)$
such that
\begin{equation}\label{eq:common-F-maximum}
 [\mathbf y^{\mathbf e^*}]F_B=1,\qquad
 \ell_{A_\nu}(\mathbf e^*)=q_{A_\nu}(B)
 \quad(1\le\nu\le m).
\end{equation}
If $a_\nu\le c$ for all $\nu$, then for arbitrary
$\lambda_\nu\ge0$,
\[
 \max_{\mathbf e\in\operatorname{supp}F_B}
       \sum_{\nu=1}^m\lambda_\nu\ell_{A_\nu}(\mathbf e)
 =\sum_{\nu=1}^m\lambda_\nu
       \frac{(W_{A_\nu}\parallel W_B)_F}{2\delta_{i_{a_\nu}}}.
\]
\end{corollary}
\begin{proof}
We reduce to the preceding theorem by inserting a distinct new
letter $\infty_k$ between $i_k$ and $i_{k+1}$ for $1\le k<r$.
Extend the matrix by
\[
 \widetilde c_{h,\infty_k}=-2,\qquad
 \widetilde c_{\infty_k,h}=-2\delta_h,\qquad
 \widetilde c_{\infty_k,\infty_l}=-2\quad(k\ne l)
\]
for old colors $h$, with diagonal entries $2$ and symmetrizer $1$
on the new colors. Adjacent letters have Coxeter exponent $\infty$,
so the resulting word $\widetilde{\mathbf i}$ is reduced by the
word property (cf.\ \cite[\S4.1]{Bi-Bosonic}). Put $\bar k=2k-1$
for $k\ge1$, $\bar0=0$ and $\widetilde B=[\bar c,\bar d]$.
Each new color occurs once, so its intermediate box is empty
or initial. Thus \eqref{eq:normalized-box-T} is unchanged for
the old colors and $\widetilde F_{\widetilde B}=F_B$ after
identifying their variables. With $u_k=t_{\bar k}$,
Proposition~\ref{prop:reduced-F-polynomial} gives
\begin{equation}\label{eq:lifted-F-support}
 \widetilde P=\widetilde P_{\bar p,\bar d}^{(j)}
   =\mathbf t^{\mathbf m}F_B\bigl((u_{k^+}/u_k)_{k\in I_{\rm mut}}\bigr),
 \qquad m_t=\widetilde m_{t,\bar p}.
\end{equation}
For $I_\nu=[l_\nu,r_\nu]$, the intervals
$\widetilde I_\nu=[\bar l_\nu,\bar r_\nu]\cap[1,\bar d]$
are nested. By Theorem~\ref{thm:fold-trail}, there is a vertex
$\mathbf h^*$ of $\operatorname{Newt}(\widetilde P)$ for which
$[\mathbf t^{\mathbf h^*}]\widetilde P=1$ and which minimizes
every sum
\[
 \chi_\nu(\mathbf h)
 =\sum_{\substack{\ell\in\widetilde I_\nu\\
                  \widetilde i_\ell=i_{a_\nu}}}h_\ell
 =\sum_{k=1}^d\epsilon_k^{A_\nu}h_{\bar k}.
\]
For an empty intersection the sum is zero.
By \eqref{eq:lifted-F-support}, the monomials correspond via
\[
 \mathbf t^{\mathbf h}
 =\mathbf t^{\mathbf m}
   \prod_{k\in I_{\rm mut}}
      \left(\frac{u_{k^+}}{u_k}\right)^{e_k},
 \qquad h_{\bar k}=m_{\bar k}+e_{k^-}-e_k .
\]
Here $\mathbf h$ and $\mathbf m$ are extended by zero after $\bar d$.
The ratios are independent, so the correspondence preserves coefficients.
The map $\mathbf e\mapsto\mathbf h$ is affine and injective over
$\mathbb R$, since the displayed relation recovers $\mathbf e$
successively along each color. It therefore induces an affine
isomorphism of the two Newton polytopes. In particular,
$\mathbf h^*$ corresponds to a vertex $\mathbf e^*$ of
$\operatorname{Newt}(F_B)$.
Summing over the chosen color in $I_\nu$ gives
\[
 \chi_\nu(\mathbf h)-\chi_\nu(\mathbf m)
 =e_{a_\nu^-}-e_{b_\nu}=-\ell_{A_\nu}(\mathbf e).
\]
Thus the exponent $\mathbf e^*$ corresponding to $\mathbf h^*$
maximizes all the forms by \eqref{eq:positive-word-support}.
Taking nonnegative linear combinations and applying
\eqref{eq:positive-word-main} proves the last assertion.
\end{proof}

The corollary applies to admissible chains because their successive
envelopes are nested and the box added at each step has the required
form. The coefficient in \eqref{eq:common-F-maximum} is taken before
specialization. In $(i,i,i)$ with $A=[1,1]$ and $B=[2,3]$, for
instance, the two nonconstant terms of $F_B=1+y_1+y_1y_2$ contribute
to the same power in $R_{A,B}(z)=1+2z^{-1}$.

\section{Determinantial modules and \texorpdfstring{$\mathfrak d$}{d}-invariants}
\label{sec:quiver-hecke-boxes}

We use Oh's comparison to compute the quiver Hecke
$\mathfrak d$-invariant of two boxes in a common reduced word
from a single trail minimum. In type $ADE$ the principal minor
formula gives the quantum affine invariant for any positive word.

\subsection{Quiver Hecke modules and grading conventions}

We work over $\CC$ with the bilinear form
$(\alpha_h,\alpha_g)_C=\delta_h c_{hg}$ and the homogeneous
quiver Hecke parameters of
\cite[(2.1) and Definition~2.1.1]{KKKO-Monoidal} and
\cite[\S3.1]{Oh}. Explicitly, $Q_{hh}=0$ and, for $h\ne g$,
\[
 Q_{hg}(U,V)=
 \sum_{\substack{m,n\ge0\\\delta_h m+\delta_g n=-\delta_h c_{hg}}}
 t_{hg;m,n}U^mV^n,\qquad
 Q_{hg}(U,V)=Q_{gh}(V,U),
\]
where $t_{hg;m,n}\in\CC$ and $t_{hg;-c_{hg},0}\ne0$.
Let $R_C\text{-gmod}$ be the direct sum over
$\beta\in Q_+=\bigoplus_{h\in J}\ZZ_{\ge0}\alpha_h$ of the categories
of finite-dimensional graded $R_C(\beta)$-modules. For a word
$\nu$ of weight $\beta$, the dot and crossing degrees are
\[
 \deg(y_\ell e(\nu))=2\delta_{\nu_\ell},\qquad
 \deg(\psi_\ell e(\nu))=-(\alpha_{\nu_\ell},\alpha_{\nu_{\ell+1}})_C .
\]
Convolution $P\circ P'$ is induction along word concatenation.
Graded duality uses the anti-involution fixing the idempotents,
dots and crossings.

A simple module $P$ is \emph{real} if $P\circ P$ is simple and
\emph{affreal} if it is real and admits an affinization. If $P,P'$
are simple and at least one is affreal, the space of homomorphisms
of all degrees from $P\circ P'$ to $P'\circ P$ is one-dimensional.
A homogeneous generator $r_{P,P'}$ is the renormalized $R$-matrix.
Following \cite[\S3.1]{Oh}, we set
\[
 \Lambda_R(P,P')=\deg r_{P,P'},\qquad
 \mathfrak d_C(P,P')=
 \tfrac12\bigl(\Lambda_R(P,P')+\Lambda_R(P',P)\bigr).
\]
In symmetric type with parameters depending only on $U-V$, the
same normalization results from shifting the dots on $P$ by $z$ of
degree $2$, removing the maximal power of $z$ from the block
intertwiner and setting $z=0$ \cite[\S\S2.2, 3.1--3.2]{KKKO-Monoidal}.

\subsection{Boxes in a reduced word}

Fix a reduced word $\mathbf i=(i_1,\ldots,i_r)$ for $w=w_{\le r}$.
Let $\mathscr C_w$ be the monoidal subcategory of $R_C\text{-gmod}$
generated by the cuspidal modules for $\mathbf i$ under convolution,
finite direct sums, subquotients, extensions and grading shifts
\cite[\S1.4 and Proposition~3.24]{KKOP-Localizations}.

\begin{definition}\label{def:klr-box-module}
For a box $[a,b]$ of color $i$, put $s=a^-$ and
\[
 \mu=w_{\le b}\Lambda_i,\qquad \zeta=w_{\le s}\Lambda_i,\qquad
 \gamma_{a,b}=\zeta-\mu=d_b-d_s .
\]
The determinantial module $N[a,b]=\mathrm M(\mu,\zeta)$ is the
self-dual simple $R_C(\gamma_{a,b})$-module of \cite[(3.2)]{Oh}.
\end{definition}

Since no reflection strictly between $s$ and $a$ changes $\Lambda_i$,
we have $w_{\le s}\Lambda_i=w_{\le a-1}\Lambda_i$. In particular,
$N[k,k]$ is the cuspidal module at $\beta_k=w_{\le k-1}\alpha_{i_k}$.
All $N[a,b]$ are affreal and belong to $\mathscr C_w$ \cite[\S3.2]{Oh}.

The graded Grothendieck ring isomorphism of \cite[(3.5)]{Oh} sends
the class of $N[a,b]$ to the unipotent quantum minor with input
weight $\mu$ and output weight $\zeta$. At grading parameter $1$
this gives the interval minor \eqref{eq:interval-minor-identification}
on $N(w^{-1})$,
\[
 n\longmapsto \xi_\zeta(nv_\mu)=D_{\zeta,\mu}(n)=D[a,b](n).
\]
We retain the grading when computing $R$-matrix degrees.

\begin{proposition}[Oh's comparison for boxes]\label{prop:klr-F-comparison}
For any two boxes in $\mathbf i$, with minors $X=D[a,b]$ and $Y=D[c,d]$,
\[
 \mathfrak d_C(N[a,b],N[c,d])=\tfrac12(X\parallel Y)_F .
\]
\end{proposition}
\begin{proof}
Choose admissible chains containing $[a,b]$ and $[c,d]$, respectively.
By \cite[Theorem~3.9 and Corollary~3.10]{Oh}, their box seeds are
realized by the corresponding determinantial modules. In the first
seed $N[a,b]$ is a seed monomial. The affreal simple module $N[c,d]$
represents a cluster variable in the second seed, so its class is
good and bipointed. Theorem~3.13 of \cite{Oh} therefore gives
\[
 \Lambda_R(N[a,b],N[c,d])+\Lambda_R(N[c,d],N[a,b])
   =(X\parallel Y)_F .
\]
Here the compatible diagonal has entry $2\delta_h$ at a mutable box
of color $h$. The box moves identify the labeled mutation paths, so
Lemma~\ref{lem:sign-F} allows either overall sign convention for the
exchange matrices. The comparison includes frozen boxes.
\end{proof}

\subsection{Trail and extension formulas}

For the lifts $\widehat X_u,\widehat Y_v$ of Section~\ref{sec:folding},
put $s=a^-$ and $p=c^-$. The associated preprojective modules are
\[
 \widehat M_{X_u}=\widehat V_{b(u)}/\widehat V_{s(u)},\qquad
 \widehat M_{Y_v}=\widehat V_{d(v)}/\widehat V_{p(v)}.
\]
Write $\widehat N_{X_u},\widehat N_{Y_v}$ for the corresponding
quiver Hecke determinantial modules.

\begin{theorem}\label{thm:fold-box}\label{thm:klr-box-d}
Let $X=D[a,b]$ and $Y=D[c,d]$ have colors $i,j$, respectively,
with $a\le c$. Place a fixed $v\in O_j$ last in each $j$-block.
For the subquotient \eqref{eq:fold-cover-subquotient} with
$r_-=\min(a-1,d)$ and $r_+=\min(b,d)$, we have
\begin{equation}\label{eq:fold-ordered}
\begin{aligned}
 \mathfrak d_C(N[a,b],N[c,d])
     &=\tfrac12(X\parallel Y)_F\\
     &=\sigma_C(X,Y)-\delta_i\,\trm^C(X,Y)\\
     &=\sigma_C(X,Y)-\delta_i
                 \sum_{u\in O_i}\dim_{\CC} e_u(\widehat L/\widehat K)\\
     &=\delta_i\sum_{u\in O_i}\dim_{\CC}
       \Ext^1_{\widehat\Pi}(\widehat M_{X_u},\widehat M_{Y_v}).
\end{aligned}
\end{equation}
Here $\sigma_C$ and $\trm^C$ are given by
\eqref{eq:intro-sigma} and \eqref{eq:intro-trail-minimum}.

For symmetric $C$ and either order of the boxes,
\begin{equation}\label{eq:klr-box-comparison}
 \mathfrak d_C(N[a,b],N[c,d])
 =\dim_{\CC}\Ext^1_\Pi(M[a,b],M[c,d])
 =\tfrac12(X\parallel Y)_F .
\end{equation}
If in addition $a\le c$, the subquotient on the original diagram gives
\begin{equation}\label{eq:klr-box-subquotients}
 \mathfrak d_C(N[a,b],N[c,d])
 =\sigma_C(X,Y)-\dim_{\CC}e_i(L_{X,Y}/K_{X,Y}).
\end{equation}
\end{theorem}
\begin{proof}
Proposition~\ref{prop:klr-F-comparison} and
\eqref{eq:ordered-cluster-trail} give the first two lines of
\eqref{eq:fold-ordered}. The third follows from the minimum formula
\eqref{eq:fold-trail-sum} of Theorem~\ref{thm:fold-trail}.
In symmetric type, the box modules $M[a,b]$ and $M[c,d]$ have cluster
characters $X$ and $Y$. Thus Propositions~\ref{thm:ext-box-modules}
and~\ref{prop:klr-F-comparison} give \eqref{eq:klr-box-comparison}.
The minimum formula \eqref{eq:box-valuation-trail-minimum} gives
$\trm^C(X,Y)=\dim_{\CC}e_i(L_{X,Y}/K_{X,Y})$, proving
\eqref{eq:klr-box-subquotients} since $\delta_i=1$.

To prove the last line of \eqref{eq:fold-ordered}, sum
\eqref{eq:fold-prefix-exponents} over the occurrences of $i$
in $[a,b]$. Since $p(v)=\ell_p$, we obtain
\[
 \sum_{\substack{a\le k\le b\\i_k=i}}m_{kp}
 =\sum_{u\in O_i}
   \sum_{\substack{a(u)\le t\le b(u)\\\widehat i_t=u}}
           \widehat m_{t,p(v)} .
\]
Subtract \eqref{eq:fold-trail-sum} and multiply by $\delta_i$.
We have $a(u)\le c(v)$ even if $a=c$, since $v$ comes last
in its block. Applying \eqref{eq:ordered-cluster-trail} on both
diagrams and Proposition~\ref{thm:ext-box-modules} on the cover gives
\[
 \tfrac12(X\parallel Y)_F
 =\delta_i\sum_{u\in O_i}\tfrac12(\widehat X_u\parallel\widehat Y_v)_F
 =\delta_i\sum_{u\in O_i}\dim_{\CC}
   \Ext^1_{\widehat\Pi}(\widehat M_{X_u},\widehat M_{Y_v}).
\]
By Proposition~\ref{prop:klr-F-comparison}, this also recovers
Oh's folding identity \cite[Corollary~3.17, (3.16)]{Oh} for boxes
in a common reduced word,
\[
 \mathfrak d_C(N[a,b],N[c,d])
 =\delta_i\sum_{u\in O_i}
    \mathfrak d_{\widehat C}(\widehat N_{X_u},\widehat N_{Y_v}).
 \qedhere
\]
\end{proof}

By \eqref{eq:fold-ordered}, the weighted sums are independent of
the cover, the orbit orders and the choice of $v$. For either
order of the boxes, \eqref{eq:unordered-cluster-trail} and
Proposition~\ref{prop:klr-F-comparison} give
\[
 \mathfrak d_C(N[a,b],N[c,d])
 =\sigma_C(X,Y)-\delta_i\trm^C(X,Y)-\delta_j\trm^C(Y,X).
\]

The Weyl group term $\widehat\sigma$ of the cover folds separately.
If $a\le c$, then $a(u)\le c(v)$ for every $u\in O_i$ since $v$
is last in its block. Substituting the symmetric formula into
\eqref{eq:fold-ordered} and using \eqref{eq:fold-trail-sum} gives
\begin{equation}\label{eq:fold-sigma}
 \sigma_C(X,Y)=\delta_i\sum_{u\in O_i}
                    \widehat\sigma(\widehat X_u,\widehat Y_v).
\end{equation}
The orbit action makes the sum independent of $v$. Reordering a
block commutes orthogonal reflections, so it preserves all chamber
weights. For two vertices in the same block, both weights can be
computed with the product $w'$ through the end of the block, and
\[
 ((1-w')\lambda,(1+w')\mu)
   =-((1-w')\mu,(1+w')\lambda)
\]
by Weyl invariance. Thus their skew pairing is unchanged as well.
Summing over $v$, using
$\delta_i|O_i|=\delta_j|O_j|$ for colors in the same component,
and interchanging the boxes proves \eqref{eq:fold-sigma} also for
$a>c$. For distinct components both sides vanish.

\begin{example}[A long-root correction in type $C_3$]
\label{ex:c3-long-root-correction}
In an orthonormal basis write
\[
  \alpha_1=\varepsilon_1-\varepsilon_2,\qquad
  \alpha_2=\varepsilon_2-\varepsilon_3,\qquad
  \alpha_3=2\varepsilon_3 .
\]
Take
\[
 \mathbf i=(3,2,3,1,2,3),\qquad X=D[1,3],\qquad Y=D[6,6].
\]
The root sequence is
\[
 2\varepsilon_3,\quad \varepsilon_2+\varepsilon_3,\quad
 2\varepsilon_2,\quad \varepsilon_1+\varepsilon_3,\quad
 \varepsilon_1+\varepsilon_2,\quad 2\varepsilon_1 .
\]
All six roots are positive, so $\mathbf i$ is reduced. Both boxes
have color $3$, with $\delta_3=2$. In \eqref{eq:intro-sigma} we have
$s=0$ and $p=b=3$. Put $\lambda=\Lambda_3$ and $\mu=s_3s_2s_3\lambda$.
Since
$\lambda-\mu=2\varepsilon_2+2\varepsilon_3=2\alpha_2+2\alpha_3$,
\[
                   \sigma_C(X,Y)=\tfrac12(\lambda-\mu,\lambda-\mu)_C=4.
\]
Every trail of $P_{3,6}^{(3),C}$ satisfies $h_1+h_3+h_6=2$.
The last operator $E_3^{(h_6)}$ reaches $\lambda$, whose
$3$-string has length $\langle\alpha_3^\vee,\lambda\rangle=1$.
Thus $h_1+h_3\ge1$. The trail $(1,2,0,0,0,1)$ attains the bound.
Indeed, its nonzero divided powers follow the extremal strings
\[
 v_\mu \xrightarrow{\ E_3\ } v_{s_2s_3\lambda}
       \xrightarrow{\ E_2^{(2)}\ } v_{s_3\lambda}
       \xrightarrow{\ E_3\ } v_\lambda
\]
up to nonzero scalars. Hence $\trm^C(X,Y)=1$, and
Theorem~\ref{thm:fold-box} gives
\[
                 \mathfrak d_C(N[1,3],N[6,6])=4-2\cdot1=2 .
\]
\end{example}

\subsection{Affine determinantial modules in finite type \texorpdfstring{$ADE$}{ADE}}
\label{subsec:positive-word-affine}

Let $C$ be of type $ADE$ and $\mathbf i$ any positive braid word.
Fix a quantum affine algebra $U_q'(\mathfrak g_{\rm aff})$ with
finite diagram $C$ and a complete duality datum $\mathbb D$ in
the Hernandez--Leclerc category $\mathscr C^0_{\mathfrak g_{\rm aff}}$
\cite[\S2]{KKOP-AffineIII}. Write $C_k^{\mathbb D,\mathbf i}$ for
the affine cuspidal module at position $k$. For a box $[a,b]$,
list the positions of color $i_a$ in it as $a=k_1<\cdots<k_m=b$.
The affine determinantial module is the simple head
\[
 N^{\mathbb D,\mathbf i}[a,b]
 =\operatorname{hd}\bigl(C_{k_m}^{\mathbb D,\mathbf i}\otimes\cdots
                         \otimes C_{k_1}^{\mathbb D,\mathbf i}\bigr)
\]
of the tensor product in reverse order
\cite[(4.4) and Definition~4.8]{KKOP-AffineIII}.

For simple quantum affine modules $P,P'$, put
$\Lambda_{\rm aff}(P,P')=\operatorname{Deg}c_{P,P'}(t)$, where
$c_{P,P'}(t)$ is a renormalizing scalar of the universal $R$-matrix
and $\operatorname{Deg}$ is the degree homomorphism of
\cite[\S1.3]{KKOP-AffineIII}. We use the normalization
\[
 \mathfrak d_{\rm aff}(P,P')=
 \tfrac12\bigl(\Lambda_{\rm aff}(P,P')+\Lambda_{\rm aff}(P',P)\bigr)
\]
of \cite[Definition~1.1 and Proposition~1.2]{KKOP-AffineIII}.

\begin{corollary}[Quantum affine $\mathfrak d$-invariant]
\label{cor:positive-word-affine-d}
For boxes $A=[a,b]$ and $B=[c,d]$ in $\mathbf i$ with $a\le c$,
\begin{equation}\label{eq:positive-word-affine-d}
 \mathfrak d_{\rm aff}\bigl(N^{\mathbb D,\mathbf i}[a,b],
                             N^{\mathbb D,\mathbf i}[c,d]\bigr)
      =\tfrac12(W_A\parallel W_B)_F
      =-\operatorname{ord}_{z=0}R_{A,B}(z).
\end{equation}
\end{corollary}
\begin{proof}
Write $N_E=N^{\mathbb D,\mathbf i}[u,v]$ for $E=[u,v]$.
By \cite[Proposition~8.4 and Theorem~9.4]{KKOP-AffineIII}, the
categorification for $\mathbf i$ is $\Lambda$-monoidal with
compatible diagonal $2I$. Identify the initial boxes
$[k_{\min},k]$ in the two seeds. The box moves and
\cite[Proposition~9.2]{JungOh-Folding} then identify $W_E$ with
$[N_E]$ for every box $E$. In particular, both $N_A$ and $N_B$
are reachable simples.

The exchange matrices in \cite[(8.5)]{KKOP-AffineIII} and
\cite[(3.5)]{JungOh-Folding} differ by an overall sign.
Cao's comparison \cite[Corollary~5.17]{Cao-FInvariant} and
Lemma~\ref{lem:sign-F} thus give
\[
 2\mathfrak d_{\rm aff}(N_A,N_B)
 =([N_A]\parallel[N_B])_{F,\rm cat}=(W_A\parallel W_B)_F .
\]
The second equality in \eqref{eq:positive-word-affine-d} follows
from Theorem~\ref{thm:positive-word-minor} since $\delta_i=1$.
\end{proof}

For $\mathbf i=(i,i,i)$, put $P_k=N^{\mathbb D,\mathbf i}[k,k]$.
Example~\ref{ex:positive-word-rank-one} gives
\[
 \begin{aligned}
 \mathfrak d_{\rm aff}(P_1,P_2)
    &=-\operatorname{ord}_{z=0}(1+z^{-1})=1,\\
 \mathfrak d_{\rm aff}(P_1,P_3)
    &=-\operatorname{ord}_{z=0}(2)=0 .
 \end{aligned}
\]
The first value agrees with the formula for successive affine cuspidal
modules in \cite[Theorem~5.16(ii)]{KKOP-AffineIII}. The second pair
strongly commutes by \cite[Proposition~1.2(ii)]{KKOP-AffineIII}.

\section{Adapted words and the inverse \texorpdfstring{$t$}{t}-Cartan matrix}
\label{sec:ade}

For sink-adapted reduced words, sums of simple-root coordinates
solve the tropical recursion of Theorem~\ref{thm:tropical-box-recursion}.
When the orientation admits a height function, these coordinates
are coefficients of the inverse $t$-Cartan matrix.

\subsection{A formula in terms of positive roots}
\label{subsec:adapted-root}

Let $\Gamma_C$ be the simple graph of the symmetrizable generalized
Cartan matrix $C=(c_{hg})_{h,g\in J}$, with vertex set $J$ and edge set
\[
 E(\Gamma_C)
 =\{\{h,g\}\mid h\ne g,\ c_{hg}<0\}.
\]
Write $h\sim g$ for adjacency in $\Gamma_C$ and fix an acyclic
orientation $Q$. A word $\mathbf i=(i_1,\ldots,i_r)$ is
\emph{sink-adapted} to $Q$ if each $i_s$ is a sink after successively
reversing the arrows incident with $i_1,\ldots,i_{s-1}$.
We use the modules $N[a,b]$ of Section~\ref{sec:quiver-hecke-boxes}
and $q_A(B)$ of Theorem~\ref{thm:positive-word-minor}.

Fix a sink-adapted reduced word $\mathbf i$. Let $M_h$ count
the occurrences of $h$ and set
\[
 v_s=\#\{u<s\mid i_u=i_s\},\qquad
 \beta_s=w_{\le s-1}\alpha_{i_s},\qquad
 \beta_{i_s,v_s+1}=\beta_s .
\]
Thus $\beta_{h,p}$ is the root at the $p$th occurrence of $h$,
numbered from $1$. Set $\beta_{h,p}=0$ for $p\le0$ and write
$[\alpha_i]\beta$ for the coefficient of $\alpha_i$ in $\beta$.
For boxes $A=[a,b]$ and $B=[c,d]$ of colors $i,j$, respectively,
put
\[
 k=v_b-v_a+1,\qquad \ell=v_d-v_c+1,\qquad
 K=\max(k,\ell),\qquad L=\min(k,\ell).
\]

\begin{theorem}[Root formula for adapted words]
\label{thm:adapted-root}
For any boxes $A,B$ in a common sink-adapted reduced word,
\begin{equation}\label{eq:adapted-root}
 q_A(B)=\max_{\mathbf e\in\operatorname{supp}F_B}(e_b-e_{a^-})
       =\sum_{u=0}^{L-1}[\alpha_i]\beta_{j,v_c-v_b+u}.
\end{equation}
In particular, if $a\le c$, then
\begin{equation}\label{eq:adapted-root-d}
 \mathfrak d_C(N[a,b],N[c,d])
 =\tfrac12(W_A\parallel W_B)_F
 =\delta_i\sum_{u=0}^{L-1}[\alpha_i]\beta_{j,v_c-v_b+u}.
\end{equation}
\end{theorem}

\begin{proof}
Fix $A$ and put $f_h(p)=[\alpha_i]\beta_{h,p}$. For adjacent vertices
$g\sim h$, let $\eta_{gh}=1$ if $h\to g$ in $Q$ and $\eta_{gh}=0$
if $g\to h$. Since $\mathbf i$ is sink-adapted, its subword on adjacent
vertices $g,h$ is a prefix of the corresponding sequence
\[
\begin{aligned}
 h\to g &\quad\Longrightarrow\quad (g,h,g,h,\ldots),\\
 g\to h &\quad\Longrightarrow\quad (h,g,h,g,\ldots).
\end{aligned}
\]
Indeed, only reflections at $g$ or $h$ reverse their common arrow.

We first show that, for $p<M_h$,
\begin{equation}\label{eq:adapted-mesh}
 f_h(p)+f_h(p+1)
  =\mathbf1_{\{h=i\}}\mathbf1_{\{p=0\}}
    +\sum_{g\sim h}(-c_{gh})f_g(p+\eta_{gh}).
\end{equation}

Let $0\le p<M_h$ and let $x,y$ be the $p$th and $(p+1)$st
occurrences of $h$, with $x=0$ if $p=0$. Then
\[
 w_{\le x}\alpha_h
 =\mathbf1_{\{p=0\}}\alpha_h-\beta_{h,p},
 \qquad
 w_{\le y-1}\alpha_h=\beta_{h,p+1}.
\]
By the alternating property, for each $g\sim h$,
\[
 \sum_{\substack{x<s<y\\i_s=g}}\beta_s
 =\beta_{g,p+\eta_{gh}}.
\]
Consequently,
\[
\begin{aligned}
 \beta_{h,p+1}+\beta_{h,p}-\mathbf1_{\{p=0\}}\alpha_h
 &=w_{\le y-1}\alpha_h-w_{\le x}\alpha_h\\
 &=\sum_{x<s<y}w_{\le s-1}(s_{i_s}-1)\alpha_h\\
 &=-\sum_{x<s<y}c_{i_s h}\beta_s\\
 &=\sum_{g\sim h}(-c_{gh})\beta_{g,p+\eta_{gh}}.
\end{aligned}
\]
Taking the $\alpha_i$-coordinate gives \eqref{eq:adapted-mesh}.
For $p<0$, both sides vanish.

For $m\ge0$ and $T\in\ZZ$ write
\[
 Q_h(m,T)=\sum_{u=0}^{\min(k,m)-1} f_h(T+u)
\]
whenever the indices are at most $M_h$, with $Q_h(0,T)=0$.
Assign $Q_j(\ell,v_c-v_b)$ to $[c,d]$ and zero to the empty box.
The largest index in the sum is at most $v_c+\ell-1=v_d$.
For an initial box we have $v_c=0$ and $v_b\ge k-1$, so all indices
are nonpositive and the assigned value is zero.

We verify \eqref{eq:box-tropical-recursion}. Let $x<y$ be positions
of color $h$ and set
\[
 m=v_y-v_x,\qquad T=v_x-v_b,\qquad
 \epsilon_s=\mathbf1_{\{i_s=i,\,a\le s\le b\}} .
\]
Each neighbor $g$ occurs $m$ times strictly between $x$ and $y$.
At the first such position $s$ we have $v_s=v_x+\eta_{gh}$. Thus the
left-hand side of the recursion and the two entries of the maximum
are, respectively,
\[
 \begin{aligned}
 Z&=Q_h(m,T+1)+Q_h(m,T),\\
 U&=Q_h(m+1,T)+Q_h(m-1,T+1),\\
 V&=\epsilon_x-\epsilon_y+
            \sum_{g\sim h}(-c_{gh})Q_g(m,T+\eta_{gh}).
 \end{aligned}
\]
Subtracting the sums gives
\begin{equation}\label{eq:adapted-first-branch}
 Z-U=\mathbf1_{\{m=k\}}f_h(T+m)\ge0.
\end{equation}
Indeed the terms at $T+m$ cancel for $m<k$, and both differences
vanish for $m>k$. Nonnegativity follows from reducedness.

Summing \eqref{eq:adapted-mesh} for $p=T,\ldots,T+\min(k,m)-1$ gives
\[
 Z-V=\mathbf1_{\{h=i\}}\mathbf1_{\{0\le -T<\min(k,m)\}}
          -\epsilon_x+\epsilon_y .
\]
This is zero if $h\ne i$. If $h=i$, put $n=-T=v_b-v_x$.
The positions $x$ and $y$ lie in $A$ precisely when
$0\le n<k$ and $m\le n<m+k$, respectively. Hence
\[
 \begin{aligned}
 Z-V&=\mathbf1_{\{0\le n<\min(k,m)\}}
       -\mathbf1_{\{0\le n<k\}}+\mathbf1_{\{m\le n<m+k\}}\\
    &=\mathbf1_{\{\max(k,m)\le n<m+k\}} .
 \end{aligned}
\]
If $Z-V=1$, then $T+m=m-n\le0$, so
\eqref{eq:adapted-first-branch} gives $Z=U$. In all cases
$Z=\max\{U,V\}$. The initial values and uniqueness in
Theorem~\ref{thm:tropical-box-recursion} now give
\eqref{eq:adapted-root}, using \eqref{eq:positive-word-support}.
For $a\le c$, equations~\eqref{eq:positive-word-main}
and~\eqref{eq:fold-ordered} give \eqref{eq:adapted-root-d}.
\end{proof}

\begin{example}[Consecutive boxes in type $A_n$]\label{cor:consecutive-type-a}
In the triangular word $(1,\ldots,n)(1,\ldots,n-1)\cdots(1)$
adapted to $n\to\cdots\to1$, let $r_p$ be the position of $i$
in the $p$th block. The prefix $s_1\cdots s_{i-1}$ of this block
sends $\alpha_i$ to $\alpha_1+\cdots+\alpha_i$, and each earlier
block shifts the indices up by one. Thus
$\beta_{i,p}=\alpha_p+\cdots+\alpha_{p+i-1}$. For $k,\ell\ge1$
with $k+\ell\le n+1-i$, we have $v_{r_{k+1}}-v_{r_k}=1$, so
\eqref{eq:adapted-root-d} gives
\[
 \mathfrak d_C(N[r_1,r_k],N[r_{k+1},r_{k+\ell}])
 =\sum_{p=1}^{\min(k,\ell)}[\alpha_i]\beta_{i,p}
 =\min(i,k,\ell).
\]
\end{example}

\subsection{The full inverse \texorpdfstring{$t$}{t}-Cartan series}
\label{subsec:adapted-cartan}

Suppose $Q$ admits a height function $\xi\colon J\to\ZZ$, so that
$\xi_h=\xi_g+1$ on every arrow $h\to g$. Set $H_s=\xi_{i_s}+2v_s$.
Following \cite[\S4.1]{Oh}, define the box centers by
\[
 P=\frac{H_a+H_b}{2}=H_b-k+1,\qquad
 S=\frac{H_c+H_d}{2}=H_c+\ell-1.
\]
Then $N[a,b]$ and $N[c,d]$ are the quiver Hecke KR modules
$V\binom{i}{k}_{P}$ and $V\binom{j}{\ell}_{S}$ of \cite[\S4.2]{Oh}.
Set
\[
 C(t)=C+(t+t^{-1}-2)I,\qquad
 \widetilde C(t)=D\,C(t)^{-1},\qquad
 [L]_t=\sum_{u=0}^{L-1}t^{L-1-2u},
\]
where $\widetilde C(t)$ is expanded at $t=0$.

\begin{corollary}[Inverse $t$-Cartan formula]
\label{cor:adapted-cartan}
For any two boxes in a common sink-adapted reduced word with
a height function as above,
\begin{align}
 \delta_i q_A(B)
   &=[t^{S-P}]\,t^K[L]_t\,\widetilde C_{ij}(t),
     \label{eq:adapted-directed}\\
 \mathfrak d_C(N[a,b],N[c,d])
   &=\tfrac12(W_A\parallel W_B)_F
    =[t^{|P-S|}]\,t^K[L]_t\,\widetilde C_{ij}(t).
     \label{eq:adapted-cartan}
\end{align}
These identities hold in finite, affine and indefinite type.
\end{corollary}
\begin{proof}
Put $a_h(n)=[t^n](C(t)^{-1})_{ih}$. We first prove that
\begin{equation}\label{eq:adapted-root-coefficient}
 [\alpha_i]\beta_{h,p}
 =a_h(\xi_h-\xi_i-1+2p)
 \qquad(p\le M_h).
\end{equation}
For the finite-type case, see also
\cite[Theorem~3.5]{KashiwaraOh-Cuspidal}.

Let $\operatorname{dist}(i,h)$ denote the distance between $i$
and $h$ in the underlying unoriented graph of $C$, with value
$\infty$ for distinct connected components. Put $\mathsf A=2I-C$.
Since
\[
\begin{aligned}
 C(t)^{-1}
 &=t\bigl((1+t^2)I-t\mathsf A\bigr)^{-1}\\
 &=\sum_{r\ge0}\frac{t^{r+1}}{(1+t^2)^{r+1}}\mathsf A^r
\end{aligned}
\]
and $(\mathsf A^r)_{ih}=0$ for $r<\operatorname{dist}(i,h)$,
we have
\[
 a_h(n)=0\qquad
 \bigl(n\le\operatorname{dist}(i,h)\bigr)
\]
as in \cite[Proposition~4.6(i)]{Oh}. In particular,
\[
 p\le0
 \ \Longrightarrow\
 \xi_h-\xi_i-1+2p<\operatorname{dist}(i,h)
 \ \Longrightarrow\
 a_h(\xi_h-\xi_i-1+2p)=0.
\]

Taking the $(i,h)$ entry of $C(t)^{-1}C(t)=I$ gives
\[
 (t+t^{-1})(C(t)^{-1})_{ih}
 +\sum_{g\sim h}c_{gh}(C(t)^{-1})_{ig}
 =\mathbf1_{\{h=i\}}.
\]
Comparing the coefficients of $t^n$, we obtain
\[
 a_h(n-1)+a_h(n+1)
 =\mathbf1_{\{h=i\}}\mathbf1_{\{n=0\}}
  +\sum_{g\sim h}(-c_{gh})a_g(n).
\]
Put $b_h(p)=a_h(\xi_h-\xi_i-1+2p)$. Since
$\xi_g-1+2\eta_{gh}=\xi_h$ for $g\sim h$, substituting
$n=\xi_h-\xi_i+2p$ yields
\[
 b_h(p)+b_h(p+1)
 =\mathbf1_{\{h=i\}}\mathbf1_{\{p=0\}}
  +\sum_{g\sim h}(-c_{gh})b_g(p+\eta_{gh}).
\]
Thus $b_h(p)$ and $f_h(p)$ satisfy the same recurrence
\eqref{eq:adapted-mesh} and vanish for $p\le0$.
By the alternating property, induction in word order gives
$b_h(p)=f_h(p)$, proving \eqref{eq:adapted-root-coefficient}.

Since
\[
 \xi_j-\xi_i-1+2(v_c-v_b+u)
 =H_c-H_b-1+2u=S-P-(K+L-1-2u),
\]
equations \eqref{eq:adapted-root} and
\eqref{eq:adapted-root-coefficient} give
\[
\begin{aligned}
 \delta_i q_A(B)
 &=\delta_i\sum_{u=0}^{L-1}
   a_j\bigl(S-P-(K+L-1-2u)\bigr)\\
 &=[t^{S-P}]\sum_{u=0}^{L-1}
   t^{K+L-1-2u}\widetilde C_{ij}(t)\\
 &=[t^{S-P}]\,t^K[L]_t\widetilde C_{ij}(t).
\end{aligned}
\]

Finally, since $DC(t)=C(t)^{\mathsf T}D$ and $K\ge L$, we have
\[
 G_{ij}(t):=t^K[L]_t\widetilde C_{ij}(t)
 =G_{ji}(t)\in t\ZZ[[t]].
\]
Hence, by Proposition~\ref{prop:klr-F-comparison} and
\eqref{eq:positive-word-both-orders},
\[
\begin{aligned}
 \mathfrak d_C(N[a,b],N[c,d])
 &=\tfrac12(W_A\parallel W_B)_F\\
 &=\delta_i q_A(B)+\delta_j q_B(A)\\
 &=[t^{S-P}]G_{ij}(t)+[t^{P-S}]G_{ij}(t)\\
 &=[t^{|P-S|}]G_{ij}(t).
\end{aligned}
\]
\end{proof}

Oh \cite[Proposition~4.30]{Oh} proved \eqref{eq:adapted-cartan}
for a box and its adjacent singleton, $T$-system exchange pairs
and commuting boxes. Corollary~\ref{cor:adapted-cartan} covers
all pairs in a common sink-adapted reduced word. For $a\le c$,
combining it with \eqref{eq:fold-ordered} gives
\[
 \delta_i\,\trm^C(D[a,b],D[c,d])
  =\sigma_C(D[a,b],D[c,d])
       -[t^{|P-S|}]\,t^K[L]_t\,\widetilde C_{ij}(t).
\]

\begin{example}[An orientation without a height function]
\label{ex:adapted-affine-a2}
In type $A_2^{(1)}$, the arrows $3\to2\to1$ force
$\xi_3-\xi_1=2$, while $3\to1$ forces $\xi_3-\xi_1=1$.
Take the sink-adapted word $\mathbf i=(1,2,3)^4$ and put
$\delta=\alpha_1+\alpha_2+\alpha_3$. Successive reflections give
\[
 \beta_{2u+1}=\alpha_1+u\delta,\qquad
 \beta_{2u+2}=\alpha_1+\alpha_2+u\delta
 \qquad(0\le u\le5).
\]
All these roots are positive, so $\mathbf i$ is reduced.
For $A=[1,4]$ and $B=[8,11]$ we have $v_c-v_b=1$ and $L=2$.
The first two roots of color $2$ are $\beta_{2,1}=\beta_2$
and $\beta_{2,2}=\beta_5$. By \eqref{eq:adapted-root-d},
\[
 \mathfrak d_C(N[1,4],N[8,11])
   =[\alpha_1](\beta_2+\beta_5)=1+3=4.
\]
\end{example}

\subsection{Growth along Coxeter periods in infinite type}
\label{subsec:coxeter-growth}

Assume $C$ is connected and of infinite type, and let $\xi$ be a
height function for $Q$. List the vertices by increasing height,
breaking ties arbitrarily, to obtain $\mathbf c$. Each vertex is
a sink when read, and each edge reverses twice per period. Thus
every finite prefix of $\mathbf c^\infty$ is sink-adapted and,
by \cite[Theorem~1]{Speyer}, reduced.

Fix colors $i,j$ and lengths $k,\ell\ge1$. Let $A$ join the first
and $k$th occurrences of $i$, and let $B_m$ join occurrences $m+1$
and $m+\ell$ of $j$ for $m\ge0$. Write $N_A,N_{B_m}$ for the
corresponding modules. Their defining weights are independent of
the choice of finite prefix containing both boxes. Set
\[
 d(m)=\mathfrak d_C(N_A,N_{B_m}),\qquad
 \nu=\xi_j-\xi_i+\ell-k,\qquad K=\max(k,\ell),\quad L=\min(k,\ell).
\]
In infinite type Fujita and Murakami
\cite[Corollary~3.15]{FujitaMurakami} interpret the entries of the
inverse deformed Cartan matrix as graded dimensions. Here we use
the inverse $t$-Cartan series to determine the growth of $d(m)$.

\begin{corollary}\label{cor:infinite-growth}
The generating function of $d(m)$ is
\begin{equation}\label{eq:infinite-series}
 \sum_{m\ge0}d(m)t^{2m}=t^{K-\nu}[L]_t\,\widetilde C_{ij}(t).
\end{equation}
Let $\rho$ be the spectral radius of $2I-C$. There is a constant
$b>0$ such that
\[
 d(m)=bm+O(1)\quad\text{in affine type},\qquad
 d(m)\sim b\lambda^{2m}\quad\text{in indefinite type},
\]
where in indefinite type $\lambda>1$ is determined by
$\lambda+\lambda^{-1}=\rho$.
\end{corollary}
\begin{proof}
The box $A$ is initial, so $q_{B_m}(A)=0$. As the difference
of centers is $2m+\nu$, Proposition~\ref{prop:klr-F-comparison}
together with \eqref{eq:positive-word-both-orders} and
\eqref{eq:adapted-directed} gives
\[
 d(m)=\delta_i q_A(B_m)=[t^{2m+\nu}]\,t^K[L]_t\widetilde C_{ij}(t).
\]
Every walk from $i$ to $j$ has length at least $\operatorname{dist}(i,j)$
and congruent to $\xi_j-\xi_i$ modulo $2$. By the expansion in the
proof of Corollary~\ref{cor:adapted-cartan}, all powers of
$t^K[L]_t\widetilde C_{ij}(t)$ are congruent to $\nu$ modulo $2$
and are at least $|k-\ell|+\operatorname{dist}(i,j)+2\ge\nu+2$.
This proves \eqref{eq:infinite-series}.

Put $H=D^{1/2}(2I-C)D^{-1/2}$. This matrix is symmetric, irreducible
and nonnegative. Since $2I-H=D^{-1/2}(DC)D^{-1/2}$, we have
$\rho=2$ in affine type and $\rho>2$ in indefinite type.
By the Perron--Frobenius theorem, $\rho$ is simple with a positive
unit eigenvector $v$. The diagonal
matrix $\operatorname{diag}((-1)^{\xi_h})$ conjugates $H$ to $-H$.
Thus the two extreme eigenvalues $\pm\rho$ are simple, with unit
eigenvectors $v$ and $((-1)^{\xi_h}v_h)_h$.

Write $P_\theta$ for the orthogonal projection onto the
$\theta$-eigenspace of $H$. We have
\[
 \widetilde C_{ij}(t)=\sqrt{\delta_i\delta_j}
 \sum_\theta(P_\theta)_{ij}\frac{t}{1-\theta t+t^2}.
\]
Set $f_n(\theta)=[t^n]\,t/(1-\theta t+t^2)$. In the expression
\[
 d(m)=\sum_{u=0}^{L-1}[t^{n_u}]\widetilde C_{ij}(t),
 \qquad n_u=2m+\xi_j-\xi_i-2k+1+2u,
\]
the terms for $\rho$ and $-\rho$ contribute equally, since
$f_{n_u}(-\rho)=(-1)^{n_u-1}f_{n_u}(\rho)$.
For $n\ge1$,
\[
 f_n(\rho)=
 \begin{cases}
 n,&\rho=2,\\
 (\lambda^n-\lambda^{-n})/(\lambda-\lambda^{-1}),&\rho>2.
 \end{cases}
\]
For $|\theta|<\rho$, the same quadratic denominator gives
$f_n(\theta)=O(1)$ if $\rho=2$ and $f_n(\theta)=o(\lambda^n)$
if $\rho>2$. Summing the two extreme contributions gives
\[
 b=2\sqrt{\delta_i\delta_j}\,v_i v_j
 \begin{cases}
 2L,&\rho=2,\\
 \lambda^{\nu-K}[L]_\lambda/(\lambda-\lambda^{-1}),&\rho>2.
 \end{cases}
\]
Here $[L]_\lambda$ denotes $[L]_t$ at $t=\lambda$. In both cases $b>0$.
\end{proof}

For singletons, \eqref{eq:infinite-series} recovers the full series,
\[
 \widetilde C_{ij}(t)
 =t^{\xi_j-\xi_i-1}\sum_{m\ge0}d(m)t^{2m}
 \qquad(k=\ell=1).
\]

\begin{example}[A family in type $A_1^{(1)}$]
\label{ex:adapted-affine-a1}
Let $c_{12}=c_{21}=-2$ and $\xi=(0,1)$. For $m\ge2$ take
$\mathbf i=(1,2)^{m+1}$, a sink-adapted reduced word in the
infinite dihedral group. For $A=[1,3]$ and $B=[2m,2m+2]$
we have $k=\ell=2$, $P=1$ and $S=2m$. Direct inversion gives
$\widetilde C_{12}(t)=2t^2/(1-t^2)^2$. Hence
\[
 \mathfrak d_C(N[1,3],N[2m,2m+2])
  =[t^{2m-1}](t+t^3)\frac{2t^2}{(1-t^2)^2}
  =2(m-1)+2(m-2)=4m-6 .
\]
This is $d(m-1)$ in Corollary~\ref{cor:infinite-growth} for
$\mathbf c=(1,2)$ and $k=\ell=2$.
\end{example}

\subsection{The coefficient formula in all finite types}

Let $C$ be connected of finite type with Coxeter number $h$.
For any orientation $Q$, choose a sink-adapted reduced word for
$w_0$. In the notation of Section~\ref{subsec:adapted-cartan}, set
\[
 \widetilde C_{ij}^{[h]}(t)=\sum_{v=1}^h
            \bigl([t^v]\widetilde C_{ij}(t)\bigr)t^v .
\]

\begin{corollary}[Oh's finite-type formula {\cite[Theorem~4.18]{Oh}}]
\label{cor:finite-folded-cartan}
For boxes $A=[a,b]$ and $B=[c,d]$ of colors $i,j$, lengths
$k,\ell$ and centers $P,S$, put $X=D[a,b]$ and $Y=D[c,d]$. Then
\[
       \mathfrak d_C(N[a,b],N[c,d])
           =[t^{|P-S|}]\,t^K[L]_t\,\widetilde C_{ij}^{[h]}(t).
\]
If $a\le c$, the intrinsic trail minimum therefore satisfies
\[
       \delta_i\,\trm^C(X,Y)
          =\sigma_C(X,Y)-[t^{|P-S|}]\,t^K[L]_t\,\widetilde C_{ij}^{[h]}(t).
\]
\end{corollary}
\begin{proof}
Write $w_0\alpha_j=-\alpha_{j^*}$.
In our convention for sinks, the heights of color $j$ in the
adapted word for $w_0$ satisfy
\[
 \xi_j\le H_s<\xi_{j^*}+h\qquad(i_s=j).
\]
This is \cite[Theorem~4.3(i),(iii)]{KashiwaraOh-Cuspidal}
applied to $Q^{\rm op}$ with heights $-\xi$ and coordinates $-H_s$.
By symmetry suppose $S\ge P$. Each coefficient of
$\widetilde C_{ij}(t)$ used in \eqref{eq:adapted-cartan} has index
\[
 n=H_c-H_b-1+2u\le H_d-H_b-1
   <h+\operatorname{dist}(i,j^*)-1\qquad(0\le u<L).
\]
Here we used $\xi_{j^*}-\xi_i\le\operatorname{dist}(i,j^*)$.
If $n>h$, then \cite[Corollary~3.6(3)]{KashiwaraOh-Cuspidal}
and \cite[Proposition~4.6(i)]{Oh} give
\[
 [t^n]\widetilde C_{ij}(t)
   =-[t^{n-h}]\widetilde C_{i,j^*}(t)=0.
\]
Thus truncation at $h$ does not change the coefficient in
\eqref{eq:adapted-cartan}, proving the first equality. For $a\le c$,
the second follows from \eqref{eq:fold-ordered}.
\end{proof}

\section{Full \texorpdfstring{$q$}{q}-characters of Kirillov--Reshetikhin modules}
\label{sec:kr-characters}

We now use Theorem~\ref{thm:positive-word-minor} before
tropicalization. Let $\mathfrak g$ be a finite-dimensional simple Lie
algebra with Cartan matrix $C$ indexed by $J$. We work with
finite-dimensional type~$1$ modules over the untwisted quantum loop
algebra $U_q(L\mathfrak g)$ for generic $q$. Write $L(M)$ for
the simple module with highest $\ell$-weight monomial $M$. In our
convention the KR module of color $i$ and length $k$ is
\[
 W^{(i)}_{k,q^s}=L\left(\prod_{v=0}^{k-1}Y_{i,s+2v\delta_i}\right),
 \qquad Y_{j,p}=Y_{j,q^p}.
\]
A common change $Y_{j,p}\mapsto Y_{j,zq^{p-s}}$ gives the formula
for $W^{(i)}_{k,z}$ at any $z\in\CC^\times$.

Hernandez and Leclerc recover full KR characters by spectral
translation from normalized truncated characters expressed as
$F$-polynomials \cite[Theorem~4.8 and Remark~4.9]{HL-KR}.
See also \cite[Lemma~5.28]{cao2026partial}. For general $\mathcal Q$-data,
Fujita, Hernandez, Oh and Oya relate quantum unipotent minors to
truncated characters \cite[(8.7)]{FHOO-Positivity} and treat arbitrary
adapted sequences \cite[Proposition~5.14 and Theorem~5.16]{FHOO-Clusters}.
We determine the exact truncation that preserves the full character
and evaluate it directly in the $Y$-variables.

\subsection{Unfolding and compatible readings}
\label{subsec:kr-spectral}
Let $(\Delta,\sigma)$ be the simply laced unfolding of
\cite[\S2.1]{FO-Qdata}. We identify $J$ with the set of $\sigma$-orbits
in $\Delta_0$ and write $\bar b$ for the orbit of $b$.
Here $|\bar b|=\delta_{\bar b}$ and $c_{ij}$ is the sum over
the orbit $j$ in any row of the Cartan matrix of $\Delta$ indexed
by a lift of $i$. In the column-sum convention
of Section~\ref{subsec:fold-trails}, $\delta_i|O_i|$ is constant.
For example, in type $B_n$ with $n\ge3$, the column sums in
Section~\ref{subsec:fold-trails} allow the cover $D_{n+1}$.
The row sums here come from $A_{2n-1}$.
Put $\rho=|\sigma|=\max_i\delta_i$
and $R=\rho h^\vee$, where $h^\vee$ is the dual Coxeter number of
$\mathfrak g$. The data in each type are given by
\[
\begin{array}{c|ccccc}
 \mathfrak g & A,D,E & B_n & C_n & F_4 & G_2\\ \hline
 \Delta & \text{same diagram} & A_{2n-1} & D_{n+1} & E_6 & D_4\\
 |\sigma| & 1 & 2 & 2 & 2 & 3\\
 R & h & 4n-2 & 2n+2 & 18 & 12
\end{array}.
\]

A \emph{$\mathcal Q$-datum} for $\mathfrak g$ is a triple
$\mathcal Q=(\Delta,\sigma,\eta)$ whose \emph{height function}
$\eta\colon\Delta_0\to\ZZ$ satisfies the following conditions
\cite[Definition~2.5]{FO-Qdata}.
\begin{enumerate}
\item[\textup{(H1)}] If $b\sim f$ in $\Delta$ and
$\delta_{\bar b}=\delta_{\bar f}=m$, then $|\eta_b-\eta_f|=m$.
\item[\textup{(H2)}] If $i\sim j$ in $J$ and $\delta_i<\delta_j$,
then $\delta_i=1$ and $\delta_j=\rho$. For $i=\{b\}$, there is
a unique $f^\circ\in j$ satisfying
\[
 |\eta_b-\eta_{f^\circ}|=1,\qquad
 \eta_{\sigma^v(f^\circ)}=\eta_{f^\circ}-2v
 \quad(0\le v<\rho).
\]
\end{enumerate}
Fix such a datum and set
\begin{equation}\label{eq:kr-vertices}
 \mathcal V=\{(b,p)\in\Delta_0\times\ZZ
       \mid p\equiv\eta_b\pmod{2\delta_{\bar b}}\}.
\end{equation}
For each $i\in J$, there exists a unique
$\epsilon_i\in\{0,1\}$ such that
\begin{equation}\label{eq:kr-residues}
 \bigsqcup_{\bar b=i}
 \left(\eta_b+2\delta_i\ZZ\right)
 =\epsilon_i+2\ZZ.
\end{equation}
Indeed, this is immediate for singleton orbits.
At a multiple edge, condition \textup{(H2)} shows that
the heights in the larger orbit represent all residue
classes of one parity modulo $2\rho$ exactly once.
For adjacent vertices $b\sim f$ with
$\delta_{\bar b}=\delta_{\bar f}=m$,
condition \textup{(H1)} gives
\[
 \eta_{\sigma^v(b)}
 \equiv\eta_{\sigma^v(f)}+m\pmod{2m}
 \qquad(0\le v<m).
\]
Thus the same property propagates along equal-length edges.

Consequently, each $(i,p)$ with
$p\equiv\epsilon_i\pmod2$ admits a unique lift
$(b,p)\in\mathcal V$ satisfying $\bar b=i$.
In particular, distinct vertices of $\mathcal V$
correspond to distinct spectral variables $Y_{\bar b,p}$.
Adding one to all heights interchanges the two parities.

A total ordering $(a_v,p_v)_{v\in K}$ of a subset of $\mathcal V$,
indexed by an interval $K$ of $\ZZ$, is a \emph{compatible reading}
if
\[
 u<v\quad\text{and}\quad (a_u=a_v\ \text{or}\ a_u\sim a_v)
 \quad\Longrightarrow\quad p_u>p_v.
\]
Reading by decreasing spectral index $p$ is compatible, with
arbitrary order within each layer. We take predecessors and
successors in the lifted colors $a_v\in\Delta_0$. In a reading
of $\mathcal V$ the next occurrence of $a_v$ satisfies
$p_{v^+}=p_v-2\delta_{\bar a_v}$.

A compatible reading of
$\mathcal V_{\le\eta}=\{(b,p)\in\mathcal V\mid p\le\eta_b\}$
gives a one-sided $\mathcal Q$-adapted word
$\mathbf a=(a_1,a_2,\ldots)$. Indeed, the largest unread
index of each color is its current height. Starting with
$\eta^{(0)}=\eta$, at step $v$ we read a source $a_v$ and lower
its height according to
\[
 p_v=\eta^{(v-1)}_{a_v}>\eta^{(v-1)}_f\quad(f\sim a_v),
 \qquad
 \eta^{(v)}_b=\eta^{(v-1)}_b
       -2\delta_{\bar b}\mathbf1_{\{b=a_v\}}.
\]
Conversely, every $\mathcal Q$-adapted infinite word arises this way
\cite[Lemma~5.3 and Example~5.6]{FHOO-Clusters}. In simply laced
type, taking $\eta=-\xi$ recovers the sink convention of
Section~\ref{sec:ade}.

Let $w_0$ be the longest element of the Weyl group of type
$\Delta$, and let $b\mapsto b^*$ be the involution determined
by $w_0\alpha_b=-\alpha_{b^*}$.
Following \cite[(4.7)]{FHOO-Clusters}, define
\begin{equation}\label{eq:kr-dual-height}
 (\mathrm D^{\pm1}\eta)_b=\eta_{b^*}\pm R.
\end{equation}
Since $\eta_{b^*}+R\equiv\eta_b\pmod{2\delta_{\bar b}}$,
the map $(b,p)\mapsto(b^*,p+R)$ preserves $\mathcal V$.
The twisted Auslander--Reiten quiver $\Gamma_{\mathcal Q}$ has
vertex set
\[
 (\Gamma_{\mathcal Q})_0
 =\mathcal V_{\le\eta}
   \setminus\mathcal V_{\le\mathrm D^{-1}\eta}
 =\{(b,p)\in\mathcal V
     \mid \eta_{b^*}-R<p\le\eta_b\}.
\]
Every compatible reading of these vertices gives a
$\mathcal Q$-adapted reduced expression
$w_0=s_{a_1}\cdots s_{a_N}$, where $N=|\Phi_\Delta^+|$
\cite[(2.8), Theorem~2.24]{FO-Qdata}. Its reflections take $\eta$
to $\mathrm D^{-1}\eta$ \cite[Proposition~5.1]{FHOO-Clusters}.
Thus the quiver for $\mathrm D\mathcal Q=(\Delta,\sigma,\mathrm D\eta)$
fills the preceding region
$\mathcal V_{\le\mathrm D\eta}\setminus\mathcal V_{\le\eta}$.
Prepending the reduced words for $\mathrm D\mathcal Q$,
$\mathrm D^2\mathcal Q,\ldots$ extends the one-sided reading
to a two-sided compatible reading of $\mathcal V$.

\begin{example}[A compatible reading in type $B_2$]\label{ex:kr-B2-reading}
Take $C=\left(\begin{smallmatrix}2&-1\\-2&2\end{smallmatrix}\right)$,
so $(\delta_1,\delta_2)=(2,1)$ and $R=6$. In the unfolding $A_3$,
we have $\sigma(b)=b^*=4-b$, with $\bar1=\bar3=1$ and $\bar2=2$.
For $\eta=(0,1,2)$ we obtain
\[
 \mathcal V
 =\{(1,4m),(2,2m+1),(3,4m+2)\mid m\in\ZZ\},
\]
with $\mathrm D\eta=(8,7,6)$ and $\mathrm D^{-1}\eta=(-4,-5,-6)$.
Reading by decreasing spectral index gives the two blocks
\[
\begin{array}{c|rrrrrr|rrrrrr}
 &\multicolumn{6}{c|}{(\Gamma_{\mathrm D\mathcal Q})_0}
 &\multicolumn{6}{c}{(\Gamma_{\mathcal Q})_0}\\ \hline
 v       &-5&-4&-3&-2&-1&0 &1&2&3&4&5&6\\
 p_v     & 8& 7& 6& 5& 4&3 &2&1&0&-1&-2&-3\\
 a_v     & 1& 2& 3& 2& 1&2 &3&2&1&2&3&2\\
 \bar a_v& 1& 2& 1& 2& 1&2 &1&2&1&2&1&2
\end{array}
\]
They give the reduced expressions
\[
 w_0=s_1s_2s_3s_2s_1s_2=s_3s_2s_1s_2s_3s_2
\]
in type $A_3$. The one-sided word is $(3,2,1,2)^\infty$.
Its first six reflections take $\eta$ to $\mathrm D^{-1}\eta$.
\[
\begin{aligned}
 (0,1,2)
 &\xrightarrow{3}(0,1,-2)
 \xrightarrow{2}(0,-1,-2)
 \xrightarrow{1}(-4,-1,-2)\\
 &\xrightarrow{2}(-4,-3,-2)
 \xrightarrow{3}(-4,-3,-6)
 \xrightarrow{2}(-4,-5,-6).
\end{aligned}
\]
Although $\bar a_1=\bar a_3=1$, the lifted colors are $3$ and $1$.
Thus $1^+=5$ and $p_{1^+}=p_1-4=-2$. Similarly, $2^+=4$ and $3^+=7$.
\end{example}

\begin{lemma}[See {\cite[(2.8), Theorem~2.24]{FO-Qdata}},
{\cite[Lemma~4.17]{FHOO-Positivity}}]
\label{lem:kr-longest-prefix}
For any integer $t$, reading the vertices $(b,p)\in\mathcal V$
with $t<p\le t+R$ in decreasing order of $p$ gives a reduced
word for $w_0$ in type $\Delta$.
\end{lemma}

\begin{proof}
Put
\[
 \zeta_b=\max\{p\le t+R\mid (b,p)\in\mathcal V\}.
\]
The defining conditions of a $\mathcal Q$-datum show that
$\zeta$ is a height function.
Indeed, on an edge of equal orbit size $m$, the two maxima
differ by $m$. At a multiple edge, the maxima on the long
orbit decrease by two in cyclic $\sigma$-order, starting
from the largest one, which differs by one from the maximum
on the short orbit.

Let $\mathcal Q_\zeta=(\Delta,\sigma,\zeta)$.
Since $(b,p)\mapsto(b^*,p+R)$ preserves $\mathcal V$, we have
\[
 \zeta_{b^*}-R
 =\max\{p\le t\mid(b,p)\in\mathcal V\}.
\]
Hence, by \cite[(2.8)]{FO-Qdata}, its twisted
Auslander--Reiten quiver has vertex set
\[
 \begin{aligned}
 (\Gamma_{\mathcal Q_\zeta})_0
 &=\{(b,p)\in\mathcal V\mid
          \zeta_{b^*}-R<p\le\zeta_b\}\\
 &=\{(b,p)\in\mathcal V\mid t<p\le t+R\}.
 \end{aligned}
\]
Reading these vertices in decreasing order of $p$ is a
compatible reading of $\Gamma_{\mathcal Q_\zeta}$.
The assertion now follows from
\cite[Theorem~2.24]{FO-Qdata}.
\end{proof}

\subsection{The minor formula and finite truncations}
In the simply connected group of type $\Delta$, define
\[
 Y_v=Y_{\bar a_v,p_v},\qquad
 \mathsf g_b(z)=x_b(z)\alpha_b^\vee(z)
 =\begin{pmatrix}z&1\\0&z^{-1}\end{pmatrix}_{\!b},
 \qquad \mathsf B_v=\mathsf g_{a_v}(Y_v).
\]
Here the matrix is written in the pinned copy of $\mathrm{SL}_2$
at $b$. The product over the layer of spectral index $p$ is
\[
 G_p=\prod_{(b,p)\in\mathcal V}\mathsf g_b(Y_{\bar b,p}).
\]
Its factors commute because distinct colors in a layer are
nonadjacent. An empty layer contributes the identity.

\begin{theorem}[A single minor in all finite types]
\label{thm:kr-full-minor}
Let $\mathfrak g$ be of finite type and
$\mathcal Q=(\Delta,\sigma,\eta)$ an arbitrary $\mathcal Q$-datum
for $\mathfrak g$. Fix a compatible reading
$(a_v,p_v)_{v\in\ZZ}$ of $\mathcal V$.
For a box $B=[c,d]$ of lifted color $a$ and length $k$, put
\[
 i=\bar a,\qquad s=p_d,\qquad
 t=p_c=s+2(k-1)\delta_i.
\]
Let $e$ be the position of $(a^*,t+R)$ in the reading.
Then $e<c$ and
\begin{equation}\label{eq:kr-single-minor}
 \begin{aligned}
 \chi_q(W^{(i)}_{k,q^s})
   &=\Delta_{\Lambda_a,w_0\Lambda_a}
         (\mathsf B_d\mathsf B_{d-1}\cdots\mathsf B_e)\\
   &=\Delta_{\Lambda_a,w_0\Lambda_a}
         (G_sG_{s+1}\cdots G_{t+R}).
 \end{aligned}
\end{equation}
For a one-sided $\mathcal Q$-adapted reading, the first
formula applies precisely when $t+R\le\eta_{a^*}$.
\end{theorem}

The product has $2(k-1)\delta_i+R+1$ layers. For fixed $a$,
all lengths use the same representation $L(\Lambda_a)$.

To specialize Theorem~\ref{thm:positive-word-minor}, use the simple
root monomials
\[
 A_{i,p}=Y_{i,p-\delta_i}Y_{i,p+\delta_i}
  \prod_{j\sim i}\ \prod_{v=0}^{-c_{ji}-1}
             Y_{j,p+1+c_{ji}+2v}^{-1}.
\]
For $b\in\CC^\times$, write $A_j(b)$ for the image of $A_{j,0}$
under $Y_{h,p}\mapsto Y_{h,bq^p}$. For $i=\bar a_v$ we have
\begin{equation}\label{eq:kr-local}
 Z_v:=A_{i,p_v-\delta_i}^{-1}
  =\frac{\displaystyle
          \prod_{\substack{v<w<v^+\\a_w\sim a_v}}Y_w}
         {Y_vY_{v^+}} .
\end{equation}
Indeed, for $a_w\sim a_v$, compatibility gives
\[
 v<w<v^+\quad\Longleftrightarrow\quad
 p_v-2\delta_i<p_w<p_v.
\]
A neighbor of the same length occurs once in this range, at
$p_v-\delta_i$. Across a multiple edge, if $i$ is long, the
short neighbor occurs at $p_v-1,p_v-3,\ldots,p_v-(2\rho-1)$.
If $i$ is short, the only possible index is $p_v-1$, which
has a unique lift in the long orbit. These are exactly the
numerator factors of $A_{i,p_v-\delta_i}^{-1}$.

The $A_{i,p}$ are multiplicatively independent. In any finite
relation take a factor with nonzero exponent and maximal
$p+\delta_i$. Its $Y_{i,p+\delta_i}$ cannot cancel, since every
neighbor index is below the upper index of its factor.
This argument applies separately in each coset of
$\CC^\times/q^\ZZ$, since different cosets use disjoint sets
of variables. Hence the entire family $A_j(b)$ is
multiplicatively independent.
Thus the $Z_v$ are algebraically independent. The truncation
$\pi_l$ on $\ZZ[Z_v\mid v\in\ZZ]$ sets $Z_v=0$ for $v<l$
and fixes $Z_v$ for $v\ge l$.

For a box $E=[x,y]$ let
\[
 M_E=\prod_{\substack{x\le v\le y\\a_v=a_x}}Y_v,\qquad V_E=L(M_E).
\]
We reserve $M_E$ for the highest monomial and $m_E$ for the seed
monomial in \eqref{eq:word-pointed-expansion}. Set $M_\emptyset=1$
and take $V_\emptyset$ to be trivial.

For $E=[x,y]$ take $x^-$ in the two-sided reading. We have
\begin{equation}\label{eq:kr-character-support}
 \frac{\chi_q(V_E)}{M_E}\in
 1+Z_{x^-}\ZZ_{\ge0}[Z_v\mid v\in\ZZ].
\end{equation}
Indeed, by \cite[Theorem~6.1]{FHOO-Positivity}, every nonconstant
term contains the factor
$A_{\bar a_x,p_x+\delta_{\bar a_x}}^{-1}=Z_{x^-}$.
The remaining factors are inverse root monomials
$A_{j,r+\delta_j}^{-1}$ with $r\equiv\epsilon_j\pmod2$.
By \eqref{eq:kr-residues} there is a unique $v$ for which
$(\bar a_v,p_v)=(j,r+2\delta_j)$, so this factor is $Z_v$.
Thus $\pi_l$ acts on the normalized character in the stated
polynomial ring.

\begin{proposition}[The character at a finite cut]
\label{prop:kr-cut}
In the notation of Theorem~\ref{thm:kr-full-minor}, let $l\le c$.
For $\mathbf a_{[l,d]}=(a_l,\ldots,a_d)$ the mutable positions are
$I_{\rm mut}=\{v\in[l,d]\mid v^+\le d\}$, with $v^+$ taken in the
two-sided reading. Then
\begin{equation}\label{eq:kr-cut}
 \pi_l\left(\frac{\chi_q(V_B)}{M_B}\right)
 =F_B\bigl((Z_v)_{v\in I_{\rm mut}}\bigr)
 =\mathcal R_B(\mathbf u),
 \qquad
 \frac{u_{v^+}}{u_v}=Z_v
 \quad(v\in I_{\rm mut}).
\end{equation}
Moreover, $e<c$, and the left-hand side coincides with
$\chi_q(V_B)/M_B$ if and only if $l\le e$.
\end{proposition}

\begin{proof}
For each box $E$ in $\mathbf a_{[l,d]}$, put
$P_E=\pi_l(\chi_q(V_E)/M_E)$.
By \cite[Theorem~6.3]{FHOO-Positivity}, the $q$-characters
of the KR modules satisfy the interval $T$-system.
For $x<y$ with $a_x=a_y=b$, multiplying \eqref{eq:kr-local}
over the occurrences of $b$ in $[x,y)$ gives
\[
 \frac{\displaystyle\prod_{f\sim b}M_{I_f(x,y)}}
      {M_{[x^+,y]}M_{[x,y^-]}}
 =\prod_{\substack{x\le v<y\\a_v=b}}Z_v.
\]
Thus, after normalization and application of $\pi_l$,
the family $(P_E)_E$ satisfies the same $T$-system
\eqref{eq:normalized-box-T} as the $F$-polynomials under
the specialization $y_v=Z_v$.
By \eqref{eq:kr-character-support}, every nonconstant term of the
normalized character of $V_{[x,y]}$ is divisible by $Z_{x^-}$.
Hence $P_{[x,y]}=1$ whenever $x^-<l$, so the two families
have the same initial values. The first equality in
\eqref{eq:kr-cut} follows by uniqueness of the recursion,
and the second follows from
Theorem~\ref{thm:positive-word-minor}.

Let $M_-$ be the lowest monomial of $V_B$.
By \cite[Corollary~6.9]{FM-Characters},
\begin{equation}\label{eq:kr-lowest}
 M_-=\prod_{r=0}^{k-1}
 Y_{\overline{a^*},s+2r\delta_i+R}^{-1}.
\end{equation}
For any monomial $M$ of $\chi_q(V_B)$, both $M/M_B$ and
$M_-/M_B$ are monomials in the $Z_v$ by
\eqref{eq:kr-character-support}. Hence $M_-/M$ is a Laurent
monomial in these variables. By
\cite[Proposition~6.11]{FM-Characters}, it is also a product of
inverse root monomials $A_j(b)^{-1}$. Multiplicative independence
of the full family forces every exponent of $Z_v$ in $M_-/M$
to be nonnegative. Consequently,
\[
 \frac{M}{M_B}\mid\frac{M_-}{M_B}
 \qquad\text{in }\ZZ[Z_v\mid v\in\ZZ].
\]
Write $M_-/M_B=\prod_v Z_v^{d_v}$ and put
\[
 u=\min\{v\in\ZZ\mid d_v>0\}.
\]
By \eqref{eq:kr-local}, $Y_u$ occurs in $M_-/M_B$ with
exponent $-d_u$, and no $Y_v$ with $v<u$ occurs.
On the other hand, \eqref{eq:kr-lowest} and the definition
of $M_B$ show that the smallest index of a $Y$-variable
occurring in $M_-/M_B$ is $\min\{e,c\}$.
Hence $u=\min\{e,c\}$. Since $Z_{c^-}$ divides $M_-/M_B$,
we have $u\le c^-<c$, and therefore $u=e<c$.

By the above divisibility, $\pi_l$ preserves the normalized
$q$-character if and only if it preserves $M_-/M_B$,
which is equivalent to $l\le u=e$.
\end{proof}

\subsection{From the principal minor to the full character}

\begin{proof}[Proof of Theorem~\ref{thm:kr-full-minor}]
First read the vertices of heights $t+R,\ldots,s$ in decreasing
order, placing $(a^*,t+R)$ first and $(a,s)$ last.
Number the resulting positions $1,\ldots,d$ and let $c$ be the
position of $(a,t)$. Then $e=1$ and
\[
 \mathsf B_d\cdots\mathsf B_1=G_s\cdots G_{t+R}.
\]
By Proposition~\ref{prop:kr-cut}, we have
\begin{equation}\label{eq:kr-principal}
 \chi_q(V_B)=M_B\mathcal R_B(\mathbf u)
 \qquad\text{whenever}\qquad
 \frac{u_{v^+}}{u_v}=Z_v\quad(v^+\le d).
\end{equation}

Put
\[
 D_v=\alpha_{a_v}^\vee(Y_v),\qquad
 T_v=D_d\cdots D_v,\qquad T_{d+1}=1,\qquad
 u_v=Y_v\alpha_{a_v}(T_{v+1}).
\]
Since $\Delta$ is simply laced, \eqref{eq:kr-local} gives
\[
 \frac{u_{v^+}}{u_v}
 =\frac{Y_{v^+}}{Y_v}
  \prod_{v<w\le v^+}
  Y_w^{-\langle\alpha_{a_w}^\vee,\alpha_{a_v}\rangle}
 =\frac{\displaystyle
       \prod_{\substack{v<w<v^+\\a_w\sim a_v}}Y_w}
       {Y_vY_{v^+}}
 =Z_v.
\]
Moreover, conjugation by the torus yields
\begin{equation}\label{eq:kr-tori}
 U_v:=x_{a_v}(u_v)=T_{v+1}\mathsf B_vT_v^{-1},
 \qquad
 \mathsf B_d\cdots\mathsf B_1=U_d\cdots U_1T_1.
\end{equation}

Let $p=c^-$. By Lemma~\ref{lem:kr-longest-prefix}, the
prefix of heights strictly greater than $t$ is a reduced
expression for $w_0$. Since $p$ is the last occurrence of
$a$ in this prefix, we have $w_{\le p}\Lambda_a=w_0\Lambda_a$.
The calculation in the proof of
Proposition~\ref{prop:reduced-F-polynomial} requires only
the reducedness of the prefix through $p$ and therefore gives
\begin{equation}\label{eq:kr-prefix}
 \Delta_{\Lambda_a,w_0\Lambda_a}(U_d\cdots U_1)
 =\left(\prod_{v=1}^p u_v^{m_{vp}}\right)
   \mathcal R_B(\mathbf u).
\end{equation}
To compute the prefactor, put
$\nu_v=s_{a_{v+1}}\cdots s_{a_p}\Lambda_a$ for $0\le v\le p$.
Since $\nu_{v-1}=s_{a_v}\nu_v
=\nu_v-m_{vp}\alpha_{a_v}$, we have
\(
 \langle\alpha_{a_v}^\vee,\nu_{v-1}\rangle
 =-m_{vp},\,
 \nu_{v-1}(D_v)=Y_v^{-m_{vp}}.
\)
Using $T_v=T_{v+1}D_v$, we obtain
\[
 \begin{aligned}
 \nu_{v-1}(T_v)
 &=\nu_{v-1}(T_{v+1})\nu_{v-1}(D_v)\\
 &=\nu_v(T_{v+1})
   \alpha_{a_v}(T_{v+1})^{-m_{vp}}Y_v^{-m_{vp}}\\
 &=\nu_v(T_{v+1})u_v^{-m_{vp}}.
 \end{aligned}
\]
Consequently, telescoping gives
\[
 (w_0\Lambda_a)(T_1)\prod_{v=1}^p u_v^{m_{vp}}
 =\Lambda_a(T_{p+1})
 =\prod_{\substack{p<v\le d\\a_v=a}}Y_v
 =M_B.
\]
Combining \eqref{eq:kr-principal}--\eqref{eq:kr-prefix},
we obtain
\[
 \begin{aligned}
 \Delta_{\Lambda_a,w_0\Lambda_a}(G_s\cdots G_{t+R})
 &=(w_0\Lambda_a)(T_1)
   \Delta_{\Lambda_a,w_0\Lambda_a}(U_d\cdots U_1)\\
 &=M_B\mathcal R_B(\mathbf u)
 =\chi_q(V_B).
 \end{aligned}
\]

Finally, consider an arbitrary compatible reading and put
\[
 \mathcal I=[e,d]\cup\{v\in\ZZ\mid s\le p_v\le t+R\},
 \qquad P=\prod_{v\in\mathcal I}^{\leftarrow}\mathsf B_v,
\]
where the product is taken in decreasing order of $v$.
By compatibility, reordering the factors in increasing order
of $p_v$ only interchanges commuting factors.
In either order, $\mathsf B_d$ is the leftmost factor of
color $a$ and $\mathsf B_e$ is the rightmost factor of
color $a^*$.
Since
\[
 \xi_{\Lambda_a}\mathsf g_b(z)=\xi_{\Lambda_a}
 \quad(b\ne a),\qquad
 \mathsf g_b(z)v_{w_0\Lambda_a}=v_{w_0\Lambda_a}
 \quad(b\ne a^*),
\]
we obtain
\[
 \begin{aligned}
 \Delta_{\Lambda_a,w_0\Lambda_a}
   (\mathsf B_d\cdots\mathsf B_e)
 &=\Delta_{\Lambda_a,w_0\Lambda_a}(P)\\
 &=\Delta_{\Lambda_a,w_0\Lambda_a}(G_s\cdots G_{t+R})
 =\chi_q(V_B).
 \end{aligned}
\]
The one-sided reading contains the interval $[e,d]$
precisely when it contains $(a^*,t+R)$, equivalently,
$t+R\le\eta_{a^*}$.
\end{proof}

\begin{example}[The long node of $B_2$]\label{ex:kr-B2}
Return to Example~\ref{ex:kr-B2-reading}. In increasing spectral
order from $0$ to $6$ the lifted colors are $1,2,3,2,1,2,3$.
Write $L_p=Y_{1,p}$ and $S_p=Y_{2,p}$. Theorem~\ref{thm:kr-full-minor}
gives $\chi_q(W^{(1)}_{1,1})$ as the $(1,4)$-entry of
\[
 \mathsf g_1(L_0)\mathsf g_2(S_1)\mathsf g_3(L_2)
 \mathsf g_2(S_3)\mathsf g_1(L_4)\mathsf g_2(S_5)\mathsf g_3(L_6)
 \ \in\ \mathrm{SL}_4.
\]
Thus
\[
 \chi_q(W^{(1)}_{1,1})=
 L_0+\frac{S_1S_3}{L_4}+\frac{S_1}{S_5}
       +\frac{L_2}{S_3S_5}+\frac{1}{L_6},
\]
in agreement with \cite[Example~3.9]{HL-KR} and
\cite[Proposition~8.1]{Zeitlin-Miura} after a spectral shift.
The two short-root variables in the second term come from
$A_{1,2}^{-1}=S_1S_3/(L_0L_4)$.
Numbering the reversed word $(3,2,1,2,3,2,1)$ from $1$ to $7$,
we obtain from \eqref{eq:kr-cut}
\[
 \frac{\chi_q(W^{(1)}_{1,1})}{L_0}
   =F_{[7,7]}(Z_1,Z_2,Z_3,Z_4)
   =1+Z_3\bigl(1+Z_2+Z_2Z_4(1+Z_1)\bigr).
\]
For $k=2$ the same matrix entry, with the product continued through
height $10$, gives $\chi_q(W^{(1)}_{2,1})$. At $Y_{j,p}=1$ its
value is $14$.
\end{example}

\subsection{Comparison with the formula of Francone and Leclerc}
\label{subsec:kr-bands}
In type $ADE$ we compare \eqref{eq:kr-single-minor} with the KR
specialization of the $(G,c)$-band construction. Here $c$ denotes
a Coxeter element. Following \cite[\S\S5--6]{FL-Introduction}, set
$m_i=\min\{m\ge0\mid c^m\Lambda_i=w_0\Lambda_i\}$.
On a band $(g(v))_{v\in\ZZ}$ the function representing the KR
class is
\[
 \theta_{i,k}^{(n)}
  =\Delta_{\Lambda_i,\Lambda_i}(g(n)g(n+k)^{-1}).
\]
Translate the band on the right by $g(n+k)^{-1}$ and apply the gluing
relation \cite[Proposition~16, (6)]{FL-Introduction} $m_i$ times.
This gives
\[
 \theta_{i,k}^{(n)}
  =\Delta_{w_0\Lambda_i,\Lambda_i}(g(n-m_i)g(n+k)^{-1}).
\]
On the open set where the factorizations exist for
$n-m_i\le v\le n+k$, write $g(v)=u(v)b(v)$ with $u(v)\in N$
and $b(v)\in B^-$. The lowest-weight covector and the highest-weight
vector remove the two unipotent factors. With
$\ell(v)=b(v)b(v+1)^{-1}$ the remaining product is
$\ell(n-m_i)\cdots\ell(n+k-1)$. Thus, under the map $\kappa$ of
\cite[Proposition~20, (9)--(11) and Theorem~30]{FL-Introduction},
we obtain for $s=2n+1-\xi_i$
\begin{equation}\label{eq:kr-bands}
 \kappa\bigl(\chi_q(W^{(i)}_{k,q^s})\bigr)
 =\Delta_{w_0\Lambda_i,\Lambda_i}
       \bigl(\ell(n-m_i)\cdots\ell(n+k-1)\bigr).
\end{equation}

Choose a bipartite Coxeter word with heights $\xi_j=0$ on the
first part and $\xi_j=-1$ on the second. Our spectral convention
then corresponds to $\eta_j\equiv1-\xi_j\pmod 2$.
Counting the vertices in row $j$ of the Auslander--Reiten quiver
gives $2m_j=h+\xi_j-\xi_{j^*}$
\cite[Lemma~5.6]{FL-Bands}, \cite[(1.5)]{FO-Qdata}.
Factor $\ell(v)$ in Coxeter order as
$\prod_j y_j(z_{j,v}^{-1})\alpha_j^\vee(z_{j,v})$
\cite[Proposition~2.6]{Zeitlin-Miura}. By the definition of $\kappa$,
\[
 z_{j,v}^{-1}
  =\kappa\bigl(Y_{j^*,2(v+m_{j^*})+1-\xi_{j^*}}\bigr)
  =\kappa\bigl(Y_{j^*,2v+1+h-\xi_j}\bigr).
\]
The automorphism interchanging $x_j$ with $y_{j^*}$ takes this
rank-one factor to $\mathsf g_{j^*}(z_{j,v}^{-1})$ and interchanges
the two extremal weights in \eqref{eq:kr-bands}. Indeed it acts on
the torus by $w_0$ and takes $\dot w_0$ to $\dot w_0^{-1}$.
The intertwiner on $L(\Lambda_i)$ sending $v_{\Lambda_i}$ to
$v_{w_0\Lambda_i}$ therefore sends $v_{w_0\Lambda_i}$ back to
$v_{\Lambda_i}$.

The factors now run through consecutive layers in increasing
spectral order. The first factor of color $i$ has index $s$ and
the last of color $i^*$ has index $s+2(k-1)+h$. Extra factors at
the ends fix the corresponding extremal covector or vector.
This gives precisely \eqref{eq:kr-single-minor} in type $ADE$.

In types $B_n,C_n,F_4,G_2$, Zeitlin's twisted Miura transformation
gives the fundamental characters \cite[Theorem~7.7]{Zeitlin-Miura}.
Theorem~\ref{thm:kr-full-minor} applies to every KR length and
every $\mathcal Q$-datum. In types $B_n$ with $n>2$ and $F_4$,
some twisted adapted classes have no representative arising from
a twisted Coxeter element \cite[Remark~2.4]{FO-Qdata}. The
following example illustrates how the initial heights determine
the truncation in such a class.

\begin{example}[An adapted word in type $B_3$]\label{ex:kr-B3}
Take $\Delta=A_5$, $\sigma(b)=6-b$ and
$\eta=(3,1,0,-1,-3)$. These heights satisfy the two conditions in
Section~\ref{subsec:kr-spectral}. The gap $\eta_1-\eta_5=6$ violates
the condition $\eta_1-\eta_5=2$ for a twisted Coxeter representative
\cite[Proposition~2.31, (2.9)]{FO-Qdata}.
Read the vertices with $p\le\eta_b$ by decreasing $p$, breaking
ties by decreasing $b$. For a singleton of lifted color $1$ at
height $t$, the required endpoint has label $(5,t+10)$. Thus the
one-sided word gives the full character exactly when
$t+10\le\eta_5=-3$.

For instance, the first $23$ letters are
\[
 (1,2,3,4,1,3,5,2,3,4,1,3,5,2,3,4,1,3,5,2,3,4,1).
\]
The occurrences at positions $17$ and $23$ have heights $-9$ and
$-13$. Substituting $y_v=1$ in \eqref{eq:normalized-box-T} gives
\[
 F_{[17,17]}(\mathbf 1)=6,\qquad F_{[23,23]}(\mathbf 1)=7.
\]
The two modules differ by a spectral translation. The first cut
omits the lowest monomial, and the second gives the full character.
\end{example}

\subsection{Stabilization of multiplicities and Pinet's conjecture}
\label{subsec:kr-multiplicities}

For a KR module $V$ the coefficient $[m]\chi_q(V)=\dim V_m$
is the multiplicity of the $\ell$-weight $m$. Fix $i\in J$ and let
\[
 \mathscr M_{i,k}
 =\{\dim (W^{(i)}_{k,z})_m\mid m\in\operatorname{supp}\chi_q(W^{(i)}_{k,z})\}.
\]
Spectral translation makes this set independent of $z\in\CC^\times$.
We give a sufficient condition on $k$ for the set to stabilize.
Choose a lift $a$ of $i$ and put
\[
 H_a=\operatorname{ht}_{\Delta}(\Lambda_a-w_0\Lambda_a).
\]
This integer is independent of the lift since $\sigma$ preserves
height and commutes with $w_0$.

\begin{corollary}\label{cor:kr-multiplicities}
For every $k\ge1$ we have
$\mathscr M_{i,k}\subseteq\mathscr M_{i,k+1}$. Moreover,
\begin{equation}\label{eq:kr-stabilization}
 2(k-1)\delta_i+R+1\ge 2\rho H_a
 \quad\Longrightarrow\quad
 \mathscr M_{i,k}=\bigcup_{m\ge1}\mathscr M_{i,m}.
\end{equation}
In particular, the integer
$C_i=\max\bigl(\bigcup_{m\ge1}\mathscr M_{i,m}\bigr)$ is finite and
\[
 \dim (W^{(i)}_{k,z})_m\le C_i
 \qquad(k\ge1,\ z\in\CC^\times)
\]
for every $\ell$-weight $m$.
\end{corollary}

\begin{proof}
Fix an upper spectral index $t\equiv\eta_a\pmod{2\delta_i}$
and write $s_k=t-2(k-1)\delta_i$. Read the layers
$t+R,\ldots,s_k$ in decreasing order as in the proof of
Theorem~\ref{thm:kr-full-minor}. With the notation of
\eqref{eq:kr-tori}, the expansion of the minor is
\begin{equation}\label{eq:kr-coefficient-expansion}
 \chi_q(W^{(i)}_{k,q^{s_k}})
 =(w_0\Lambda_a)(T_1)
 \sum_{\mathbf h\in\ZZ_{\ge0}^d}
 \xi_{\Lambda_a}\bigl(
 E_{a_d}^{(h_d)}\cdots E_{a_1}^{(h_1)}v_{w_0\Lambda_a}
 \bigr)\,\mathbf u^{\mathbf h}.
\end{equation}
By the disjoint union in \eqref{eq:kr-residues}, the $Y_v$ are
pairwise distinct. In $u_v=Y_v\alpha_{a_v}(T_{v+1})$ the second
factor involves only $Y_{v+1},\ldots,Y_d$. After removing the
common torus monomial, the exponent of $Y_1$ determines $h_1$,
and the exponent of $Y_v$ determines $h_v$ once $h_1,\ldots,h_{v-1}$
are known. Thus each multiplicity is a single matrix coefficient.

We first show that every monomial of the normalized character
retains its coefficient as $k$ increases with $t$ fixed. Put
$M_k=\prod_{r=0}^{k-1}Y_{i,t-2r\delta_i}$.
Passing from $k$ to $k+1$ adds the factors
$G_{s_{k+1}}\cdots G_{s_k-1}$ on the left of the product in
\eqref{eq:kr-single-minor}. Choose the zeroth divided power at
each new position. The new torus factors act on the highest-weight
covector by the scalar
\[
 \prod_{\substack{(b,p)\in\mathcal V\\s_{k+1}\le p<s_k}}
 Y_{\bar b,p}^{\langle\alpha_b^\vee,\Lambda_a\rangle}
 =Y_{i,s_{k+1}}=M_{k+1}/M_k,
\]
since $a$ occurs exactly once in these layers. This scalar cancels
under normalization. Injectivity for the longer product excludes
any further contribution to the same monomial. This proves the
inclusion and the asserted preservation of coefficients.

We next prove the stabilization bound. For a nonzero term of
\eqref{eq:kr-coefficient-expansion},
comparison of weights gives
\[
 \sum_{v=1}^d h_v\alpha_{a_v}=\Lambda_a-w_0\Lambda_a,
 \qquad \sum_{v=1}^d h_v=H_a.
\]
After removing the zeroth divided powers, any such product at
any length has the form
$E_{b_r}^{(n_r)}\cdots E_{b_1}^{(n_1)}$ with $n_j>0$ and
$r\le H_a$.  For each $p\in\ZZ$, we call
\[
 \mathcal V_p=\{(b,p)\in\mathcal V\}
\]
the \emph{spectral layer} of index $p$.
It corresponds to the factor $G_p$ in
\eqref{eq:kr-single-minor}.

For each $b\in\Delta_0$, the spectral indices at which
$b$ occurs form the arithmetic progression
$\eta_b+2\delta_{\bar b}\ZZ$.
Since $2\delta_{\bar b}\le 2\rho$, every interval of
$2\rho$ consecutive integers contains at least one
such index. Consequently, for every $p\in\ZZ$,
\[
 \bigcup_{u=p}^{p+2\rho-1}
 \{b\in\Delta_0\mid (b,u)\in\mathcal V\}
 =\Delta_0.
\]

Now suppose that $k$ satisfies
\eqref{eq:kr-stabilization}.
The spectral interval $[s_k,t+R]$ contains $H_a$
pairwise disjoint blocks of $2\rho$ consecutive
spectral indices. Since each block contains every
vertex of $\Delta$ and $r\le H_a$, we can choose
successive occurrences of $b_1,\ldots,b_r$ in
decreasing spectral order. Hence there exists
$\mathbf h\in\ZZ_{\ge0}^d$ such that
\[
 E_{a_d}^{(h_d)}\cdots E_{a_1}^{(h_1)}
 =
 E_{b_r}^{(n_r)}\cdots E_{b_1}^{(n_1)}.
\]
By the injectivity of the monomial substitution
$\mathbf h\mapsto\mathbf u^{\mathbf h}$ established
above, the corresponding matrix coefficient occurs
as an $\ell$-weight multiplicity of
$W^{(i)}_{k,q^{s_k}}$. Thus we obtain~\eqref{eq:kr-stabilization}
Finiteness follows from the finite dimensionality
of $W^{(i)}_{k,q^{s_k}}$.
\end{proof}

Following \cite{Pinet-Inflations}, let $L(\Psi_{i,z}^{-1})$ be
the negative prefundamental representation in the shifted category
$\mathcal O^{\mathrm{sh}}$ for $\mathfrak g$. Here $\Psi_{i,z}$
has $i$th component $1-zu$ and all other components equal to $1$.
Write $\mathscr M_{i,\infty}$ for its set of positive $\ell$-weight
multiplicities and $\overline\chi_q$ for a $q$-character divided
by its highest $\ell$-weight.

\begin{corollary}\label{cor:prefundamental-multiplicities}
For every $z\in\CC^\times$,
\[
 \mathscr M_{i,\infty}=\bigcup_{k\ge1}\mathscr M_{i,k}.
\]
In particular, $C_i$ is the largest $\ell$-weight multiplicity of
$L(\Psi_{i,z}^{-1})$ and of every $W^{(i)}_{k,z}$ satisfying
the length bound in \eqref{eq:kr-stabilization}.
\end{corollary}

\begin{proof}
Put $q_i=q^{\delta_i}$. The Hernandez--Jimbo limit formula
\cite[Theorem~6.1]{HJ-Asymptotic} in the shifted setting
\cite[Proposition~2.19]{Pinet-Inflations} gives
\begin{equation}\label{eq:kr-prefundamental-limit}
 \overline\chi_q\bigl(L(\Psi_{i,z}^{-1})\bigr)
 =\lim_{k\to\infty}
 \overline\chi_q\bigl(W^{(i)}_{k,zq_i^{1-2k}}\bigr)
\end{equation}
coefficientwise in the inverse simple root monomials $A_j(b)^{-1}$.
The spectral translation
$Y_{j,p}\mapsto Y_{j,zq_i^{-1}q^{p-t}}$ sends the fixed upper
parameter $q^t$ to $zq_i^{-1}$ and the starting parameter
$q^{s_k}$ to $zq_i^{1-2k}$ for every $k$. Thus the preservation
of normalized coefficients proved in
Corollary~\ref{cor:kr-multiplicities} applies to this precise
sequence. Multiplicative independence of the root monomials
\cite[Remark~2.16]{Pinet-Inflations} identifies the coefficients
in the two descriptions. Each positive coefficient at a finite
stage persists in the limit. Conversely, every positive coefficient
in the limit occurs at a finite stage, since the coefficients are
integers. This proves the equality.
\end{proof}

Let $S\subseteq J$ and let $\mathfrak g_S$ be the subalgebra
associated with the full subdiagram on $S$. Write
$\mathcal O_S^{\mathrm{sh}}=\bigoplus_\nu\mathcal O_S^\nu$ for
the shifted category of $\mathfrak g_S$, where $\nu$ runs over
its coweights. Recall from \cite[Definition~3.1]{Pinet-Inflations}
that an \emph{$S$-inflation} of $W\in\mathcal O_S^\nu$ is an
object $V\in\mathcal O^\mu$ for $\mathfrak g$ such that
\[
 \operatorname{res}_S(\mu)=\nu,\qquad
 \operatorname{res}_S^\mu(V)\simeq W,\qquad
 x_i^\pm(u)V=0\quad(i\in J\setminus S).
\]
Here $x_i^\pm(u)$ are the Drinfeld currents. Pinet proved existence
for finite-dimensional simple objects in all types and for all
simple objects in types $A$ and $B$ \cite[Theorem~3.40]{Pinet-Inflations}.

\begin{corollary}[Pinet's inflation conjecture
{\cite[Conjecture~1.4]{Pinet-Inflations}}]
\label{cor:pinet-inflation}
Every simple object of $\mathcal O_S^{\mathrm{sh}}$ admits an
$S$-inflation to $\mathfrak g$.
\end{corollary}

\begin{proof}
By \cite[Corollary~3.43]{Pinet-Inflations}, it suffices to prove
the bound in \cite[Conjecture~3.42]{Pinet-Inflations}. Let
$\mathcal A_S$ be the monoid generated by $A_h(c)^{-1}$ for
$h\in S$ and $c\in\CC^\times$. Fix $j\in S$ and set
$V=L(\Psi_{j,1}^{-1})\in\mathcal O^{\mathrm{sh}}$.
For $i\in J\setminus S$ and $b\in\CC^\times$,
Corollary~\ref{cor:prefundamental-multiplicities} gives
\[
 \sup_{M\in\mathcal A_S}
 \left(
 \dim V_{\Psi_{j,1}^{-1}M A_i(b)^{-1}}
 +\dim V_{\Psi_{j,1}^{-1}M}
 \right)\le 2C_j .\qedhere
\]
\end{proof}

\subsection{The short node in type \texorpdfstring{$G_2$}{G2}}
\label{subsec:kr-G2}

\begin{example}\label{ex:kr-G2-multiplicities}
Let $i$ and $j$ be the short and long nodes of $G_2$,
respectively. Take the unfolding $\Delta=D_4$ with
$\sigma=(1\,3\,4)$ and $\eta=(1,2,-1,-3)$.
The central vertex $2$ lifts $i$. We claim that
\[
 \mathscr M_{i,1}=\{1\},\qquad
 \mathscr M_{i,k}=\mathscr M_{i,\infty}=\{1,2\}
 \quad(k\ge2).
\]
Thus $C_i=2$ and the first stable length is $2$.
Indeed, since
\[
 \theta=\alpha_1+2\alpha_2+\alpha_3+\alpha_4=\Lambda_2
\]
is the highest root of $D_4$, we have
$H_2=\operatorname{ht}(2\theta)=10$.
With $\delta_i=1$, $\rho=3$ and $R=12$,
\eqref{eq:kr-stabilization} guarantees stabilization
for $k\ge25$.

The minor in \eqref{eq:kr-single-minor} is a matrix
coefficient of the adjoint representation from
$-\theta$ to $\theta$. In a Chevalley basis, every
nonzero raising step between nonzero root spaces has
coefficient $\pm1$. Each nonzero path passes through
the zero weight exactly once. At the passage
$-\alpha_b,0,\alpha_f$, we have
\[
 [E_f,[E_b,F_b]]
 =[E_f,\alpha_b^\vee]=-c^\Delta_{bf}E_f.
\]
Hence a coefficient of absolute value $2$ occurs only
when $b=f$ and the two raising steps come from distinct
factors, since $E_b^{(2)}=E_b^2/2$.
By positivity and the injectivity of the monomial
substitution in \eqref{eq:kr-coefficient-expansion},
all multiplicities belong to $\{1,2\}$.

Set $s=0$ and write $S_p=Y_{i,p}$ and $L_p=Y_{j,p}$.
The even spectral layers have color $2$, while the
odd layers cycle through the three outer colors.
A term of multiplicity $2$ requires six distinct
odd layers, since the total weight change is $2\theta$
and no divided square can occur.
The two raising steps through zero must have the same
color, with no intervening nonzero step.
This requires skipping at least two odd layers for
an outer color and at least one for the central color.

For $k=1,2$, there are respectively six and seven
odd layers. Thus multiplicity $2$ is impossible for
$k=1$. For $k=2$, the passage through zero must have
color $2$, with three outer steps on either side.
Consequently, the unique unused odd layer is $7$,
and the two central steps occur at $8$ and $6$.
The remaining two central steps are necessarily
the first and last raising steps.

The resulting divided-power exponents $n_p$ and
spectral exponents $e_p$ are
\[
\setlength{\arraycolsep}{4pt}
\begin{array}{c|rrrrrrrrrrrrrrr}
 p &14&13&12&11&10&9&8&7&6&5&4&3&2&1&0\\ \hline
 b &2&1&2&3&2&4&2&1&2&3&2&4&2&1&2\\
 n_p&1&1&0&1&0&1&1&0&1&1&0&1&0&1&1\\
 e_p&0&0&0&0&-1&0&-1&0&1&0&1&0&0&0&0
\end{array}
\]
where $e_p=\langle\alpha_b^\vee,\gamma\rangle+n_p$
for the incoming weight $\gamma$.
Thus the unique term of multiplicity $2$ in
$\chi_q(W^{(i)}_{2,1})$ is
\[
 2\,\frac{S_4S_6}{S_8S_{10}}.
\]
Since the highest monomial has coefficient $1$,
the claim follows from
Corollaries~\ref{cor:kr-multiplicities}
and~\ref{cor:prefundamental-multiplicities}.

Alternatively, the fundamental characters in
\cite[Lemma~3.1]{LiMukhin-G2} and the $T$-system give
\[
 \chi_q(W^{(i)}_{2,1})
 =\chi_q(W^{(i)}_{1,1})\chi_q(W^{(i)}_{1,q^2})
  -\chi_q(W^{(j)}_{1,q}).
\]
The repeated monomial arises from the two products
\[
 \frac{S_4}{S_8}\cdot\frac{S_6}{S_{10}},
 \qquad
 \frac{S_4S_6}{L_7}\cdot\frac{L_7}{S_8S_{10}},
\]
and is absent from $\chi_q(W^{(j)}_{1,q})$.
Since $\dim W^{(i)}_{2,1}=7^2-15=34$, its
$q$-character contains $33$ distinct monomials,
of which $32$ have coefficient $1$.
\end{example}

\end{document}